\documentclass[opre,nonblindrev]{informs4}

\OneAndAHalfSpacedXI
\makeatletter
\renewcommand{\AAnormalsizeXI}{\@setfontsize\normalsizeXI{11}{11.5}\Dskips{1.0}{0.3}{0.5}{0.6}\let\@listi\@listI
  \baselineskip17.25pt plus 1pt minus 1pt
  \@bls=17.25pt\@em=10pt\relax}
\normalsize
\makeatother
\usepackage{anyfontsize}
\usepackage[T1]{fontenc}
\usepackage{natbib}
\usepackage{array}
\usepackage{booktabs}
\usepackage[ruled,vlined]{algorithm2e}
\usepackage{xcolor}
\usepackage{tikz}
\usetikzlibrary{arrows.meta}
\tikzset{
  ngfig/.style={line cap=round,line join=round,font=\footnotesize,
    >={Stealth[length=4.6pt,width=3.6pt,inset=0.9pt]}},
  ngunit/.style={x=0.090cm,y=0.090cm},
  cust/.style={circle,draw,line width=0.6pt,fill=white,minimum size=15pt,
    inner sep=0pt},
  hubcust/.style={cust,fill=black!22},
  depot/.style={rectangle,fill=black,minimum size=6.6pt,inner sep=0pt},
  grp/.style={draw=black!48,line width=0.5pt,densely dashed,fill=black!4},
  subgrp/.style={grp,fill=black!11},
  ngarc/.style={->,line width=0.75pt,shorten >=0.8pt,shorten <=0.8pt},
  ngbiarc/.style={<->,line width=0.75pt,shorten >=0.8pt,shorten <=0.8pt},
  blocked/.style={densely dashed,draw=black!45,line width=0.7pt},
  treeedge/.style={line width=1.1pt},
  elabel/.style={inner sep=1.3pt,fill=white},
  ticklabel/.style={font=\scriptsize},
  sublabel/.style={font=\small,anchor=base},
}
\usepackage[
  colorlinks=true,
  linkcolor=blue!50!black,
  citecolor=blue!50!black,
  urlcolor=blue!50!black
]{hyperref}
\newcommand{\tblcol}[1]{\texttt{#1}}

\makeatletter
\newcommand{\paperRunningHead}[2]{\vbox{\hbox to\textwidth{\normalfont\normalcolor\fontsize{8}{10}\selectfont
      \strut #1\hfil #2}\kern4pt\hrule height0.4pt}}
\renewcommand{\setoddRH}{\paperRunningHead{\theRUNAUTHOR:\enskip\textit{\theRUNTITLE}}{\thepage}}
\renewcommand{\setevenRH}{\paperRunningHead{\thepage}{\theRUNAUTHOR:\enskip\textit{\theRUNTITLE}}}
\makeatother

\bibpunct[, ]{(}{)}{,}{a}{}{,}
\def\bibfont{\fontsize{10}{12}\selectfont}

\TheoremsNumberedThrough
\EquationsNumberedThrough
\makeatletter
\let\paperClassTheoremStyle\th@TH
\def\th@TH{\paperClassTheoremStyle
  \def\@opargbegintheorem##1##2##3{\normalfont\TheoremTextFont
    \item[\if@OPRE\else\hspace*{1em}\fi\hskip\labelsep
      \theorem@headerfont ##1\ ##2\ (##3).]}}
\renewcommand{\EnumListParams}{\usecounter\@enumctr
  \leftmargin=2.4em \labelwidth=1.9em \labelsep=0.5em
  \itemindent\z@ \parsep\z@ \itemsep=2pt \parskip\z@ \topsep=3pt \partopsep\z@
  \def\makelabel##1{\hss ##1}}
\makeatother

\MANUSCRIPTNO{}

\begin{document}

\RUNAUTHOR{You}
\RUNTITLE{\textup{An Anatomy of the \textit{ng}-Route Relaxation}}
\TITLE{What Should a Column Remember? An Anatomy of the \textit{ng}-Route Relaxation}

\ARTICLEAUTHORS{
  \AUTHOR{Zhengzhong Ricky You}
  \AFF{Independent Researcher}
}
\hypersetup{pdfauthor={Zhengzhong Ricky You}}

\ABSTRACT{Since its introduction by \citeauthor{baldacci2011new} in 2011, the \textit{ng}-route relaxation has become central to branch-price-and-cut algorithms for vehicle routing. Fifteen years of computational studies show that simple distance-based \textit{ng}-sets often yield near-elementary linear programming bounds despite allowing cycles, yet their effectiveness remains poorly understood. Why do these sets work, when do they fail, how can we improve them, and what problems beyond vehicle routing can benefit from this relaxation? To answer these questions, we introduce a hereditary model for sequencing elements and develop a theory characterizing when cycles weaken the bound. Guided by this theory, we construct \textit{ng}-sets using resource feasibility and minimum spanning trees, prove bound guarantees, and optimize fixed-size hub selection for laminar groups when all $2$-cycles are feasible. Our analysis explains why distance-based \textit{ng}-sets work well on standard routing instances and identifies problem structures where our designs yield substantially stronger bounds. Finally, beyond \textit{ng}-set selection, counting visits instead of tracking subsets for interchangeable elements can recover the elementary bound while reducing memory states from exponential to linear in group size. This insight motivates counting-based relaxations for combinatorial problems with symmetry or clustering. Experiments on vehicle routing and machine scheduling validate our theory and designs.
}


\maketitle

\section{Introduction}

Exact branch-price-and-cut algorithms for vehicle routing solve a set-partitioning master problem whose columns represent feasible customer sequences under resource constraints. Pricing over elementary routes is strongly $\mathcal{NP}$-hard even under a single capacity constraint \citep{dror1994note,spliet2023technical} and requires tracking visited subsets in dynamic programming (DP; \citealt{feillet2004exact}). To reduce the pricing state space, solvers relax elementarity at the potential expense of a linear programming (LP) bound weaker than the \emph{elementary bound} \citep{christofides1981state-space,desrochers1992new,irnich2006shortest}. The most widely used approach is the \textit{ng}-route relaxation of \citet{baldacci2011new}, hereafter the \textit{ng}-relaxation, which assigns each customer a small \textit{ng}-set of nearby customers and allows a customer to be revisited after the route visits a customer whose \textit{ng}-set does not contain it. This relaxation underlies modern vehicle routing solvers \citep{pessoa2020generic,you2026routeopt} and has also been applied to column generation for other combinatorial problems, such as machine scheduling \citep{morais2024exact}.

In practice, distance-based \textit{ng}-sets containing roughly ten nearest customers often yield LP bounds close to the elementary bound \citep{baldacci2011new}, an effect commonly attributed to the elimination of short cycles \citep{costa2019exact}. However, this explanation is incomplete. On the 100-customer benchmarks of \citet{solomon1987algorithms}, \textit{ng}-sets of size eight leave more than three-quarters of feasible $2$-cycles ($u\to v\to u$) open, yet the mean gap to the elementary bound is less than $0.3\%$ (Section~\ref{sec:expMisplaced}). Similarly, in our machine scheduling study (Section~\ref{sec:cells}), small local \textit{ng}-sets restricted to the same product family and delivery window leave nearly nine-tenths of feasible $2$-cycles open while preserving the elementary bound when the cost of opening a shift is moderate. Yet increasing this opening cost weakens the bound even though the \textit{ng}-sets and the cycles they permit remain unchanged. These observations suggest that the strength of the relaxation depends not simply on how many cycles are eliminated but on which cycles are eliminated and how the remaining cycles affect the master problem.

Distance-based \textit{ng}-sets can nevertheless perform poorly under certain problem structures. First, geographical proximity does not necessarily imply that a $2$-cycle is feasible. In Solomon's R201 instance, for example, the six customers nearest to customer~$2$ occupy six \textit{ng}-set slots without strengthening the relaxation because the corresponding $2$-cycles are infeasible under the time windows. By occupying these slots, such misplaced \textit{ng}-set items leave other feasible cycles open and substantially widen the relaxation gap on long-horizon instances. Second, when a remote customer cluster is larger than the \textit{ng}-set size but small relative to vehicle capacity, cycles within the cluster allow fractional master solutions to pay less than the cost of entering the cluster, substantially weakening the LP bound. Third, when many interchangeable items share a location or belong to the same product family, distance-based \textit{ng}-sets face a trade-off between bound quality and pricing efficiency. Small \textit{ng}-sets can leave large relaxation gaps, whereas enlarging them to exclude cycles leads to exponential growth in DP states, making exact pricing computationally prohibitive.

These observations raise four questions: Why do distance-based \textit{ng}-sets work? When do they fail? How can we improve them? What problems beyond vehicle routing can benefit from this relaxation?

To address these questions, we introduce a general set-partitioning model for sequencing elements, hereafter called \emph{items}, under a \emph{heredity} assumption, which requires every subsequence of a feasible sequence to be feasible and no more costly than the sequence. This framework accommodates resource constraints such as vehicle capacities, time windows, release dates, deadlines, and visit limits, as well as sequence-dependent setup costs under appropriate conditions. Based on this framework, we make four main contributions.
\begin{enumerate}
    \item[(i)] \emph{Structural and dual analysis of the \textit{ng}-relaxation.} We prove that the set of columns admitted by the \textit{ng}-relaxation is fully determined by a \emph{leak digraph}, whose arcs represent feasible $2$-cycles allowed by the \textit{ng}-sets. From a structural perspective, cycles can allow fractional solutions to pay less than the cost of entering a group of items. From a dual perspective, cycles can weaken the bound only when the additional dual prices collected from repeated visits exceed the additional costs they incur. These results explain why distance-based \textit{ng}-sets can yield near-elementary bounds despite allowing many cycles. They also motivate \emph{bound certificates} for screening given \textit{ng}-sets before full column generation.

   \item[(ii)] \emph{Principled \textit{ng}-set selection with theoretical guarantees.} First, to avoid wasted slots, we construct \emph{cycle-based \textit{ng}-sets} by prioritizing inexpensive feasible $2$-cycles and prove that, in every hereditary model, they never yield a weaker bound than distance-based \textit{ng}-sets under the same size limit. Second, to preserve the cost of entering groups, we construct \emph{hub-based \textit{ng}-sets}. We use Kruskal's minimum spanning tree (MST) algorithm \citep{kruskal1956shortest} to identify costly-to-enter groups and establish a \emph{hub} in each, ensuring that no column can revisit the hub without leaving the group. For an instance with $n$ items, establishing a hub in every such group requires at most $\lfloor\log_2 n\rfloor$ additional items per \textit{ng}-set and guarantees a lower bound within a factor of three of the integer optimum for symmetric costs under a visit limit. When \textit{ng}-set sizes are fixed and every $2$-cycle is feasible, we develop an $O(n^2)$ dynamic program that optimally selects the groups receiving hubs to maximize the entry-cost lower bound.
    \item[(iii)] \emph{State-space reduction through visit counting.} We identify settings in which changing the relaxation itself is more effective than improving \textit{ng}-set selection. Specifically, for a family of instances with interchangeable items, such as colocated customers in vehicle routing, we prove that any collection of \textit{ng}-sets achieving a near-elementary bound requires exponentially many reachable DP states. We introduce a \emph{visit-counting relaxation}, hereafter the \textit{vc}-relaxation, which counts consecutive visits within a group instead of tracking individual visited items. On these instances, the \textit{vc}-relaxation recovers the elementary bound while reducing the number of states needed to represent previous visits from exponential to linear in the group size.

    \item[(iv)] \emph{Computational validation.} For the capacitated vehicle routing problem (CVRP), hub-based \textit{ng}-sets improve LP bounds by up to $3.0\%$ on clustered \mbox{100-customer} instances from XML100, adding at most $1.20$ items per \textit{ng}-set on average. On synthetic four-site CVRP instances, the \textit{vc}-relaxation nearly eliminates the $11\%$--$31\%$ gaps of small distance-based \textit{ng}-sets. With 12 colocated customers per site, it speeds up pricing by over $800\times$ relative to the \textit{ng}-relaxation achieving the elementary bound. For the vehicle routing problem with time windows (VRPTW), cycle-based \textit{ng}-sets nearly halve mean relaxation gaps on the 100-customer Solomon benchmarks by avoiding wasted slots. In machine scheduling with sequence-dependent setup costs (MSSC), they eliminate the $12.3\%$ mean gap at a moderate opening cost. The band-based certificate yields mean gap bounds of $3.0\%$--$7.8\%$ in milliseconds.
\end{enumerate}

We review the related literature in Section~\ref{sec:literatureReview}. Section~\ref{sec:model} introduces the hereditary model and examines when cycles weaken the relaxation bound. Building on this analysis, we develop relaxation designs in Section~\ref{sec:weak} and establish bound-exactness conditions and bound certificates in Section~\ref{sec:strong}. Section~\ref{sec:numerics} presents the computational study, and Section~\ref{sec:conclusion} concludes. Proofs, additional computational results, and instance details are provided in the e-companion.

\section{Literature Review}
\label{sec:literatureReview}

We review the development of pricing relaxations in column generation, from early state-space relaxations to the \textit{ng}-relaxation and its subsequent extensions. For a comprehensive survey of exact branch-price-and-cut algorithms and pricing relaxations in vehicle routing, see \citet{costa2019exact}.

Exact elementary pricing tracks visited subsets in labeling DP \citep{feillet2004exact}. Despite advances in bounded bidirectional search \citep{righini2006symmetry} and bucket-graph labeling \citep{sadykov2021bucket}, the state space can still grow exponentially with the number of customers. Early pricing relaxations address this difficulty by allowing certain cycles. State-space relaxation \citep{christofides1981state-space} replaces visited subsets with lower-dimensional representations, such as the load or the number of visits. Cycle elimination instead excludes short cycles explicitly, including $2$-cycles \citep{desrochers1992new} and cycles of greater length \citep{irnich2006shortest}, at the expense of more costly dominance tests. Another approach, introduced independently as state-space augmenting by \citet{boland2006accelerated} and decremental state-space relaxation (DSSR) by \citet{righini2008new}, enforces elementarity over a critical subset of customers that is gradually expanded to exclude cycles (see also partial elementarity in \citealt{desaulniers2008tabu}).

Instead of using a common subset for all customers, \citet{baldacci2011new} introduce the \textit{ng}-relaxation, which restricts subset tracking at each customer to its own \textit{ng}-set and forgets previously visited customers outside that set. Subsequent studies improve the \textit{ng}-relaxation by refining fixed \textit{ng}-sets before pricing or enlarging them dynamically during column generation. For routing problems with time-window constraints, \citet{desaulniers2016exact} restrict the \textit{ng}-set of each customer to predecessors that can feasibly reach it, \citet{tilk2018branch} select nearby tasks that form feasible $2$-cycles, and \citet{michelini2026comparative} compare selection rules incorporating time-window overlap. The construction of \citet{tilk2018branch} is closely related to our cycle-based \textit{ng}-sets but is developed as a heuristic for problems with time windows. We extend this construction to general hereditary models, prove that it never yields a weaker bound than distance-based \textit{ng}-sets of the same size, and derive worst-case bound guarantees. Another extension by \citet{bulhoes2018branch} associates \textit{ng}-sets with arcs instead of vertices. Dynamic \textit{ng}-relaxations \citep{roberti2014dynamic,martinelli2014efficient,contardo2015reaching} identify cycles in fractional master solutions and iteratively enlarge the \textit{ng}-sets to exclude them. Although dynamic refinement targets cycles used by the master problem, it requires repeated column generation over increasingly large state spaces, which makes effective initial \textit{ng}-sets important.

From a theoretical perspective, existing studies of vehicle routing focus primarily on asymptotic properties of set-covering formulations, pricing complexity, and tour-partitioning approximation bounds. Under a probabilistic model for vehicle routing with time windows, \citet{bramel1997effectiveness} show that the set-covering LP bound and the integer optimum, when normalized by the number of customers, converge almost surely to the same limit. On the computational side, \citet{dror1994note} and \citet{spliet2023technical} establish the strong $\mathcal{NP}$-hardness of elementary pricing and justify the use of pricing relaxations. Classical approximation analyses bound optimal capacitated routing costs against traveling salesman tour costs by partitioning tours into capacity-feasible routes \citep{haimovich1985bounds,altinkemer1990technical}. Much less is understood about the LP bounds induced by pricing relaxations on individual instances, despite their widespread use in practice. This gap motivates our study of which feasible cycles weaken the master LP bound and how to redesign the relaxation to prevent such loss.

\section{Which Cycles Matter?}
\label{sec:model}

We introduce the hereditary sequencing model and the \textit{ng}-relaxation, characterize admitted columns via the leak digraph, and analyze when permitted cycles weaken the \textit{ng}-bound.

\paragraph{Running example.}
We use the CVRP throughout as a running example. A fleet of vehicles with capacity $Q$ serves a set $V$ of $n$ \textit{customers} from a common \textit{depot} $0$. Each customer $u\in V$ has a positive demand $q_u\leq Q$ and must be visited once, and the objective is to minimize total Euclidean travel cost.

\subsection{Hereditary Models}
\label{sec:hereditary}

\begin{definition}[Sequencing model]
Let $V$ be a set of $n$ items, let $0\notin V$ denote the common start and end state, and define $V_0:=V\cup\{0\}$. We introduce the following concepts.
\begin{enumerate}
    \item[(i)] \emph{Sequences.} A sequence $s=(v_1,\ldots,v_\ell)$ is an ordered tuple of $\ell\geq 1$ items in $V$, with $v_j\neq v_{j+1}$ for $j=1,\ldots,\ell-1$. Each component $v_j$ is a \emph{visit} to item $v_j$, and we say that $s$ \emph{visits} item $u$ whenever $u$ appears in $s$. A sequence is \emph{elementary} if its items are distinct.
    \item[(ii)] \emph{Segments and subsequences.} A segment of $s$ consists of consecutive visits $(v_p,\ldots,v_q)$, where $1\leq p\leq q\leq \ell$. A subsequence of $s$ is a tuple $(v_{j_1},\ldots,v_{j_k})$ with $1\leq j_1<\cdots<j_k\leq \ell$ that is itself a sequence as defined in~(i).
    \item[(iii)] \emph{Costs.} Let $c(u,v)\geq 0$ denote the \emph{transition cost} from $u$ to $v$ for $u,v\in V_0$, with $c(u,u)=0$. The cost of $s$ is $c(s):=c(0,v_1)+\sum_{j=1}^{\ell-1}c(v_j,v_{j+1})+c(v_\ell,0)$.
    \item[(iv)] \emph{Feasibility.} A sequence is feasible if it satisfies the resource constraints of the underlying problem. We denote the set of feasible sequences by $\mathcal S$ and its elementary subset by $\mathcal S_E:=\{s\in\mathcal S:s\text{ is elementary}\}$.
\end{enumerate}
\end{definition}

The original problem requires each sequence selected in a solution to be elementary. We define a \emph{relaxation} as a set of sequences $\mathcal S_R$ satisfying $\mathcal S_E\subseteq\mathcal S_R\subseteq\mathcal S$. Let $a_u(s)$ denote the number of visits to item $u$ in sequence $s$. The LP relaxation over $\mathcal S_R$, which we call the \emph{master problem}, is given by
\begin{equation}
    z(\mathcal S_R)=
    \min_{\lambda\geq 0}
    \left\{\sum_{s\in\mathcal S_R}c(s)\lambda_s:
    \sum_{s\in\mathcal S_R}a_u(s)\lambda_s=1,\quad u\in V\right\}.
    \label{eq:master}
\end{equation}
In the set-partitioning master problem~\eqref{eq:master}, each sequence $s\in\mathcal S_R$ defines a decision variable $\lambda_s$ with coefficient vector $(a_u(s))_{u\in V}$ and cost $c(s)$. We call each such sequence a \emph{column} of Eq.~\eqref{eq:master}. To analyze how resource constraints interact with cycles across different problem classes, we impose four structural conditions on the model.

\begin{assumption}[Heredity]
\label{ass:heredity}
The sequencing model satisfies the following conditions.
\begin{enumerate}
    \item[(i)] Every subsequence of a feasible sequence is feasible.
    \item[(ii)] Every single-item sequence is feasible.
    \item[(iii)] There exists a finite upper bound on the number of visits in any feasible sequence.
    \item[(iv)] The transition costs satisfy the triangle inequality $c(u,w)\leq c(u,v)+c(v,w)$ for all $u,v,w\in V_0$.
\end{enumerate}
\end{assumption}
We call a sequencing model satisfying Assumption~\ref{ass:heredity} a \emph{hereditary model}. In the CVRP, all four conditions hold naturally. Deleting customer visits reduces the route load and preserves feasibility, each customer can be served individually since $q_u\leq Q$, positive demands bound the number of visits by $Q/\min_{u\in V}q_u$, and Euclidean distances satisfy the triangle inequality. Assumption~\ref{ass:heredity} can be verified similarly for other combinatorial optimization problems, such as bin packing, MSSC, and the VRPTW, which extends the CVRP by assigning each customer a service duration and a time window during which service must begin.

\subsection{The \textit{ng}-Route Relaxation}
\label{sec:ng}

The \textit{ng}-relaxation controls cycles by maintaining a partial memory of previously visited items. A collection of \emph{\textit{ng}-sets} $N=(N_v)_{v\in V}$ assigns each item $v$ an \textit{ng}-set $N_v$, with $v\in N_v\subseteq V$. We say that $v$ \emph{remembers} item $u$ if $u\in N_v$ and \emph{forgets} $u$ otherwise. The \emph{region} of item $u$ is defined as $R_u:=\{v\in V:u\in N_v\}$, the set of items that remember $u$.

In the labeling algorithm, each label maintains a memory set $M\subseteq V$ of remembered items alongside the problem-specific resource state. Initially, $M=\emptyset$. Given an \textit{ng}-set collection $N$, label extensions follow two rules.
\begin{enumerate}
    \item[(i)] \emph{Extension.} An extension to item $v\in V$ is allowed if and only if $v\notin M$ and the extension satisfies the problem-specific constraints.
    \item[(ii)] \emph{State update.} The extension updates the memory set as $M\xrightarrow{v}(M\cap N_v)\cup\{v\}$ and updates the problem-specific state accordingly.
\end{enumerate}
A sequence is an \textit{ng}-sequence if each visit satisfies the memory restriction in (i) under the memory updates in (ii). The set $\mathcal S_N$ of feasible \textit{ng}-sequences defines the relaxation of \citet{baldacci2011new}, whose columns are known as \textit{ng}-routes in routing. In the original implementation and most subsequent applications, \textit{ng}-sets are chosen by proximity (and are therefore often called \textit{ng}-neighborhoods in routing). Specifically, for each item $v$, we order the other items $u\in V\setminus\{v\}$ by nondecreasing round-trip cost $c(u,v)+c(v,u)$, breaking ties by item index. The \emph{distance-based \textit{ng}-set} of size $k$ at $v$ contains $v$ and the first $k-1$ items in this order; we denote the resulting collection by $N^{\mathrm{dis}}$. 

Let $z_N:=z(\mathcal S_N)$ and $z_E:=z(\mathcal S_E)$ denote the \textit{ng}-bound and elementary bound, respectively, with $z_N\leq z_E$. The relaxation is \emph{column-exact} if $\mathcal S_N=\mathcal S_E$ and \emph{bound-exact} if $z_N=z_E$. Column-exactness implies bound-exactness, but the converse need not hold.

\begin{definition}[Cycles and stays]
Let $s=(v_1,\ldots,v_\ell)$ be a sequence.
\begin{enumerate}
    \item[(i)] \emph{Cycle.} A cycle at item $u$ is a segment $(v_p,\ldots,v_q)$ with $1\leq p<q\leq\ell$, $v_p=v_q=u$, and $u\notin\{v_{p+1},\ldots,v_{q-1}\}$. The cycle is said to \emph{pass through} the intermediate items $v_{p+1},\ldots,v_{q-1}$.
    \item[(ii)] \emph{Stay.} Given $U\subseteq V$, a stay of $s$ in $U$ is a maximal segment $(v_p,\ldots,v_q)$ satisfying $v_j\in U$ for all $p\leq j\leq q$. Maximality requires that $p=1$ or $v_{p-1}\notin U$, and that $q=\ell$ or $v_{q+1}\notin U$.
\end{enumerate}
\end{definition}

For example, in a CVRP route $s=(1,2,3,1,4,1,2)$, customer~$1$ has two cycles, $(1,2,3,1)$ and $(1,4,1)$, passing through $\{2,3\}$ and $\{4\}$, respectively. The stays of the route in $U=\{1,2,3\}$ are $(1,2,3,1)$ and $(1,2)$, separated by customer~$4\notin U$. When the region of customer~$1$ coincides with $U$, that is, $R_1=U$, the \textit{ng}-sets exclude the first cycle because both intermediate customers remember customer~$1$, whereas the second cycle is allowed because customer~$4$ forgets customer~$1$. The next lemma generalizes this observation.

\begin{lemma}[Equivalent characterizations of \textnormal{\textit{ng}}-sequences]\label{lem:three}
For a sequence $s$ and an \textit{ng}-set collection $N$, the following statements are equivalent.
\begin{enumerate}
    \item[(a)] The sequence $s$ is an \textit{ng}-sequence.
    \item[(b)] Every cycle at an item $u$ in $s$ passes through an item that forgets $u$.
    \item[(c)] Every stay of $s$ in the region $R_u$ of an item $u$ visits $u$ at most once.
\end{enumerate}
\end{lemma}
\proof{Proof.} See Section~\ref{ec:proofThree} of the e-companion.\Halmos\endproof

Statement~(b) follows directly from the labeling update, whereas statement~(c) shows that the \textit{ng}-relaxation enforces elementarity locally within the region $R_u$ of each item $u$. We use statement~(b) to develop the leak digraph and the toll bound in Sections~\ref{sec:leakdigraph} and~\ref{sec:toll}, respectively, while statement~(c) motivates the hub and group-entry bounds in Section~\ref{sec:hubs}.

\subsection{The Leak Digraph}
\label{sec:leakdigraph}

Lemma~\ref{lem:three} characterizes which cycles the \textit{ng}-sets allow. Whether an item can be revisited also depends on the resource constraints. We introduce two digraphs to characterize how these constraints interact with the \textit{ng}-sets. Throughout, we identify a digraph on $V$ with its arc set.

The \emph{$2$-cycle digraph} $\Phi:=\{(u,v)\in V^2:u\neq v,\ (u,v,u)\text{ is feasible}\}$ describes the $2$-cycles permitted by the resource constraints. By Assumption~\ref{ass:heredity}(i), any feasible cycle at $u$ passing through $v$ contains $(u,v,u)$ as a feasible subsequence. Thus, $(u,v)\in\Phi$ if and only if some feasible sequence contains a cycle at $u$ passing through $v$. We call such an arc a \emph{feasible $2$-cycle} and define $J(v):=\{u\in V:(u,v)\in\Phi\}$ as the set of items that can form a feasible $2$-cycle through $v$. In the CVRP, for example, $J(v)=\{u\in V\setminus\{v\}:2q_u+q_v\leq Q\}$.

Given an \textit{ng}-set collection $N$, we define the \emph{leak digraph} $\Lambda_N:=\{(u,v)\in\Phi:u\notin N_v\}$. Each arc $(u,v)\in\Lambda_N$, called a \emph{leak}, represents a feasible $2$-cycle $(u,v,u)$ in which visiting $v$ allows the sequence to forget and subsequently revisit $u$. The following proposition shows that $\Lambda_N$ fully determines the admitted columns $\mathcal S_N$.

\begin{proposition}[Leak characterization of admitted columns]
\label{prop:leaks}
Let $N$ and $N'$ be \textit{ng}-set collections. Then $\mathcal S_N\subseteq\mathcal S_{N'}$ if and only if $\Lambda_N\subseteq\Lambda_{N'}$. In particular, $\mathcal S_N=\mathcal S_E$ if and only if $\Lambda_N=\emptyset$, or equivalently, $J(v)\subseteq N_v$ for every $v\in V$.
\end{proposition}
\proof{Proof.} See Section~\ref{ec:proofLeaks} of the e-companion.\Halmos\endproof

Proposition~\ref{prop:leaks} provides two insights into \textit{ng}-set selection. First, an item $u\in N_v\setminus\{v\}$ is \emph{wasted} if $u\notin J(v)$ and \emph{effective} otherwise. Remembering a wasted item is unnecessary because the resource constraints already prevent a cycle at $u$ through $v$. Second, the smallest \textit{ng}-sets achieving column-exactness are $N_v=J(v)\cup\{v\}$, each requiring $|J(v)|+1$ items. These observations suggest that stronger resource constraints may reduce the \textit{ng}-set size needed to enforce elementarity. In Section~\ref{sec:misplaced}, we examine this effect for resource constraints such as time windows.

\begin{figure}[htbp]
\centering
\caption{From a CVRP instance to its $2$-cycle and leak digraphs.}
\label{fig:leakExample}
\smallskip
\begin{tikzpicture}[ngfig,ngunit]
\begin{scope}
  \draw[grp,rounded corners=12.4pt] (43.4,9.4) rectangle (68.6,18.6);
  \draw[grp,rounded corners=12.4pt] (43.4,-18.6) rectangle (68.6,-9.4);
  \node[depot,label={[label distance=2pt]left:$0$}] at (0,0) {};
  \node[cust] at (48,14) {1};
  \node[cust] at (64,14) {2};
  \node[cust] at (64,-14) {3};
  \node[cust] at (48,-14) {4};
  \node[anchor=south] at (48,19.2) {$q_1=1$};
  \node[anchor=south] at (64,19.2) {$q_2=2$};
  \node[anchor=north] at (64,-19.2) {$q_3=1$};
  \node[anchor=north] at (48,-19.2) {$q_4=3$};
  \node[sublabel] at (31.4,-32) {(a) CVRP instance ($Q=5$)};
\end{scope}
\begin{scope}[xshift=4.2cm]
  \node[cust] (b1) at (48,14) {1};
  \node[cust] (b2) at (64,14) {2};
  \node[cust] (b3) at (64,-14) {3};
  \node[cust] (b4) at (48,-14) {4};
  \draw[ngbiarc] (b1) -- (b2);
  \draw[ngbiarc] (b2) -- (b3);
  \draw[ngbiarc] (b1) -- (b3);
  \draw[ngarc] (b1) -- (b4);
  \draw[ngarc] (b3) -- (b4);
  \node[sublabel] at (56,-32) {(b) $2$-cycle digraph $\Phi$};
\end{scope}
\begin{scope}[xshift=8.25cm]
  \node[cust] (c1) at (48,14) {1};
  \node[cust] (c2) at (64,14) {2};
  \node[cust] (c3) at (64,-14) {3};
  \node[cust] (c4) at (48,-14) {4};
  \draw[ngbiarc,blocked] (c1) -- (c2);
  \draw[ngbiarc] (c2) -- (c3);
  \draw[ngbiarc] (c1) -- (c3);
  \draw[ngarc] (c1) -- (c4);
  \draw[ngarc,blocked] (c3) -- (c4);
  \node[sublabel] at (56,-32) {(c) Leak digraph $\Lambda_N$};
\end{scope}
\end{tikzpicture}

\smallskip
\begin{minipage}{\textwidth}
\footnotesize\baselineskip=10.5pt
\emph{Note.} Panel~(a) is drawn to scale, with depot~$0$ at $(0,0)$ and customers~$1$--$4$ at $(48,14)$, $(64,14)$, $(64,-14)$, and $(48,-14)$; dashed outlines indicate the size-two distance-based \textit{ng}-sets $N_1=N_2=\{1,2\}$ and $N_3=N_4=\{3,4\}$. A double-headed arrow represents two arcs in opposite directions. In panel~(c), solid arcs are leaks and dashed gray arcs are feasible $2$-cycles blocked by $N$.
\end{minipage} 
\end{figure}
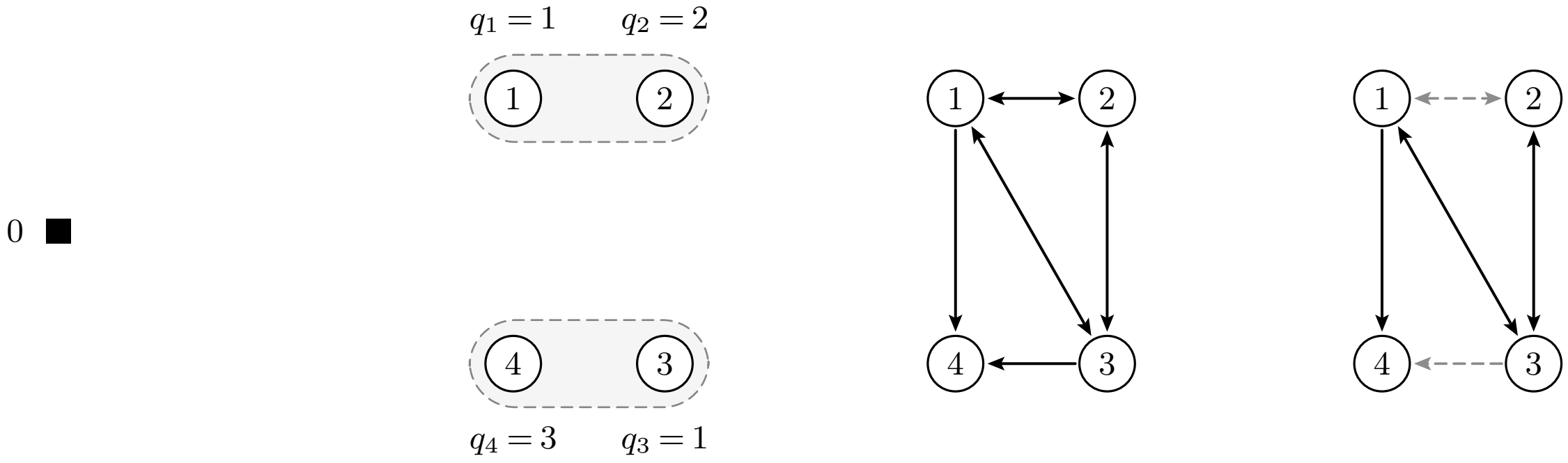

Figure~\ref{fig:leakExample} illustrates $\Phi$ and $\Lambda_N$ on a four-customer CVRP instance with $Q=5$ and distance-based \textit{ng}-sets $N_1=N_2=\{1,2\}$ and $N_3=N_4=\{3,4\}$. Customer~$4$ has demand $q_4=3$, so visiting it twice would exceed vehicle capacity. Thus, $\Phi$ contains $(1,4)$ and $(3,4)$ but neither $(4,1)$ nor $(4,3)$. Including customer~$4$ in $N_3$ therefore wastes a slot because the corresponding cycle is already infeasible. The \textit{ng}-sets block the three feasible $2$-cycles represented by $(1,2)$, $(2,1)$, and $(3,4)$. Removing these arcs from $\Phi$ leaves the five leaks shown in panel~(c). Since $|J(v)|=2$ for every customer, \textit{ng}-sets of size three suffice for column-exactness.

On the same geometry with unit demands and $Q=8$, every customer pair forms a feasible $2$-cycle and $z_E=160$. Under the same size-two \textit{ng}-sets, route $(1,2,3,4,1,2,3,4)$ costs $248$ and covers every customer twice. Assigning it weight $1/2$ yields an optimal solution of cost $z_N=124$. Adding customer~$4$ to $N_1$ and $N_2$ restores $z_{N^+}=160$ even though $(1,3,1)$ remains open. Why do some permitted cycles weaken the bound while others do not?

\subsection{The Toll Bound}
\label{sec:toll}

To understand how much an \textit{ng}-set collection $N$ can weaken the elementary bound, we compare the cost of revisiting an item with the cost of serving it separately. Let $\rho_u:=c(0,u)+c(u,0)$ denote the \emph{restart cost} of item $u$, which is the cost of a single-customer route in the CVRP. Let $r(u,v):=c(u,v)+c(v,u)$ denote the \emph{$2$-cycle cost} of $u$ through $v$. By the triangle inequality, any cycle at $u$ passing through $v$ incurs a cost of at least $r(u,v)$. For an item $u$ with an outgoing leak, its \emph{toll} under $N$ is $t_u(N):=\min\{r(u,v):(u,v)\in\Lambda_N\}$, the minimum cost of a permitted cycle at $u$. Let $\kappa_N:=\max_u\rho_u/t_u(N)$ denote the \emph{worst-case toll ratio} over items with an outgoing leak, treating a zero denominator as infinite, setting $\kappa_N:=0$ if $\Lambda_N=\emptyset$, and using the convention $0\cdot\infty=0$.

\begin{theorem}[Worst-case toll bound]\label{thm:toll}
\begin{enumerate}
    \item[(a)] For every hereditary model and every \textit{ng}-set collection $N$, $z_N\leq z_E\leq (1+\kappa_N)\,z_N$.
    \item[(b)] For every $\kappa\geq 1$ and $\varepsilon>0$, there exist a hereditary model and an \textit{ng}-set collection $N$ with $\kappa_N=\kappa$ such that $z_E/z_N>1+\kappa-\varepsilon$. Under symmetric costs, for every $\kappa\geq 1/2$ and $\varepsilon>0$, there exist such a model and collection with $\kappa_N=\kappa$ and $z_E/z_N>\kappa+1/2-\varepsilon$.
\end{enumerate}
\end{theorem}
\proof{Proof.} See Section~\ref{ec:proofToll} of the e-companion.\Halmos\endproof

In the CVRP, a customer far from the depot is costly to serve alone (large $\rho_u$) yet inexpensive to revisit through a nearby customer (small $t_u(N)$); permitting such a cycle can substantially weaken the \textit{ng}-bound. Distance-based \textit{ng}-sets remember nearby items to raise $t_u(N)$, yet the toll bound can be conservative because it values each repeated visit at the full restart cost $\rho_u$. In our four-customer example ($Q=8$, unit demands), $\kappa_N=\kappa_{N^+}\approx 2.34$ (via $r(2,3)=56$), yet $z_N=124$ and $z_{N^+}=160$.

\subsection{A Dual Perspective on Cycles}
\label{sec:detour}

We now take a dual perspective that accounts for the cost of serving multiple items in the same sequence. For a sequence $s\in\mathcal S$, let $V(s)\subseteq V$ denote the set of items visited by $s$. Retaining only the first visit to each item yields an elementary subsequence $s'\in\mathcal S_E$ with $V(s')=V(s)$ and, by Assumption~\ref{ass:heredity}, $c(s')\leq c(s)$. We define $\delta_E(s):=c(s)-\min\{c(s'):s'\in\mathcal S_E,\,V(s')=V(s)\}\geq 0$ as the extra cost of $s$ over the cheapest elementary sequence on $V(s)$.

\begin{lemma}[Dual bound on relaxation loss and exactness]\label{lem:detour}
Under Assumption~\ref{ass:heredity}, Eq.~\eqref{eq:master} over $\mathcal S_E$ has the same optimal value as its set-covering relaxation and admits an optimal dual vector $y^\star$ satisfying $0\leq y^\star_u\leq\rho_u$ for every $u\in V$. For every \textit{ng}-set collection $N$, every such $y^\star$, and every feasible solution $\lambda$ of Eq.~\eqref{eq:master} over $\mathcal S_N$,
\begin{equation}
    z_E-\sum_{s\in\mathcal S_N}c(s)\lambda_s
    \leq
    \sum_{s\in\mathcal S_N}\lambda_s
    \Bigl(\sum_{u\in V(s)}(a_u(s)-1)y^\star_u-\delta_E(s)\Bigr)^+.
    \label{eq:detour}
\end{equation}
Moreover, $z_N=z_E$ if and only if some optimal dual vector $y^\star$ of Eq.~\eqref{eq:master} over $\mathcal S_E$ satisfies $\sum_{u\in V}a_u(s)y^\star_u\leq c(s)$ for every $s\in\mathcal S_N$.
\end{lemma}
\proof{Proof.} See Section~\ref{ec:proofDetour} of the e-companion.\Halmos\endproof

Unlike Theorem~\ref{thm:toll}, Lemma~\ref{lem:detour} values a repeated visit to item $u$ at its optimal elementary dual price $y^\star_u$ rather than $\rho_u$. In the CVRP, customers on the same route share the cost of traveling from the depot to the first customer and from the last customer back to the depot, so their average dual price can be much smaller than $\rho_u$. By Eq.~\eqref{eq:detour}, a nonelementary column can weaken the LP bound only if repeated-visit dual prices exceed $\delta_E(s)$, the same principle behind DSSR and dynamic \textit{ng}-refinement \citep{righini2008new,roberti2014dynamic}.

In our four-customer example, the elementary dual vector $y^\star=(16,28,28,88)$ sums to $160$. Under $N$, route $(1,2,3,4,1,2,3,4)$ has reduced cost $248-320=-72$ (accounting for the loss $36$ at weight $1/2$). Under $N^+$, we verify by enumeration that every admitted column has nonnegative reduced cost under $y^\star$, so Lemma~\ref{lem:detour} certifies $z_{N^+}=z_E=160$. We next design stronger relaxations.

\section{Designing Effective Relaxations}
\label{sec:weak}

We address three failure mechanisms of distance-based \textit{ng}-sets with targeted designs, using cycle-based selection for misplaced \textit{ng}-sets (Section~\ref{sec:misplaced}), hubs and Kruskal groups for costly entries (Sections~\ref{sec:hubs}--\ref{sec:crowded}), and visit counting for interchangeable items (Section~\ref{sec:interchangeable}).

\subsection{Misplaced \textit{ng}-Sets and Cycle-Based Selection}
\label{sec:misplaced}

By Proposition~\ref{prop:leaks}, remembering an item $u\in N_v\setminus\{v\}$ is useful only if a feasible sequence can form a $2$-cycle at $u$ through $v$, that is, if $u\in J(v)$. Under tight resource constraints, $J(v)$ can be much smaller than $V\setminus\{v\}$. In the VRPTW, even two geographically close customers $u$ and $v$ may have service durations or time windows that make the $2$-cycle $(u,v,u)$ infeasible. However, distance-based \textit{ng}-sets select items based on their proximity without accounting for the feasibility of $2$-cycles.

\begin{proposition}[Arbitrary bound loss from misplaced \textnormal{\textit{ng}}-sets]
\label{prop:misplaced}
For every $k\geq 2$ and every $\varepsilon>0$, there exists a hereditary model such that every item $u\in N^{\mathrm{dis}}_v\setminus\{v\}$ is wasted for distance-based \textit{ng}-sets of size $k$, and $z_{N^{\mathrm{dis}}}\leq\varepsilon z_E$. Yet \textit{ng}-sets of size at most two achieve column-exactness.
\end{proposition}
\proof{Proof.} See Section~\ref{ec:proofMisplaced} of the e-companion.\Halmos\endproof

To avoid wasting \textit{ng}-set slots on infeasible $2$-cycles, we restrict \textit{ng}-set selection to the items in $J(v)$. Given an \textit{ng}-set size limit $k\geq 1$, we define the \emph{cycle-based \textit{ng}-set} $N^{\mathrm{cyc}}_v$ to contain $v$ and the $\min\{k-1,|J(v)|\}$ items $u\in J(v)$ with the smallest $2$-cycle costs $r(u,v)=c(u,v)+c(v,u)$, breaking ties by item index as in $N^{\mathrm{dis}}$. Let $N^{\mathrm{cyc}}:=(N^{\mathrm{cyc}}_v)_{v\in V}$ denote the resulting collection. Compared with distance-based \textit{ng}-sets, the only additional information required is whether each sequence $(u,v,u)$ is feasible, making the construction applicable to any hereditary model.

\begin{theorem}[Dominance of cycle-based \textnormal{\textit{ng}}-sets]
\label{thm:return}
Fix an \textit{ng}-set size limit $k\geq 1$.
\begin{enumerate}
    \item[(a)] We have $\Lambda_{N^{\mathrm{cyc}}}\subseteq\Lambda_{N^{\mathrm{dis}}}$ and, consequently, $\mathcal S_{N^{\mathrm{cyc}}}\subseteq\mathcal S_{N^{\mathrm{dis}}}$ and $z_{N^{\mathrm{cyc}}}\geq z_{N^{\mathrm{dis}}}$. Moreover, for any \textit{ng}-set collection $N$ satisfying $|N_v|\leq k$ for all $v\in V$, we have $\kappa_{N^{\mathrm{cyc}}}\leq\kappa_N+2$. The additive constant $2$ is tight. For every $k\geq 2$, there exists a hereditary model for which equality holds even when $N$ minimizes $\kappa_N$ under the same size limit.
    \item[(b)] If $|J(v)|<k$ for all $v\in V$, then $\mathcal S_{N^{\mathrm{cyc}}}=\mathcal S_E$ and $z_{N^{\mathrm{cyc}}}=z_E$.
\end{enumerate}
\end{theorem}
\proof{Proof.} See Section~\ref{ec:proofReturn} of the e-companion.\Halmos\endproof

The toll ratio of $N^{\mathrm{cyc}}$ can exceed the best possible ratio because $N^{\mathrm{cyc}}_v$ ranks $u\in J(v)$ by $r(u,v)$ alone rather than by $\rho_u/r(u,v)$, but the triangle inequality limits this increase to at most two. Ranking $u\in J(v)$ by $\rho_u/r(u,v)$ minimizes $\kappa_N$ (each $N_v$ controls only leaks into $v$), yet $\kappa_N$ is conservative and such ranking can open leaks that $N^{\mathrm{dis}}$ closes, forfeiting the dominance in part~(a). When all $2$-cycles are feasible, $N^{\mathrm{cyc}}=N^{\mathrm{dis}}$.

\subsection{Protecting Costly Group Entries with Hubs and Kruskal Groups}
\label{sec:hubs}

Even when all $2$-cycles are feasible, distance-based \textit{ng}-sets can let fractional columns underpay for entering remote groups, as in our unit-demand example. We now formalize group entries, introduce \emph{hubs} to force at least one entry, and derive lower bounds on $z_N$.

\begin{definition}[Entries and hubs]
We call a nonempty $U\subseteq V$ a \emph{group} and define two notions.
\begin{enumerate}
    \item[(i)] \emph{Number of entries.} Let $\nu_U(s)$ denote the number of stays of sequence $s$ in $U$. For a master solution $\lambda$ over a relaxation $\mathcal S_R$, the number of entries into $U$ is $e_\lambda(U):=\sum_{s\in\mathcal S_R}\nu_U(s)\lambda_s$.
    \item[(ii)] \emph{Hub.} Given an \textit{ng}-set collection $N$, an item $u\in U$ is a hub of $U$ if $(u,v)\notin\Lambda_N$ for all $v\in U$. Equivalently, $u$ is a sink of the subgraph of $\Lambda_N$ induced by $U$.
\end{enumerate}
\end{definition}

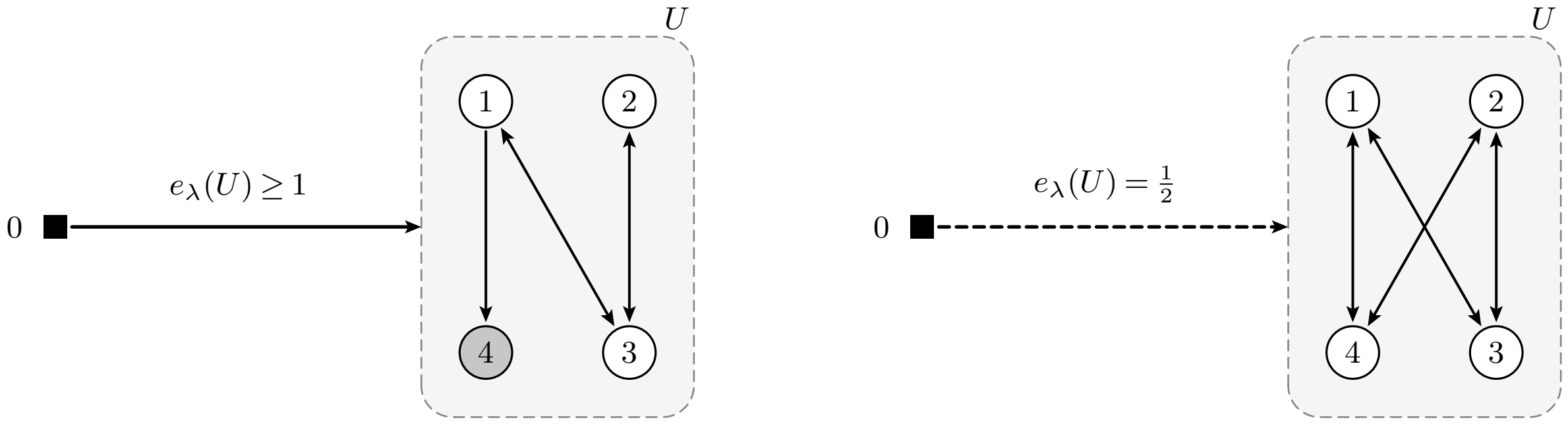
\begin{figure}[htbp]
\centering
\caption{Entries into the cluster $U=\{1,2,3,4\}$ with and without a hub.}
\label{fig:regimes}
\smallskip
\begin{tikzpicture}[ngfig,ngunit]
\begin{scope}
  \draw[grp,rounded corners=9pt] (40.8,-21.2) rectangle (71.2,21.2);
  \node[anchor=south east,inner sep=1pt] at (71.2,21.6) {$U$};
  \node[depot,label={[label distance=2pt]left:$0$}] (a0) at (0,0) {};
  \node[cust] (a1) at (48,14) {1};
  \node[cust] (a2) at (64,14) {2};
  \node[cust] (a3) at (64,-14) {3};
  \node[hubcust] (a4) at (48,-14) {4};
  \draw[->,line width=1pt,shorten <=1.2pt] (a0) -- (40.8,0);
  \node[anchor=south] at (20.4,1.2) {$e_\lambda(U)\ge 1$};
  \draw[ngbiarc] (a2) -- (a3);
  \draw[ngbiarc] (a1) -- (a3);
  \draw[ngarc] (a1) -- (a4);
  \node[sublabel] at (32.7,-32) {(a) With hub~$4$};
\end{scope}
\begin{scope}[xshift=8.7cm]
  \draw[grp,rounded corners=9pt] (40.8,-21.2) rectangle (71.2,21.2);
  \node[anchor=south east,inner sep=1pt] at (71.2,21.6) {$U$};
  \node[depot,label={[label distance=2pt]left:$0$}] (b0) at (0,0) {};
  \node[cust] (b1) at (48,14) {1};
  \node[cust] (b2) at (64,14) {2};
  \node[cust] (b3) at (64,-14) {3};
  \node[cust] (b4) at (48,-14) {4};
  \draw[->,line width=1pt,densely dashed,shorten <=1.2pt] (b0) -- (40.8,0);
  \node[anchor=south] at (20.4,1.2) {$e_\lambda(U)=\tfrac{1}{2}$};
  \draw[ngbiarc] (b1) -- (b4);
  \draw[ngbiarc] (b2) -- (b3);
  \draw[ngbiarc] (b1) -- (b3);
  \draw[ngbiarc] (b2) -- (b4);
  \node[sublabel] at (32.7,-32) {(b) Without a hub};
\end{scope}
\end{tikzpicture}

\smallskip
\begin{minipage}{\textwidth}
\footnotesize\baselineskip=10.5pt
\emph{Note.} Both panels use the customer locations and size-two distance-based \textit{ng}-sets of Figure~\ref{fig:leakExample}(a). Arrows inside $U$ represent leaks. Panel~(a) has demands $(q_1,q_2,q_3,q_4)=(1,2,1,3)$ and capacity $Q=5$, with hub~$4$ shaded. Panel~(b) has unit demands and capacity $Q=8$, and assigning weight $1/2$ to the route $(1,2,3,4,1,2,3,4)$ gives $e_\lambda(U)=1/2$.
\end{minipage}
\end{figure}

A feasible \textit{ng}-sequence must leave $U$ before revisiting a hub of $U$, because every item in $U$ through which a feasible $2$-cycle at the hub is possible remembers it. For example, customer~$4$ in Figure~\ref{fig:leakExample} has no outgoing leaks and is therefore a hub of $U=\{1,2,3,4\}$, as shown in Figure~\ref{fig:regimes}(a). Other customers may be revisited during a stay in $U$, but customer~$4$ can be visited at most once.

\begin{theorem}[Hubs and entry requirements]\label{thm:hubs}
Let $N$ be an \textit{ng}-set collection and $\emptyset\neq U\subseteq V$.
\begin{enumerate}
    \item[(a)] If $u$ is a hub of $U$, then every sequence in $\mathcal S_N$ visits $u$ at most once per stay in $U$, and $e_\lambda(U)\geq 1$ for every feasible solution $\lambda$ of the master problem over $\mathcal S_N$.
    \item[(b)] If $U$ has no hub, then for every $u\in U$, some sequence in $\mathcal S_N$ visits $u$ twice during one stay in $U$. Moreover, repeating any ordering of $U$ any number of times produces an \textit{ng}-sequence. 
    \item[(c)] Every nonempty subset of $V$ has a hub if and only if $\Lambda_N$ is acyclic.
\end{enumerate}
\end{theorem}
\proof{Proof.} See Section~\ref{ec:proofHubs} of the e-companion.\Halmos\endproof

The entry requirement in part~(a) follows because the master problem requires exactly one visit to the hub, and each stay can contribute at most one such visit. For comparison, keep the same customer locations and \textit{ng}-sets, but give every customer unit demand and set $Q=8$, as in Figure~\ref{fig:regimes}(b). Every customer now has outgoing leaks to customers in the other pair, so $U=\{1,2,3,4\}$ has no hub. The route $s=(1,2,3,4,1,2,3,4)$ visits each customer twice during a single stay in $U$. Assigning it weight $\lambda_s=1/2$ satisfies every customer-covering constraint and gives $e_\lambda(U)=1/2$.

To convert entry requirements into lower bounds on $z_N$, we assign an entry charge to each group.

\begin{definition}[Entry-cost certificate]
A family $\mathcal F$ of nonempty subsets of $V$ with weights $\gamma_U\geq 0$ ($U\in\mathcal F$) is an \emph{entry-cost certificate} if $c(s)\geq\sum_{U\in\mathcal F}\gamma_U\nu_U(s)$ for every sequence $s$, where $\gamma_U$ is the \emph{entry cost} of $U$.
\end{definition}

In the CVRP, if every edge entering a customer cluster $U$ costs at least $\gamma_U$, then a route $s$ entering $U$ a total of $\nu_U(s)$ times incurs travel cost at least $\gamma_U\nu_U(s)$. Combining these per-entry cost bounds with the entry requirements in Theorem~\ref{thm:hubs} gives the following lower bounds.

\begin{proposition}[Entry-cost lower bounds]
\label{prop:entry}
Let $N$ be an \textit{ng}-set collection, $(\mathcal F,\gamma)$ an entry-cost certificate, and $\mathcal F_N:=\{U\in\mathcal F:U\text{ has a hub}\}$. Then $z_E\geq\sum_{U\in\mathcal F}\gamma_U$ and $z_N\geq\sum_{U\in\mathcal F_N}\gamma_U$. If every feasible sequence makes at most $Q$ visits for a positive integer $Q$, called a \emph{visit limit}, then
\[
    z_N\geq
    \sum_{U\in\mathcal F}\gamma_U\frac{|U|}{Q}
    +\sum_{U\in\mathcal F_N}\gamma_U
    \left(1-\frac{|U|}{Q}\right)^+,
\]
where $x^+:=\max\{x,0\}$.
\end{proposition}
\proof{Proof.} See Section~\ref{ec:proofEntryProp} of the e-companion.\Halmos\endproof

In the CVRP with integer demands, every route makes at most $Q$ visits, so the capacity $Q$ is a visit limit. We consider two ways to construct the family $\mathcal F$ and its entry costs for Proposition~\ref{prop:entry}.

\begin{enumerate}
    \item[(i)] \emph{Disjoint groups.} For a family $\mathcal F$ of pairwise disjoint nonempty subsets of $V$, assign each group $U$ the smallest cost of entering it from outside, $\gamma_U:=\min\{c(u,v):u\in V_0\setminus U,\ v\in U\}$. Because the groups are disjoint, each transition enters at most one group, so these charges do not count the same transition twice.

    \item[(ii)] \emph{Kruskal groups.} Suppose the costs are symmetric. We run Kruskal's MST algorithm \citep{kruskal1956shortest} on $V_0$, starting with one component for each vertex and scanning edges $e=\{u,v\}$ in nondecreasing order of cost $c(e)$. Let $T$ denote the resulting MST weight. For each component $U$ not containing $0$, we record its formation cost $c_U^-$ and the cost $c_U^+$ at which it merges with another component. Singletons have formation cost $c_{\{v\}}^-:=0$. When an edge $e$ merges two components $U_1$ and $U_2$ that do not contain $0$, their union has formation cost $c_{U_1\cup U_2}^-:=c(e)$. When a component $U$ next merges along an edge $e$, we set $c_U^+:=c(e)$. The difference $\gamma_U:=c_U^+-c_U^-$ is its \emph{lifetime}. We retain the components with positive lifetimes in a family $\mathcal K$, call them \emph{Kruskal groups}, and use their lifetimes as entry costs. Algorithm~\ref{alg:kruskal} in Section~\ref{ec:kruskal} of the e-companion gives the construction.
\end{enumerate}

\begin{theorem}[Disjoint-group and MST certificates]
\label{thm:entry}
Let $N$ be an \textit{ng}-set collection.
\begin{enumerate}
    \item[(a)] The groups and weights of construction~(i) form an entry-cost certificate.
    \item[(b)] Under symmetric costs, the Kruskal groups and lifetimes of construction~(ii) form an entry-cost certificate with $\sum_{U\in\mathcal K}\gamma_U=T$; consequently, $z_E\geq T$ and $z_N\geq T-\sum_{U\in\mathcal K:U\text{ has no hub}}\gamma_U$.
\end{enumerate}
\end{theorem}
\proof{Proof.} See Section~\ref{ec:proofEntry} of the e-companion.\Halmos\endproof

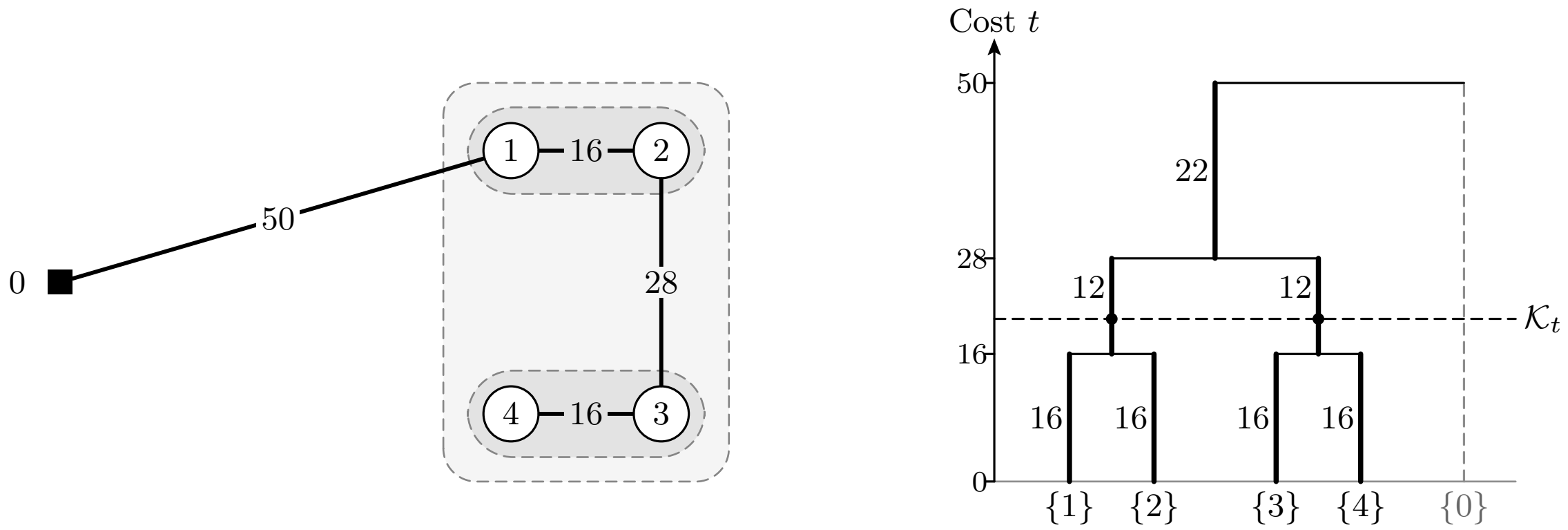
\begin{figure}[htbp]
\centering
\caption{Minimum spanning tree, Kruskal groups, and threshold slicing on the four-customer CVRP instance.}
\label{fig:kruskal}
\smallskip
\begin{tikzpicture}[ngfig]
\begin{scope}[ngunit]
  \draw[grp,rounded corners=9pt] (40.8,-21.2) rectangle (71.2,21.2);
  \draw[subgrp,rounded corners=12.4pt] (43.4,9.4) rectangle (68.6,18.6);
  \draw[subgrp,rounded corners=12.4pt] (43.4,-18.6) rectangle (68.6,-9.4);
  \node[depot,label={[label distance=2pt]left:$0$}] (a0) at (0,0) {};
  \node[cust] (a1) at (48,14) {1};
  \node[cust] (a2) at (64,14) {2};
  \node[cust] (a3) at (64,-14) {3};
  \node[cust] (a4) at (48,-14) {4};
  \draw[treeedge] (a0) -- node[elabel] {$50$} (a1);
  \draw[treeedge] (a1) -- node[elabel,fill=black!11] {$16$} (a2);
  \draw[treeedge] (a2) -- node[elabel,fill=black!4] {$28$} (a3);
  \draw[treeedge] (a3) -- node[elabel,fill=black!11] {$16$} (a4);
  \node[sublabel] at (32.7,-32) {(a) Spanning tree and Kruskal groups};
\end{scope}
\begin{scope}[xshift=8.95cm,x=0.9cm,y=0.0763cm,shift={(0,-25)}]
  \draw[line width=0.5pt,black!45] (0,0) -- (5.55,0);
  \draw[->,line width=0.6pt] (0,0) -- (0,55.6) node[above,inner sep=1.5pt] {Cost $t$};
  \foreach \t in {0,16,28,50}
    {\draw[line width=0.6pt] (-0.1,\t) -- (0,\t) node[left=1.5pt,inner sep=0pt,ticklabel] {$\t$};}
  \foreach \x/\v in {0.8/1,1.7/2,3.0/3,3.9/4} {
    \draw[line width=1.4pt] (\x,0) -- (\x,16);
    \node[anchor=east,inner sep=1.5pt] at (\x,8) {$16$};
    \node[anchor=north,inner sep=2.5pt] at (\x,0) {$\{\v\}$};
  }
  \draw[line width=0.6pt] (0.8,16) -- (1.7,16);
  \draw[line width=0.6pt] (3.0,16) -- (3.9,16);
  \draw[line width=1.4pt] (1.25,16) -- (1.25,28);
  \draw[line width=1.4pt] (3.45,16) -- (3.45,28);
  \node[anchor=east,inner sep=1.5pt] at (1.25,24.4) {$12$};
  \node[anchor=east,inner sep=1.5pt] at (3.45,24.4) {$12$};
  \draw[line width=0.6pt] (1.25,28) -- (3.45,28);
  \draw[line width=1.4pt] (2.35,28) -- (2.35,50);
  \node[anchor=east,inner sep=1.5pt] at (2.35,39) {$22$};
  \draw[densely dashed,line width=0.6pt,black!45] (5.0,0) -- (5.0,50);
  \draw[line width=0.6pt] (2.35,50) -- (5.0,50);
  \node[anchor=north,inner sep=2.5pt,text=black!60] at (5.0,0) {$\{0\}$};
  \draw[densely dashed,line width=0.6pt] (0,20.4) -- (5.55,20.4) node[right,inner sep=2pt] {$\mathcal K_t$};
  \fill (1.25,20.4) circle (1.6pt);
  \fill (3.45,20.4) circle (1.6pt);
  \node[sublabel] at (2.78,-12.74) {(b) Merge hierarchy and lifetimes};
\end{scope}
\end{tikzpicture}

\smallskip
\begin{minipage}{\textwidth}
\footnotesize\baselineskip=10.5pt
\emph{Note.} In panel~(a), each tree edge is labeled by its Euclidean length, and dashed outlines mark the nonsingleton Kruskal groups. In panel~(b), each solid vertical bar spans $[c_U^-,c_U^+)$ and is labeled with the lifetime $\gamma_U$. The dashed vertical line tracks $\{0\}$, and the dashed horizontal line marks the active groups $\mathcal K_t$ for $t\in(16,28)$.
\end{minipage}
\end{figure}

Kruskal lifetimes allow us to charge entries into nested groups without counting the same travel cost twice. In Figure~\ref{fig:kruskal}(b), a horizontal line at height $t$ identifies the active groups $\mathcal K_t:=\{U\in\mathcal K:c_U^-\leq t<c_U^+\}$. These groups are disjoint because they are distinct components of the subgraph formed by the MST edges of cost at most $t$. Each stay of a sequence $s$ in an active group begins with an arc traversal of cost greater than $t$, and each traversal can enter at most one active group. Integrating the number of such stays over $t\geq 0$ assigns each stay in $U$ a charge of $\gamma_U$, and integrating the number of such traversals bounds the total charge by $c(s)$. By Theorem~\ref{thm:hubs}(a), every Kruskal group with a hub receives at least one entry in any feasible master solution and thus contributes its lifetime $\gamma_U$ to the bound in Theorem~\ref{thm:entry}(b).

In Figure~\ref{fig:kruskal}, entering the outer cluster $\{1,2,3,4\}$ along $\{0,1\}$ also enters $\{1,2\}$ and $\{1\}$. These two smaller groups already contribute entry charges of $12$ and $16$, so the outer cluster receives only the remaining charge $\gamma_{\{1,2,3,4\}}=50-28=22$. With demands $(q_1,q_2,q_3,q_4)=(1,2,1,3)$ and capacity $Q=5$, every Kruskal group has a hub. Customer~$4$ is a hub of both $\{3,4\}$ and $\{1,2,3,4\}$, and either customer in $\{1,2\}$ is a hub because $N_1=N_2=\{1,2\}$. Theorem~\ref{thm:entry}(b) therefore gives $z_N\geq T=110$.

With unit demands and $Q=8$, as in Figure~\ref{fig:regimes}(b), the outer cluster loses its hub. In this case, the elementary bound is $z_E=160$, whereas the \textit{ng}-bound is $z_N=124$. The missing hub reduces the guarantee in Theorem~\ref{thm:entry}(b) by $22$, the lifetime of the cluster. Proposition~\ref{prop:entry} still accounts for the $4/8$ entries required by capacity, so the loss in that guarantee is only $\gamma_{\{1,2,3,4\}}(1-4/8)=11$. Adding customer~$4$ to $N_1$ and $N_2$ restores a hub and recovers $z_{N^+}=z_E=160$.

Because Kruskal's algorithm only merges components, any two groups in $\mathcal K$ are either disjoint or one contains the other. A family of sets with this property is called \emph{laminar}. We exploit this structure next to establish hubs across nested groups.

\subsection{Hub Augmentation and Fixed-Size Hub Selection}
\label{sec:crowded}

By Proposition~\ref{prop:entry}, a hub protects the entry cost of a group, yet small \textit{ng}-sets can leave large subgroups without a hub even when the full group has one.

\begin{proposition}[Hub-free subsets under small \textnormal{\textit{ng}}-sets]\label{prop:small}
Let $N$ be an \textit{ng}-set collection and $U\subseteq V$ a set of $m$ items with $(u,v)\in\Phi$ for all distinct $u,v\in U$. If $|N_v|\leq k<m$ for all $v\in U$, then $U$ contains a subset of at least $m-k+1$ items without a hub. The subgraph of $\Lambda_N$ induced by $U$ is acyclic if and only if $U$ admits an ordering $u_1,\ldots,u_m$ such that $\{u_1,\ldots,u_j\}\subseteq N_{u_j}$ for all $j$.
\end{proposition}
\proof{Proof.} See Section~\ref{ec:proofSmall} of the e-companion.\Halmos\endproof

Proposition~\ref{prop:small} shows that enforcing $e_\lambda(U)\geq 1$ through a single hub requires only $m-1$ inclusions ($u\in N_v$ for $v\in U\setminus\{u\}$), whereas acyclicity requires at least $m(m-1)/2$ inclusions and full elementarity within $U$ requires $m(m-1)$. Distance-based \textit{ng}-sets guarantee a hub in a well-separated group only when the group is sufficiently small.

\begin{proposition}[Guarantees and limitations of distance-based \textnormal{\textit{ng}}-sets]
\label{prop:nearest}
Consider an \textit{ng}-set size limit $k\geq 1$ and $N=N^{\mathrm{dis}}$.
\begin{enumerate}
    \item[(a)] Let $U\subseteq V$ have at most $k$ items, and suppose that $r(u,v)<r(w,v)$ for all distinct $u,v\in U$ and all $w\notin U$. Then there are no leaks within $U$, and every nonempty subset of $U$ has a hub.
    \item[(b)] For every integer $\beta\geq 2$ and every $\varepsilon>0$, there exists a routing instance with $2k$ customers and a visit limit as its only resource constraint such that $z_N\leq(1/\beta+\varepsilon)z_E$.
\end{enumerate}
\end{proposition}
\proof{Proof.} See Section~\ref{ec:proofNearest} of the e-companion.\Halmos\endproof

Under a visit limit $Q$, Proposition~\ref{prop:nearest}(a), Theorem~\ref{thm:hubs}(a), and Proposition~\ref{prop:entry} imply that a well-separated group $U$ can receive less than one entry only if $k<|U|<Q$, that is, only if the group is crowded, with more items than an \textit{ng}-set can hold but fewer items than the visit limit.

\paragraph{Hub augmentation.}
Algorithm~\ref{alg:hubs} establishes hubs by adding a small number of items to existing \textit{ng}-sets. Let $\mathcal F$ be any laminar family of nonempty subsets of $V$, such as the Kruskal groups $\mathcal K$.

\begin{algorithm}[htbp]
\caption{Hub augmentation}
\label{alg:hubs}
\setlength{\linewidth}{\hsize}
\setlength{\columnwidth}{\linewidth}
\small
\linespread{1.}\selectfont
\DontPrintSemicolon
\KwIn{Initial \textit{ng}-sets $N$, $2$-cycle digraph $\Phi$, and laminar family $\mathcal F$.}
\KwOut{Augmented hub-based \textit{ng}-sets $N^+$ and hubs $h(U)$ for $U\in\mathcal F$.}
$N^+_v\leftarrow N_v\;\;(\forall v\in V)$\;
\For{each $U\in\mathcal F$ in nondecreasing order of $|U|$}{
    \eIf{$U$ has a hub under $N^+$}{
        Assign any existing hub to $h(U)$\;
    }{
        \eIf{$U$ contains a proper subset in $\mathcal F$}{
            Select $U'\in\arg\max\{|U''|:U''\in\mathcal F,\ U''\subsetneq U\}$\;
            $h(U)\leftarrow h(U')$\;
        }{
            Assign any item in $U$ to $h(U)$\;
        }
        $N^+_v\leftarrow N^+_v\cup\{h(U)\}\;\;(\forall v\in U\text{ with }(h(U),v)\in\Phi)$\;
    }
}
\Return $N^+$ and $(h(U))_{U\in\mathcal F}$\;
\end{algorithm}

When initialized with $N^{\mathrm{cyc}}$, Algorithm~\ref{alg:hubs} yields the \emph{augmented hub-based \textit{ng}-sets} $N^{\mathrm{cyc+hub}}$, adding an item only when the corresponding $2$-cycle is feasible so no \textit{ng}-set slots are wasted.

\begin{theorem}[Size and bound guarantees of hub augmentation]
\label{thm:anchors}
\begin{enumerate}
    \item[(a)] For every \textit{ng}-set collection $N$ and every laminar family $\mathcal F$, the collection $N^+$ satisfies $N_v\subseteq N^+_v$ and $|N^+_v|\leq|N_v|+\lfloor\log_2 n\rfloor$ for every $v\in V$, and every set in $\mathcal F$ has a hub under $N^+$. Consequently, for any entry-cost certificate on $\mathcal F$,
    \[
        z_{N^+}\geq\max\left\{z_N,\sum_{U\in\mathcal F}\gamma_U\right\}.
    \]
    \item[(b)] Suppose the costs are symmetric, the feasible sequences are those with at most $Q$ visits, and $\mathcal F$ is the family of Kruskal groups. Then the integer optimal value $z^\star$ of Eq.~\eqref{eq:master} over $\mathcal S_E$ satisfies $z^\star\leq 3z_{N^+}$ for every initial collection $N$.
\end{enumerate}
\end{theorem}
\proof{Proof.} See Section~\ref{ec:proofAnchors} of the e-companion.\Halmos\endproof

In part~(a), reusing the hub of the largest subgroup $U'$ leaves the \textit{ng}-sets of its members unchanged. By laminarity, for any fixed $v\in V$, successive groups adding a new hub to $N^+_v$ at least double in size, yielding at most $\lfloor\log_2 n\rfloor$ added items. In Table~\ref{tab:xmlgain}, each XML100 configuration adds at most $1.20$ items per \textit{ng}-set on average. Under symmetric costs and a visit limit, part~(b) gives a constant-factor guarantee impossible for fixed-size distance-based \textit{ng}-sets (Proposition~\ref{prop:nearest}(b)).

\paragraph{Hub selection under fixed \textit{ng}-set sizes.}
When \textit{ng}-set sizes cannot be increased, we must decide which groups should receive hubs. By Proposition~\ref{prop:entry}, under a visit limit $Q$, establishing a hub in a Kruskal group $U$ increases its guaranteed contribution to the lower bound by $w_U:=\gamma_U(1-|U|/Q)^+$.

Under a complete $2$-cycle digraph $\Phi$, Algorithm~\ref{alg:budget} maximizes $\sum w_U$ over hub-protected groups in $O(n^2)$ time by extending any laminar family $\mathcal F$ with zero-weight sets to a binary tree $\mathcal F'$ and running a bottom-up DP. For each $U\in\mathcal F'$ and integer $t\geq 0$, let $\Omega_U(t)$ denote the maximum total weight of hub-protected sets in $U$ when every item in $U$ reserves $t$ \textit{ng}-set slots for items outside $U$, and let $\Psi_U(t)$ be this maximum when $U$ requires a hub. For a set $U$ with children $U_1$ and $U_2$, choosing a hub $h\in U_1$ makes it a hub of $U_1$ and takes one extra slot from each item in $U_2$.

\begin{algorithm}[htbp]
\caption{Hub selection under fixed \textit{ng}-set sizes}
\label{alg:budget}
\setlength{\linewidth}{\hsize}
\setlength{\columnwidth}{\linewidth}
\small
\linespread{1.}\selectfont
\DontPrintSemicolon
\KwIn{Laminar family $\mathcal F$ with weights $w_U\geq 0$, \textit{ng}-set size limits $k_v\geq 1$ for $v\in V$, and complete $2$-cycle digraph $\Phi$.}
\KwOut{Collection $N^{\mathrm{hub}}$ maximizing $\sum_{U\in\mathcal F:\,U\text{ has a hub}}w_U$ subject to $|N^{\mathrm{hub}}_v|\leq k_v$ for all $v\in V$.}
Extend $\mathcal F$ with zero-weight sets to a binary tree $\mathcal F'$ with $2n-1$ nodes\;
$k_v\leftarrow\min\{k_v,n\}$ and $N^{\mathrm{hub}}_v\leftarrow\{v\}$ for all $v\in V$\;
$k_{\max}\leftarrow\max_{v\in V}k_v$\;
\For{each $U\in\mathcal F'$ in bottom-up order and each $t\in\{0,\ldots,k_{\max}\}$}{
    \uIf{$t\geq\min_{v\in U}k_v$}{
        $\Psi_U(t)\leftarrow-\infty$, $\Omega_U(t)\leftarrow-\infty$\;
    }
    \uElseIf{$U=\{v\}$}{
        $\Psi_U(t)\leftarrow w_{\{v\}}$, $\Omega_U(t)\leftarrow w_{\{v\}}$\;
    }
    \Else{
        Let $U_1$ and $U_2$ be the two children of $U$\;
        $\Psi_U(t)\leftarrow w_U+\max\{\Psi_{U_1}(t)+\Omega_{U_2}(t+1),\ \Omega_{U_1}(t+1)+\Psi_{U_2}(t)\}$\;
        $\Omega_U(t)\leftarrow\max\{\Psi_U(t),\ \Omega_{U_1}(t)+\Omega_{U_2}(t)\}$\;
    }
}
Backtrack from $\Omega_V(0)$ following the maximizing branches\;
If a selected $\Psi_U(t)$ reuses hub $h$ from one child, add $h$ to all \textit{ng}-sets in the other child\;
\Return $N^{\mathrm{hub}}$\;
\end{algorithm}

Proposition~\ref{prop:budget} (Section~\ref{ec:budget}) proves the optimality and complexity of Algorithm~\ref{alg:budget} and shows that the problem becomes $\mathcal{NP}$-complete without laminarity. Unused slots in $N^{\mathrm{hub}}_v$ can be filled with items $u\in J(v)$ in nondecreasing order of the $2$-cycle cost $r(u,v)$.

\subsection{Interchangeable Items and the \textit{vc}-Relaxation}
\label{sec:interchangeable}

The approaches of Sections~\ref{sec:misplaced}--\ref{sec:crowded} still rely on remembering individual items. However, maintaining a memory set $M\subseteq N_v$ with $v\in M$ can create up to $2^{|N_v|-1}$ memory states at item $v$ for each resource state. This exponential growth raises a more fundamental question. Can we obtain a strong relaxation without remembering which individual items were visited?

Consider a group of \emph{interchangeable} items that can form $2$-cycles through one another at negligible cost, such as customers with colocated deliveries in the CVRP. Small \textit{ng}-sets may leave large subsets of the group without a hub (Proposition~\ref{prop:small}), allowing cycles within a single stay. Enlarging the \textit{ng}-sets can restrict these cycles but increases the number of memory states. An alternative is the \emph{visit-counting relaxation} (\textit{vc}-relaxation), which maintains a \emph{visit counter} tracking the number of visits during the current stay in the group rather than which items were visited. The counter allows at most as many visits per stay as the group has items.

Let $U_1,\ldots,U_r\subseteq V$ be pairwise disjoint groups to which we apply visit counters, with $m_j:=|U_j|$ and $U_{\mathrm{cnt}}:=\bigcup_{j=1}^r U_j$. Extending the labeling rules of Section~\ref{sec:ng}, we let each label maintain a memory pair $(M,b)$ alongside the problem-specific resource state (including the last visited item $u\in V_0$), where $M\subseteq V\setminus U_{\mathrm{cnt}}$ remembers items outside counted groups and $b\geq 0$ counts visits during the current stay in a counted group. Initially, $M=\emptyset$ and $b=0$, and extensions follow two rules.
\begin{enumerate}
    \item[(i)] \emph{Extension.} An extension to item $v\in V\setminus\{u\}$ is allowed if and only if $v\notin M$, the problem-specific constraints are satisfied, and, whenever $u,v\in U_j$ for some $j$, we have $b<m_j$.
    \item[(ii)] \emph{State update.} The extension updates the memory pair as $(M,b)\xrightarrow{v}(M',b')$, where $M'=(M\cap N_v)\cup(\{v\}\setminus U_{\mathrm{cnt}})$ and
    \[
        b'=
        \begin{cases}
            b+1, & \text{if } u,v\in U_j,\\
            1,   & \text{if } v\in U_j,\ u\notin U_j,\\
            0,   & \text{if } v\notin U_{\mathrm{cnt}},
        \end{cases}
    \]
    and updates the problem-specific state accordingly.
\end{enumerate}

\begin{figure}[htbp]
\centering
\caption{Two-site CVRP instance and memory representations.}
\label{fig:staycounter}
\smallskip
\begin{tikzpicture}[ngfig,
  st/.style={rectangle,rounded corners=2.5pt,draw,line width=0.5pt,fill=white,
    inner xsep=3pt,inner ysep=2.2pt},
  cst/.style={st,fill=black!11,minimum width=30pt}]
\begin{scope}
  \node[grp,rounded corners=7pt,minimum size=1.56cm] (S1) at (2.77,1.6) {};
  \node[grp,rounded corners=7pt,minimum size=1.56cm] (S2) at (2.77,-1.6) {};
  \node[depot,label={[label distance=2pt]left:$0$}] (d) at (0,0) {};
  \draw[line width=0.6pt] (d) -- node[elabel] {$1/2$} (S1);
  \draw[line width=0.6pt] (d) -- node[elabel] {$1/2$} (S2);
  \draw[line width=0.6pt] (S1) -- node[elabel] {$1/2$} (S2);
  \foreach \v/\dx/\dy in {1/-0.33/0.33,2/0.33/0.33,3/0.33/-0.33,4/-0.33/-0.33}
    {\node[cust] at (2.77+\dx,1.6+\dy) {\v};}
  \foreach \v/\dx/\dy in {5/-0.33/0.33,6/0.33/0.33,7/0.33/-0.33,8/-0.33/-0.33}
    {\node[cust] at (2.77+\dx,-1.6+\dy) {\v};}
  \node[anchor=west] at ([xshift=3pt]S1.east) {Site~1};
  \node[anchor=west] at ([xshift=3pt]S2.east) {Site~2};
  \node[sublabel] at (2.2,-3.25) {(a) Two-site instance ($m=4$, $Q=6$)};
\end{scope}
\begin{scope}[xshift=6.35cm,yshift=-1.95cm]
  \node at (3.55,4.0) {\textit{ng}-relaxation ($2^{m-1}=8$ states)};
  \draw[grp,rounded corners=3.5pt] (0.05,1.84) rectangle (1.03,2.48);
  \draw[grp,rounded corners=3.5pt] (1.43,1.84) rectangle (2.73,3.60);
  \draw[grp,rounded corners=3.5pt] (3.13,1.84) rectangle (4.73,3.60);
  \draw[grp,rounded corners=3.5pt] (5.13,1.84) rectangle (7.03,2.48);
  \node[st] at (0.54,2.16) {$\{1\}$};
  \node[st] at (2.08,3.28) {$\{1,2\}$};
  \node[st] at (2.08,2.72) {$\{1,3\}$};
  \node[st] at (2.08,2.16) {$\{1,4\}$};
  \node[st] at (3.93,3.28) {$\{1,2,3\}$};
  \node[st] at (3.93,2.72) {$\{1,2,4\}$};
  \node[st] at (3.93,2.16) {$\{1,3,4\}$};
  \node[st] at (6.08,2.16) {$\{1,2,3,4\}$};
  \foreach \x/\b in {0.54/1,2.08/2,3.93/3,6.08/4} {
    \node[cst] (c\b) at (\x,0.95) {$b=\b$};
    \draw[ngarc] (\x,1.84) -- (c\b.north);
  }
  \node at (3.55,0.3) {\textit{vc}-relaxation ($m=4$ states)};
  \node[sublabel] at (3.55,-1.30) {(b) Memory states at customer~$1$};
\end{scope}
\end{tikzpicture}

\smallskip
\begin{minipage}{\textwidth}
\footnotesize\baselineskip=10.5pt
\emph{Note.} Customers within each site are colocated with unit demands. In panel~(b), customers~$1$--$4$ remember one another, each upper box shows a memory set at customer~$1$, and the arrows group memory sets of equal size into the same visit count $b$, which resets to~$1$ on entering the other site.
\end{minipage}
\end{figure}
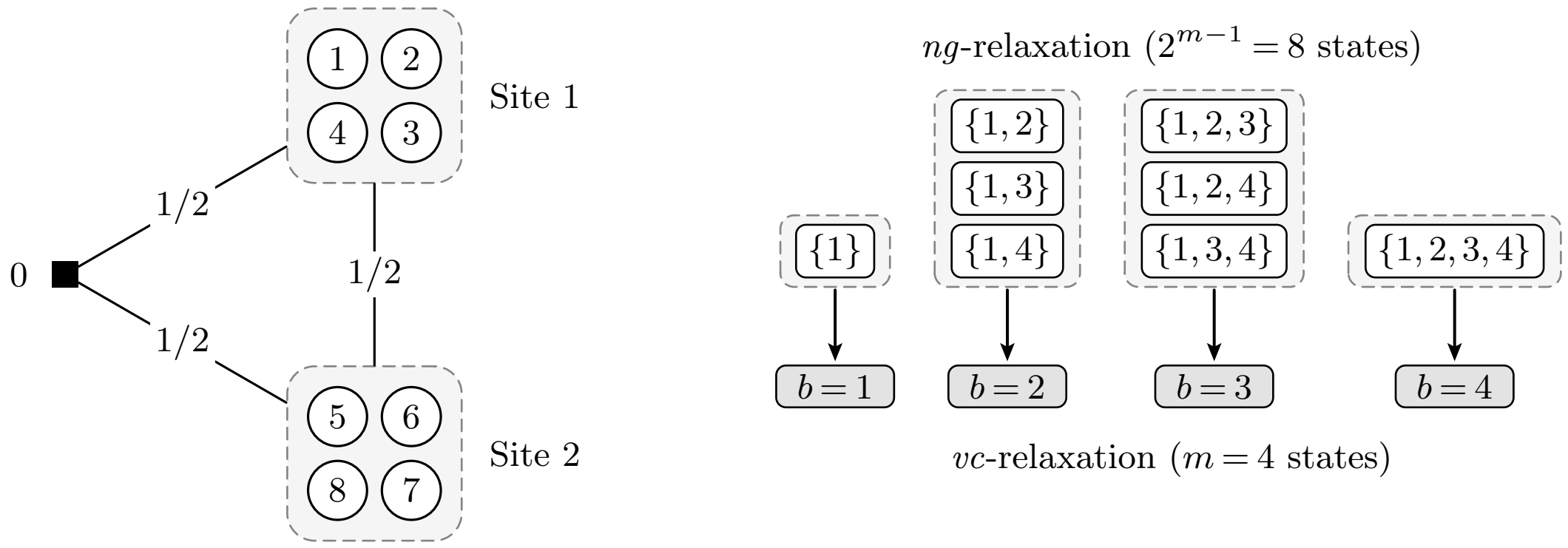

To illustrate the difference between remembering items and counting visits, consider the two-site CVRP instance in Figure~\ref{fig:staycounter}(a). Both sites are at distance $1/2$ from each other and from the depot. Each site contains $m$ colocated customers with unit demands, where $m\geq 2$ is even, and the vehicle capacity is $Q=3m/2$. A route visiting only one site costs $1$, whereas a route visiting both sites costs at least $3/2$. The elementary bound is $z_E=2$. We compare arbitrary \textit{ng}-sets $N$ with the \textit{vc}-relaxation allowing at most $m$ visits per stay per site (Figure~\ref{fig:staycounter}(b) shows $m=4$).

In Figure~\ref{fig:staycounter}(b), the partial routes $(2,1)$ and $(3,1)$ end at customer~$1$ with the same load and travel cost. Although $N_1=\{1,2,3,4\}$ is fixed, the corresponding memory sets $M$ are $\{1,2\}$ and $\{1,3\}$, respectively. Hence only $(3,1)$ can extend to customer~$2$ under the \textit{ng}-relaxation. Because customer~$1$ is always remembered, each subset of $\{2,3,4\}$ gives a distinct state ($2^3=8$ in total). The \textit{vc}-relaxation maps both routes to $b=2$, permitting extensions to customer~$2$ in both cases. Theorem~\ref{thm:counting} shows that the \textit{vc}-relaxation still attains $z_E$ on this instance.

\begin{theorem}[State-space requirements of \textnormal{\textit{ng}}-sets and the \textnormal{\textit{vc}}-relaxation]
\label{thm:counting}
Consider the two-site instance and let $\varepsilon\in[0,1/12)$.
\begin{enumerate}
    \item[(a)] For any \textit{ng}-set collection $N$, if $z_N\geq(1-\varepsilon)z_E$, then each site contains a set of at least $m(1-12\varepsilon)/(1-4\varepsilon)$ customers that pairwise remember one another. If such a set contains $m'$ customers, the DP has at least $2^{m'-1}$ reachable memory states at each of these customers.
    \item[(b)] The \textit{vc}-relaxation attains the elementary bound $z_E$ and requires only $m$ counter values.
\end{enumerate}
\end{theorem}
\proof{Proof.} See Section~\ref{ec:proofCounting} of the e-companion.\Halmos\endproof

Thus, exponential state growth cannot be avoided by better \textit{ng}-set selection alone.

The \textit{vc}-relaxation is a cardinality relaxation in the sense of \citet{christofides1981state-space}, applied separately to each stay. It is particularly suitable for well-separated customer groups with small internal travel costs, similar resource consumption, and comparable dual prices. When customers differ substantially in these characteristics, counting visits alone cannot prevent repeated visits to customers that are inexpensive to serve or have large dual prices. Standard \textit{ng}-sets may therefore still be needed. The labeling rules above allow us to combine visit counters for nearly interchangeable customers with cycle-based and hub-based \textit{ng}-sets for the remaining customers. Section~\ref{sec:counting} examines how the \textit{vc}-relaxation performs as customers become more spatially dispersed.

\section{Bound-Exactness and Bound Certificates}
\label{sec:strong}

Given the designs of Section~\ref{sec:weak}, how much memory does a given instance actually require? We next characterize when a single hub per group suffices, when cross-group memory is needed (Sections~\ref{sec:grouped}--\ref{sec:het}), and how to certify relaxation strength before full pricing (Sections~\ref{sec:cert}--\ref{sec:sharp}).

\subsection{Grouped Models with Homogeneous Resource Consumption}
\label{sec:grouped}

In the VRPTW, customers can be grouped both by geographical cluster and by service time window. Customers in the same cluster may have different windows, while nonoverlapping windows enforce an order on visits. We formalize these two partitions and their intersections below.

\begin{definition}[Groups, ordered bands, and cells]
For a hereditary model with item set $V$, we define the following three types of subsets.
\begin{enumerate}
    \item[(i)] \emph{Groups.} Given a partition $\{U_1,\ldots,U_G\}$ of $V$ into $G\geq 1$ nonempty subsets, each $U_g$ is a group.
    \item[(ii)] \emph{Ordered bands.} Given an ordered partition $(B_1,\ldots,B_P)$ of $V$ into $P\geq 1$ nonempty subsets, we call these subsets ordered bands if every feasible sequence $s=(v_1,\ldots,v_\ell)\in\mathcal S$ respects the band order, meaning that $v_j\in B_p$ and $v_k\in B_{p'}$ with $j<k$ imply $p\leq p'$.
    \item[(iii)] \emph{Cells.} Given a partition into groups and a partition into ordered bands, each nonempty intersection $C_{g,p}:=U_g\cap B_p$ is called a cell. Let $\mathcal C_p:=\{C_{g,p}:1\leq g\leq G,\ C_{g,p}\neq\emptyset\}$ denote the family of cells in band $B_p$ and $\mathcal C:=\bigcup_{p=1}^P\mathcal C_p$ the family of all cells.
\end{enumerate}
\end{definition}

In machine scheduling, groups similarly represent product families and bands represent ordered delivery windows. To understand how within-group and inter-group leaks affect the relaxation bound, we first consider a model with homogeneous resource consumption and costs.

\begin{definition}[Homogeneous grouped model]
A hereditary model with groups and ordered bands is called a \emph{homogeneous grouped model} if it satisfies the following conditions.
\begin{enumerate}
    \item[(i)] \emph{Group structure.} There are $G\geq 2$ groups, and $|U_g\cap B_p|=m$ for every $g\in\{1,\ldots,G\}$ and $p\in\{1,\ldots,P\}$, where $m\geq 1$.

    \item[(ii)] \emph{Resource constraints.} For an integer $1\leq q\leq G$, a sequence is feasible if it respects the band order and makes at most $qm$ visits in each band.

    \item[(iii)] \emph{Costs.} The opening cost is constant, with $c(0,u)+c(v,0)=\rho$ for all $u,v\in V$. For distinct items $u$ and $v$, the transition cost is $c(u,v)=\sigma_{\mathrm{in}}$ if they belong to the same group and $c(u,v)=\sigma_{\mathrm{out}}$ otherwise, where $\sigma_{\mathrm{in}}\leq\sigma_{\mathrm{out}}$ and $\rho\geq\sigma_{\mathrm{in}}+P(\sigma_{\mathrm{out}}-\sigma_{\mathrm{in}})$.
\end{enumerate}
\end{definition}

The following theorem relates bound-exactness in this model to hubs and within-group leaks.

\begin{theorem}[Bound-exactness in homogeneous grouped models]
\label{thm:grouped}
Consider a homogeneous grouped model with \textit{ng}-set collection $N$.
\begin{enumerate}
    \item[(a)] The relaxation gap satisfies
\[
    z_E-z_N=
    \begin{cases}
        0, & \text{if every cell has a hub},\\[2pt]
        PG(1-1/q)(\sigma_{\mathrm{out}}-\sigma_{\mathrm{in}}),
        & \text{if no cell has a hub}.
    \end{cases}
\]
In particular, bound-exactness can be achieved even if all feasible $2$-cycles between groups are leaks, of which there are $PG(G-1)m^2$ when $qm\geq 3$.
    \item[(b)] Suppose $P=1$, and replace the visit limit $qm$ by $Q$, where $3\leq Q\leq Gm$. If there are no leaks within any group, then $z_N=z_E$, even if all $G(G-1)m^2$ feasible $2$-cycles between groups are leaks. Now consider $Q=qm+m_0$ with integers $1\leq q<G$ and $1\leq m_0<m$. If $\sigma_{\mathrm{out}}>\sigma_{\mathrm{in}}$ and $\rho-\sigma_{\mathrm{in}}>(qm/m_0-q+1)(\sigma_{\mathrm{out}}-\sigma_{\mathrm{in}})$, then $z_N<z_E$ whenever $|N_v|<m$ for all $v\in V$.
\end{enumerate}
\end{theorem}
\proof{Proof.} See Section~\ref{ec:proofGrouped} of the e-companion.\Halmos\endproof

In part~(a), revisiting a hub requires leaving its cell and paying $\sigma_{\mathrm{out}}$ upon re-entry. Without a hub, as in Theorem~\ref{thm:hubs}(b), a column can visit every member of a cell $q$ times in one stay with weight $1/q$, avoiding a fraction $1-1/q$ of elementary entries and saving $\sigma_{\mathrm{out}}-\sigma_{\mathrm{in}}$ on each.

Part~(b) shows the limitation of a single hub per group when $Q$ is not a multiple of $m$. In the CVRP with unit demands, a route visiting $q$ complete groups has remaining capacity $m_0$; an elementary route must enter another group to use it, whereas a nonelementary route may revisit customers inside a group already entered. By Proposition~\ref{prop:small}, \textit{ng}-sets smaller than $m$ leave a hub-free subset within each group, permitting such savings under the cost condition in part~(b).

\subsection{Grouped Models with Heterogeneous Resource Consumption}
\label{sec:het}

In the VRPTW, customers within the same geographical cluster often have different service durations. We next examine whether inter-group leaks weaken the relaxation under heterogeneous resource consumption and when additional \textit{ng}-set inclusions restore exactness.

By repeatedly visiting customers with short service durations, a nonelementary route may accommodate more visits within the same time limit than an elementary route. Since each repeated visit contributes to customer coverage in the master problem, a fractional solution may require a smaller total route weight, thereby reducing the total opening cost. To understand when these savings outweigh the cost of traveling between groups, we introduce the following model.

\begin{definition}[Two-speed grouped model]
A single-band ($P=1$) hereditary model is called a \emph{two-speed grouped model} if it satisfies the following conditions.
\begin{enumerate}
    \item[(i)] \emph{Group structure.} There are two groups $U_1=\{f_1,h_1\}$ and $U_2=\{f_2,h_2\}$. Each group contains a fast item $f_g$ of duration $d_f>0$ and a slow item $h_g$ of duration $d_s>d_f$.

    \item[(ii)] \emph{Resource constraints.} The transition time $\tau(u,v)$ between distinct items is $\tau_{\mathrm{in}}\geq 0$ within a group and $\tau_{\mathrm{out}}\geq\tau_{\mathrm{in}}$ between groups. Every visit must start within the time window $[0,W]$. Thus, a sequence $s=(v_1,\ldots,v_\ell)$ is feasible if and only if $\sum_{j=1}^{\ell-1}(d_{v_j}+\tau(v_j,v_{j+1}))\leq W$. The time window satisfies
    \begin{equation}
        \max\{d_s+\tau_{\mathrm{out}},\,
        2d_f+\tau_{\mathrm{in}}+\tau_{\mathrm{out}}\}
        \leq W<
        \min\{d_f+d_s+\tau_{\mathrm{in}}+\tau_{\mathrm{out}},\,
        4d_f+\tau_{\mathrm{in}}+3\tau_{\mathrm{out}}\}.
        \label{eq:window}
    \end{equation}

    \item[(iii)] \emph{Costs.} Each sequence incurs a constant opening cost $c(0,u)+c(v,0)=\rho\geq\sigma_{\mathrm{out}}$ for all $u,v\in V$. The transition cost between distinct items is $\sigma_{\mathrm{in}}$ within a group and $\sigma_{\mathrm{out}}>\sigma_{\mathrm{in}}$ between groups.
\end{enumerate}
\end{definition}

In the VRPTW, the two groups represent customer clusters. The lower bound in Eq.~\eqref{eq:window} makes every two-customer route feasible, as well as the three-customer routes $(f_1,f_2,h_2)$ and $(f_2,f_1,h_1)$. Suppose there are no leaks within groups. The first term of the upper bound then requires any slow customer in a feasible \textit{ng}-route with at least three visits to be served last. An elementary route therefore cannot visit all four customers, since both of its slow customers would have to be served last. The second term of the upper bound rules out \textit{ng}-routes with more than four visits. However, inter-group leaks may still allow four visits by repeating fast customers.

\begin{proposition}[Opening-cost threshold in the two-speed model]
\label{prop:twospeed}
In the two-speed model, let $N$ be an \textit{ng}-set collection with no leaks within either group, and define $\rho^\star:=3\sigma_{\mathrm{out}}-2\sigma_{\mathrm{in}}$. The elementary bound is $z_E=\min\{2(\rho+\sigma_{\mathrm{in}}),\,\frac{3}{2}(\rho+\sigma_{\mathrm{out}})+\sigma_{\mathrm{in}}\}$.
\begin{enumerate}
    \item[(a)] If $W<3d_f+\tau_{\mathrm{in}}+2\tau_{\mathrm{out}}$, or if $f_1\in N_{f_2}$ or $f_2\in N_{f_1}$, then $z_N=z_E$ for all $\rho\geq\sigma_{\mathrm{out}}$.

    \item[(b)] If $W\geq 3d_f+\tau_{\mathrm{in}}+2\tau_{\mathrm{out}}$, $f_1\notin N_{f_2}$, and $f_2\notin N_{f_1}$, then
    \[
        z_E-z_N=
        \begin{cases}
            0, & \sigma_{\mathrm{out}}\leq\rho\leq\rho^\star,\\[2pt]
            (\rho-\rho^\star)/6, & \rho>\rho^\star.
        \end{cases}
    \]
\end{enumerate}
\end{proposition}
\proof{Proof.} See Section~\ref{ec:proofTwospeed} of the e-companion.\Halmos\endproof

\begin{figure}[htbp]
\centering
\caption{Two fractional covers in the two-speed model.}
\label{fig:twospeed}
\smallskip
\begin{tikzpicture}[ngfig,x=0.58cm,y=0.72cm]
\newcommand{\job}[5]{\draw[line width=0.6pt,fill=#5] (#1,#3-0.29) rectangle (#2,#3+0.29);
  \node[inner sep=1.2pt] at ({(#1+#2)/2},#3) {$#4$};}
\newcommand{\rjob}[5]{\draw[line width=1.4pt,fill=#5] (#1,#3-0.29) rectangle (#2,#3+0.29);
  \node[inner sep=1.2pt] at ({(#1+#2)/2},#3) {$#4$};}
\newcommand{\timeaxis}{\draw[line width=0.6pt] (0,-0.6) -- (9.5,-0.6);
  \foreach \x in {0,2,4,6,8}
    {\draw[line width=0.6pt] (\x,-0.6) -- (\x,-0.7) node[below,inner sep=2pt,ticklabel] {$\x$};}}
\newcommand{\deadline}{\draw[line width=0.8pt,densely dashed] (5.5,-0.6) -- (5.5,2.5) node[above,inner sep=2pt] {$W$};}
\begin{scope}
  \deadline
  \node[anchor=east] at (-0.2,2) {$1/2$};
  \node[anchor=east] at (-0.2,1) {$1/2$};
  \node[anchor=east] at (-0.2,0) {$1/2$};
  \job{0}{1}{2}{f_1}{black!15}
  \job{2}{3}{2}{f_2}{white}
  \job{3.25}{7.25}{2}{h_2}{white}
  \job{0}{1}{1}{f_2}{white}
  \job{2}{3}{1}{f_1}{black!15}
  \job{3.25}{7.25}{1}{h_1}{black!15}
  \job{0}{4}{0}{h_1}{black!15}
  \job{5}{9}{0}{h_2}{white}
  \timeaxis
  \node[sublabel] at (4.75,-1.95) {(a) Elementary cover ($\sum_s\lambda_s=3/2$)};
\end{scope}
\begin{scope}[xshift=7.6cm]
  \deadline
  \node[anchor=east] at (-0.2,2) {$1/3$};
  \node[anchor=east] at (-0.2,1) {$1/3$};
  \node[anchor=east] at (-0.2,0) {$2/3$};
  \job{0}{1}{2}{f_1}{black!15}
  \job{2}{3}{2}{f_2}{white}
  \rjob{4}{5}{2}{f_1}{black!15}
  \job{5.25}{9.25}{2}{h_1}{black!15}
  \job{0}{1}{1}{f_2}{white}
  \job{2}{3}{1}{f_1}{black!15}
  \rjob{4}{5}{1}{f_2}{white}
  \job{5.25}{9.25}{1}{h_2}{white}
  \job{0}{4}{0}{h_1}{black!15}
  \job{5}{9}{0}{h_2}{white}
  \timeaxis
  \node[sublabel] at (4.75,-1.95) {(b) Relaxed cover ($\sum_s\lambda_s=4/3$)};
\end{scope}
\end{tikzpicture}

\smallskip
\begin{minipage}{\textwidth}
\footnotesize\baselineskip=10.5pt
\emph{Note.} Parameters are $d_f=1$, $d_s=4$, $\tau_{\mathrm{in}}=1/4$, $\tau_{\mathrm{out}}=1$, and $W=11/2$. Each row represents a column, with its weight shown on the left. Gray and white blocks show visits to items in $U_1$ and $U_2$, respectively, from start to completion, and thick borders highlight repeated fast-item visits. The dashed line marks the latest allowed start time $W$.
\end{minipage}
\end{figure}
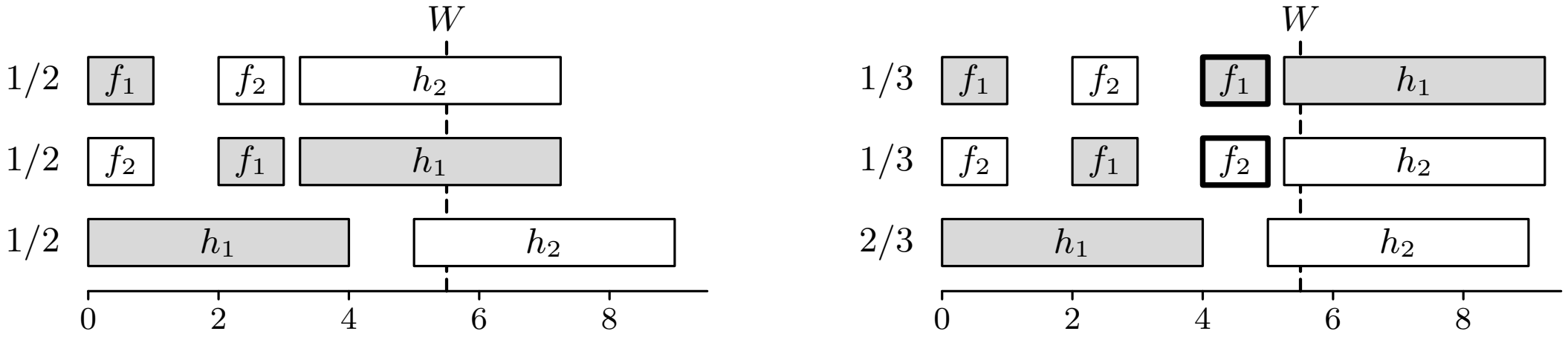

Proposition~\ref{prop:twospeed} shows two differences from the homogeneous setting of Section~\ref{sec:grouped}. First, inter-group leaks can weaken the bound even when all leaks within groups are closed. Figure~\ref{fig:twospeed} illustrates why. When $W\geq 3d_f+\tau_{\mathrm{in}}+2\tau_{\mathrm{out}}$, the sequences $(f_1,f_2,f_1,h_1)$ and $(f_2,f_1,f_2,h_2)$ are feasible. The elementary solution in Figure~\ref{fig:twospeed}(a) has total column weight $3/2$ and costs $\frac{3}{2}(\rho+\sigma_{\mathrm{out}})+\sigma_{\mathrm{in}}$, attaining $z_E$ when $\rho\geq\rho^\star$. If $f_1$ and $f_2$ forget each other, the relaxation admits the solution in Figure~\ref{fig:twospeed}(b). Here $f_1$ appears twice in the first row and once in the second, giving coverage $2(1/3)+1/3=1$. The first and third rows give $h_1$ coverage $1/3+2/3=1$. By symmetry, $f_2$ and $h_2$ also have unit coverage. Thus the total column weight drops from $3/2$ to $4/3$, at cost $\frac{4}{3}\rho+2\sigma_{\mathrm{out}}+\frac{2}{3}\sigma_{\mathrm{in}}$. Compared with the elementary solution, the relaxed solution saves $\rho/6$ in opening costs while adding $\sigma_{\mathrm{out}}/2-\sigma_{\mathrm{in}}/3$ in transition costs. When $\rho>\rho^\star$, the opening-cost savings outweigh the added transition costs, and the bound becomes strictly weaker.

Second, restoring bound-exactness does not require closing both leaks between the fast items. Suppose $f_1\notin N_{f_2}$ but $f_2\in N_{f_1}$. Although the sequence $(f_1,f_2,f_1,h_1)$ remains admissible, no feasible \textit{ng}-sequence can repeat $f_2$. Consequently, each column can account for at most two visits to the three items $\{f_2,h_1,h_2\}$, and the total column weight must be at least $3/2$. Under heterogeneous resource consumption, even one cross-group \textit{ng}-set inclusion can thus restore bound-exactness. By contrast, \textit{ng}-sets restricted to single groups leave both leaks open.

\subsection{Tree-Based Bound Certificate}
\label{sec:cert}

We next extend the analysis to general hereditary models with groups and ordered bands, allowing costs and resource consumption to vary across items. Our goal is to develop a bound certificate that evaluates an \textit{ng}-set collection $N$ without solving the full pricing or master problem.

Extending the notation of Section~\ref{sec:grouped}, let $\rho_{\min}:=\min_{u\in V}c(0,u)+\min_{v\in V}c(v,0)$ be a lower bound on the opening cost of a sequence. Let $\sigma_{\mathrm{in}}$ and $\sigma_{\mathrm{out}}$ denote lower bounds on the transition costs between distinct items within and between groups, respectively, with $0\leq\sigma_{\mathrm{in}}\leq\sigma_{\mathrm{out}}$ and $\sigma_{\mathrm{in}}\leq\rho_{\min}$. For a given \textit{ng}-set collection $N$, let $K_p\geq 1$ be an upper bound on the number of visits a sequence in $\mathcal S_N$ can make in band $B_p$, and let $\zeta_{\min}$ be a lower bound on the total column weight $\sum_{s\in\mathcal S_N}\lambda_s$ of any feasible master solution. For example, $\zeta_{\min}=\max_p |B_p|/K_p$ is a valid choice.

The certificate allocates costs between cell entries and sequence opening without counting the same cost twice. A sequence visiting all $P$ bands incurs at least $\rho_{\min}+(P-1)\sigma_{\mathrm{in}}$ in opening costs and transitions between bands. We use this amount to assign a charge $\bar\sigma$ to the first cell entry in each band and retain a residual opening charge $\omega$. Specifically, we define
\[
    \bar\sigma:=\min\left\{\sigma_{\mathrm{out}},\,\sigma_{\mathrm{in}}+\frac{\rho_{\min}-\sigma_{\mathrm{in}}}{P}\right\},
    \qquad
    \omega:=\bigl(\rho_{\min}-\sigma_{\mathrm{in}}-P(\sigma_{\mathrm{out}}-\sigma_{\mathrm{in}})\bigr)^+.
\]
These charges satisfy $P\bar\sigma+\omega=\rho_{\min}+(P-1)\sigma_{\mathrm{in}}$. The charges also remain valid for a sequence visiting $P'\leq P$ bands, since $P'\bar\sigma+\omega\leq\rho_{\min}+(P'-1)\sigma_{\mathrm{in}}$. Any additional cell entry within a band uses an inter-group transition costing at least $\sigma_{\mathrm{out}}\geq\bar\sigma$.

To account for the transition costs within each cell $C\in\mathcal C$, we apply the Kruskal-group construction of Section~\ref{sec:hubs} to an undirected graph on $C\cup\{0'\}$, where $0'$ is an artificial start state. Each edge $\{u,v\}$ within $C$ has cost $\min\{c(u,v),c(v,u)\}$, and each edge connecting $0'$ to an item in $C$ has cost $\bar\sigma$. Let $\mathcal K(C)$ denote the resulting family of Kruskal groups with lifetimes $\gamma_U$. For each Kruskal group $U$, set $\mathbf 1_N(U)=1$ if $U$ has a hub under $N$ and $\mathbf 1_N(U)=0$ otherwise.

\begin{proposition}[Tree-based bound certificate]
\label{prop:certificate}
Let $N$ be an \textit{ng}-set collection. Given the bounds $K_p$ and $\zeta_{\min}$ defined above, we have $z_N\geq L(N)$, where
\begin{equation}
    L(N):=\omega\,\zeta_{\min}
    +\sum_{p=1}^P\sum_{C\in\mathcal C_p}\sum_{U\in\mathcal K(C)}
    \gamma_U\max\left\{\mathbf 1_N(U),\frac{|U|}{K_p}\right\}.
    \label{eq:grouped}
\end{equation}
For any upper bound $\bar z_E\geq z_E$, $z_E-z_N\leq\bar z_E-L(N)$ and, if $L(N)>0$, $z_E/z_N\leq\bar z_E/L(N)$. In the homogeneous grouped model with a hub in every cell, $L(N)=z_N=z_E$ when $\sigma_{\mathrm{in}}$ and $\sigma_{\mathrm{out}}$ are its within-group and between-group transition costs, $K_p=qm$, and $\zeta_{\min}=G/q$.
\end{proposition}
\proof{Proof.} See Section~\ref{ec:proofCertificate} of the e-companion.\Halmos\endproof

In Eq.~\eqref{eq:grouped}, establishing a hub in a group $U$ with $|U|<K_p$ raises its contribution by $\gamma_U(1-|U|/K_p)$. Combined with a heuristic elementary upper bound $\bar z_E$, Proposition~\ref{prop:certificate} bounds relaxation loss via $z_E-z_N\leq\bar z_E-L(N)$ before column generation begins (evaluated in Section~\ref{sec:mssc_cert}).

\subsection{Band-Based Bound Certificate}
\label{sec:sharp}

The two-speed model in Section~\ref{sec:het} illustrates how repeated visits to items with short durations can reduce the total opening cost at the expense of additional transitions between groups. We now account for these transitions to strengthen the certificate in Proposition~\ref{prop:certificate}.

Suppose there are no leaks within any cell. Every item in a cell $C$ is then a hub of $C$, so we may choose any $h_C\in C$ as a reference hub, for example an item with the longest duration. By Theorem~\ref{thm:hubs}(a), every item in $C$ can be visited at most once per stay in $C$. In particular, $\nu_C(s)\geq a_{h_C}(s)$ for every $s\in\mathcal S_N$. The difference $\nu_C(s)-a_{h_C}(s)$ counts the additional entries into $C$, that is, the stays in $C$ that do not visit the reference hub. Let $\gamma_C$ denote the lifetime of $C$ if $C\in\mathcal K(C)$ and zero otherwise. Let $T_{\mathrm{cell}}:=\sum_{C\in\mathcal C}\sum_{U\in\mathcal K(C)}\gamma_U$ be the total MST weight of the cell graphs.

To quantify the cost of these additional entries, we consider each band separately. Let $\mathcal S_N(B_p):=\{s\in\mathcal S_N:V(s)\subseteq B_p\}$ denote the sequences restricted to band $B_p$. Given an opening charge $\omega_p\geq 0$, we define the \emph{band program} as
\begin{equation}
    g_{N,p}(\omega_p):=\min_{\mu\geq 0}\Biggl\{
    \sum_{s\in\mathcal S_N(B_p)}
    \Bigl(\omega_p+\sum_{C\in\mathcal C_p}
    \gamma_C\bigl(\nu_C(s)-a_{h_C}(s)\bigr)\Bigr)\mu_s:
    \sum_{s\in\mathcal S_N(B_p)}a_u(s)\mu_s=1
    \;\;(u\in B_p)\Biggr\}.
    \label{eq:bandlp}
\end{equation}
Let $\zeta_{N,p}$ denote the minimum total column weight needed to cover $B_p$ using sequences in $\mathcal S_N(B_p)$. Since the additional entry costs are nonnegative, $g_{N,p}(\omega_p)\geq\omega_p\zeta_{N,p}$.

\begin{proposition}[Band-based bound certificate]
\label{prop:sharp}
Let $N$ be an \textit{ng}-set collection with no leaks within any cell. Then
$z_N\geq T_{\mathrm{cell}}+\sum_{p=1}^P g_{N,p}(\omega_p)$
for all $\omega_1,\ldots,\omega_P\geq 0$ satisfying $\sum_{p=1}^P\omega_p=\omega$. In particular, $z_N\geq L^+(N)$, where
\[
    L^+(N):=T_{\mathrm{cell}}+
    \max\left\{
    \max_{1\leq p\leq P}
    \left(g_{N,p}(\omega)+\sum_{p'\neq p}g_{N,p'}(0)\right),
    \sum_{p=1}^P g_{N,p}(\omega/P)
    \right\}.
\]
Moreover, $L^+(N)\geq L(N)$ if $\zeta_{\min}\leq\max_p\zeta_{N,p}$ and $|U|\leq K_p$ for all $p$, $C\in\mathcal C_p$, and $U\in\mathcal K(C)$.
\end{proposition}
\proof{Proof.} See Section~\ref{ec:proofSharp} of the e-companion.\Halmos\endproof

Proposition~\ref{prop:sharp} can strengthen $L(N)$ by optimizing the trade-off between opening additional columns and making extra cell entries within each band. For $P\geq 2$, restricting each band program to $B_p$ avoids cross-band pricing. In Section~\ref{sec:mssc_cert}, computing the certificate takes $54.6$ milliseconds per instance on average.

For example, in the two-speed model of Figure~\ref{fig:twospeed} with $\sigma_{\mathrm{in}}=1$, $\sigma_{\mathrm{out}}=3$, and $\rho=13$ (where $z_E=25$ and $z_N=24$ under open fast-item leaks), we have $\bar\sigma=3$, $\omega=10$, $\gamma_C=2$ per cell, and $T_{\mathrm{cell}}=8$. Assigning weight $1/6$ to each fast visit and $1/2$ to each slow visit gives total weight at most $1$ on every admitted route, so $\zeta_{\min}=2(1/6)+2(1/2)=4/3$. Taking $h_1$ and $h_2$ as reference hubs, Proposition~\ref{prop:sharp} adds $\gamma_C=2$ for each of the two extra cell entries in $(f_1,f_2,f_1,h_1)$ and $(f_2,f_1,f_2,h_2)$ at weight $1/3$, adding $2\times\tfrac{1}{3}\times 2\times 2=\tfrac{8}{3}$ to $\omega\zeta_{\min}=13\tfrac{1}{3}$, while dual prices $(3,3,5,5)$ on $(f_1,f_2,h_1,h_2)$ certify $g_{N,1}(10)=16$. Consequently,
\[
    L(N)=8+10\cdot\frac{4}{3}=21\frac{1}{3},
    \qquad
    L^+(N)=8+10\cdot\frac{4}{3}+\frac{8}{3}=24=z_N,
\]
and closing one fast-item leak raises $L^+(N)$ to $25=z_E$.

Table~\ref{tab:overview} summarizes the mechanisms, designs, and certificates of Sections~\ref{sec:model}--\ref{sec:strong}.

\begin{table}[htbp]
\centering
\caption{Summary of relaxation mechanisms, designs, certificates, and guarantees.}
\label{tab:overview}
{\footnotesize
\setlength{\tabcolsep}{4pt}
\begin{tabular*}{\textwidth}{@{\extracolsep{\fill}}>{\raggedright\arraybackslash}p{2.45cm}>{\raggedright\arraybackslash}p{3.15cm}>{\raggedright\arraybackslash}p{3.10cm}>{\raggedright\arraybackslash}p{4.90cm}l@{}}
\toprule
Setting & Structural diagnosis & Design or certificate & Theoretical guarantee & Section \\
\midrule
Misplaced \textit{ng}-sets & Wasted slots ($u\notin J(v)$) & Cycle-based $N^{\mathrm{cyc}}$ & Dominates $N^{\mathrm{dis}}$; $\kappa_{N^{\mathrm{cyc}}}\leq\kappa_N+2$ (Thm.~\ref{thm:return}) & Sec.~\ref{sec:expMisplaced} \\
\addlinespace[2pt]
Crowded groups & Costly group lacks hub & Hub-based $N^{\mathrm{cyc+hub}}$, $N^{\mathrm{hub}}$ & $\leq\lfloor\log_2 n\rfloor$ added, $z^\star\leq 3z_{N^+}$ (Thm.~\ref{thm:anchors}); $O(n^2)$ DP (Prop.~\ref{prop:budget}) & Sec.~\ref{sec:xml100} \\
\addlinespace[2pt]
Interchangeable items & Cheap intra-group cycles & \textit{vc}-relaxation $(M,b)$ & $m$ states vs.\ $2^{\Omega(m)}$ (Thm.~\ref{thm:counting}) & Sec.~\ref{sec:counting} \\
\addlinespace[2pt]
Heterogeneous durations & Mutual fast-item leaks & One-way cross-group \textit{ng}-sets & Bound-exact for all $\rho\geq\sigma_{\mathrm{out}}$ (Prop.~\ref{prop:twospeed}) & Sec.~\ref{sec:mssc_threshold} \\
\addlinespace[2pt]
Bound screening & Within-cell MST and bands & Certificates $L(N)$, $L^+(N)$ & Tree bound $L$ and within-band pricing for $L^+$ (Props.~\ref{prop:certificate}, \ref{prop:sharp}) & Sec.~\ref{sec:mssc_cert} \\
\bottomrule
\end{tabular*}}

\smallskip
\begin{minipage}{\textwidth}
\footnotesize\baselineskip=10.5pt
\emph{Note.} The factor-three bound uses Kruskal groups, symmetric costs, and a visit limit as the sole resource constraint. The $O(n^2)$ DP needs laminarity and complete $\Phi$, and heterogeneous-duration exactness holds in the two-speed model.
\end{minipage}
\end{table}

\section{Computational Experiments}
\label{sec:numerics}

We organize our computational study around the mechanisms of Sections~\ref{sec:weak} and~\ref{sec:strong}. We begin with the VRPTW (Section~\ref{sec:expMisplaced}) to study wasted \textit{ng}-set slots. Time windows can rule out $2$-cycles even between nearby customers. We then use the CVRP (Section~\ref{sec:expCrowded}) to evaluate hub allocation on clustered instances and visit counting on interchangeable customers. Finally, we study MSSC in Section~\ref{sec:cells} to examine how heterogeneous processing times and shift-opening costs affect relaxation strength and to evaluate our bound certificates. Additional results are provided in Section~\ref{ec:addExp} of the e-companion.

\subsection{Experimental Settings and Evaluation Measures}
\label{sec:expSetup}

We compute the LP bounds of Eq.~\eqref{eq:master} using column generation in RouteOpt \citep{you2026routeopt}, with Gurobi 12.0 as the LP solver and bidirectional labeling over bucket graphs for exact pricing \citep{righini2006symmetry,sadykov2021bucket}. Unless otherwise specified, we obtain the elementary bound $z_E$ using the dynamic \textit{ng}-relaxation \citep{roberti2014dynamic}. All experiments run on a Windows server with AMD EPYC 9654 processors (2.4 GHz, 192 cores) and 1.5 TiB of memory.

We evaluate each \textit{ng}-set collection $N$ in terms of bound quality and pricing effort. Bound quality is measured by the relaxation gap, defined as the relative gap $100(z_E-z_N)/z_E$ to the elementary bound. Unless otherwise noted, \tblcol{Mean} and \tblcol{Max} report the mean and maximum of the tabulated measure across instances. To evaluate pricing effort, we report the total pricing time (including heuristic pricing stages when enabled) and the total number of retained undominated labels across all exact pricing calls. Each run has a time limit of 600 seconds on the Solomon VRPTW benchmarks \citep{solomon1987algorithms}, including their staggered-window variants, and 180 seconds otherwise.

We use distance-based \textit{ng}-sets $N^{\mathrm{dis}}$ as the primary benchmark and compare them with three alternative constructions, the cycle-based \textit{ng}-sets $N^{\mathrm{cyc}}$, the augmented hub-based \textit{ng}-sets $N^{\mathrm{cyc+hub}}$ obtained by applying Algorithm~\ref{alg:hubs} to $N^{\mathrm{cyc}}$ on the Kruskal groups $\mathcal K$, and the fixed-size hub-based \textit{ng}-sets $N^{\mathrm{hub}}$ obtained by applying Algorithm~\ref{alg:budget} to $\mathcal K$ (applied heuristically on XML100, where some $2$-cycles are infeasible). All collections share the same initial \textit{ng}-set size limit $k$, with only $N^{\mathrm{cyc+hub}}$ allowing additional \textit{ng}-set items to establish hubs.

\subsection{Problem Descriptions and Test Instances}
\label{sec:testInstances}

We consider three applications of the hereditary sequencing model introduced in Section~\ref{sec:model} and describe their test instances below.

\paragraph{CVRP.}
We use the CVRP introduced in the running example of Section~\ref{sec:model} and consider two sets of instances to examine the effects of customer clustering and interchangeability, respectively. The first is the XML100 benchmark of \citet{queiroga202110000}, generated following the scheme of \citet{uchoa2017new}, using exact Euclidean distances to preserve the triangle inequality. The instances vary in depot location (centered or corner), customer distribution (random or clustered), and vehicle capacity, with route-length classes $\{2,3,4,5,6\}$ ranging from approximately 5--8 to 25--50 customers per route. We use 112 full 100-customer instances in classes $\{2,3,4,5\}$ and construct 140 prefixes of 50 customers in classes $\{2,3,4,5,6\}$ retaining the first 50 customers and the original capacity.

We also construct 180 four-site CVRP instances (MultiSite) with $m$ unit-demand customers per site and vehicle capacity $Q=3m/2$, comprising 100 colocated instances ($m\in\{6,8,10,12,14\}$) and 80 slightly dispersed instances ($m\in\{6,8,10,12\}$).

\paragraph{VRPTW.}
The VRPTW extends the CVRP by assigning each customer $u$ a service duration $d_u\geq 0$ and a time window $[\underline t_u,\overline t_u]$. Let $\tau(u,v)$ denote the travel time from $u$ to $v$, equal to the Euclidean travel cost $c(u,v)$ rounded up to one decimal place to preserve the triangle inequality, and let $H$ denote the planning horizon. In addition to the vehicle capacity constraint, a route $s=(v_1,\ldots,v_\ell)$ must admit service start times $t_1,\ldots,t_\ell$ satisfying
\[
    \begin{gathered}
        t_1 \geq \tau(0,v_1),\qquad
        t_\ell+d_{v_\ell}+\tau(v_\ell,0) \leq H,\\
        t_{j+1} \geq t_j+d_{v_j}+\tau(v_j,v_{j+1})\;\;(1\leq j<\ell),\qquad
        \underline t_{v_j}\leq t_j \leq \overline t_{v_j}\;\;(1\leq j\leq\ell).
    \end{gathered}
\]
Waiting for a time window to open is allowed at no cost, and the objective remains to minimize total travel cost. We use the 56 Solomon instances with 100 customers \citep{solomon1987algorithms}, divided into six classes according to customer distribution (clustered, C; random, R; and mixed, RC) and planning horizon (short, 1; and long, 2). This variation allows us to examine the individual and combined effects of misplaced \textit{ng}-sets and customer clustering.

\paragraph{MSSC.}
In the MSSC problem, each item $u\in V$ represents a job with processing time $d_u>0$, and each sequence represents a shift processing jobs on a single machine. The jobs are partitioned into $G$ product families $U_1,\ldots,U_G$ and $P$ ordered delivery bands $B_1,\ldots,B_P$, forming cells $C_{g,p}:=U_g\cap B_p$. Each job $u\in B_p$ inherits the time window $[\underline t_u,\overline t_u]:=[\underline t_p,\overline t_p]$ of its band, where the condition $\overline t_p<\underline t_{p+1}$ for $1\leq p<P$ ensures that jobs are processed in band order. Unlike the VRPTW, the MSSC uses $\tau(u,v)$ and $c(u,v)$ to represent sequence-dependent setup times and costs, respectively. Within-family setup costs are bounded below by $\sigma_{\mathrm{in}}$, whereas changeovers between families incur a higher setup cost $\sigma_{\mathrm{out}}>\sigma_{\mathrm{in}}$ and longer setup times. Starting a shift requires an initial setup time $\tau(0,v_1)$ and a fixed opening cost $c(0,v_1)$. Shift feasibility follows the same time constraints as in the VRPTW, with $c(v_\ell,0)=\tau(v_\ell,0)=0$ and without the vehicle capacity constraint, and the objective is to minimize total shift-opening and setup costs. We construct instances with 48 jobs, six product families, and three delivery bands, forming 18 cells of two or three jobs each, with heterogeneous job processing times. To examine when inter-group leaks weaken the bound, we vary the shift-opening cost over $c(0,u)\in\{40,80,120,160,200,320,640\}$ on the same 60 instances.

For both the VRPTW and MSSC, the triangle inequalities for $c$ and $\tau$, together with the allowance for waiting, ensure that deleting visits preserves feasibility and does not increase sequence costs. With individually feasible items and bounded sequence lengths, both problems satisfy Assumption~\ref{ass:heredity}. Full instance and computational specifications are provided in Section~\ref{ec:instances} of the e-companion.

\subsection{Vehicle Routing with Time Windows}
\label{sec:expMisplaced}

\subsubsection{\texorpdfstring{$2$}{2}-Cycle feasibility and wasted \textit{ng}-set slots.}
\label{sec:census}

Table~\ref{tab:census} shows how time windows affect $2$-cycle feasibility and \textit{ng}-set selection on the Solomon instances. Across all 56 instances, only 39.9 of the 99 other customers belong to $J(v)$ on average, and $43.1\%$--$49.1\%$ of distance-based \textit{ng}-set slots are wasted across $k\in\{4,8,12,16\}$.

The scope for improving \textit{ng}-set selection also depends on the availability of feasible $2$-cycles. In short-horizon classes C1, R1, and RC1, $24.6\%$--$58.4\%$ of customers admit no feasible $2$-cycle, compared with less than $1\%$ in long-horizon classes R2 and RC2. In the latter two classes, the average $|J(v)|$ ranges from $56.2$ to $66.8$, yet $26.6\%$--$35.0\%$ of distance-based \textit{ng}-set slots are still wasted. Across all 56 instances at $k=8$, $N^{\mathrm{cyc}}$ lowers the pooled share of open feasible $2$-cycles from $90.5\%$ to $85.1\%$.

\begin{table}[htbp]
\centering
\caption{$2$-Cycle digraphs and wasted \textit{ng}-set slots on the 100-customer Solomon VRPTW instances.}
\label{tab:census}
{\footnotesize
\begin{tabular*}{\textwidth}{@{\extracolsep{\fill}}lrrrrrrrrr@{}}
\toprule
 & & \multicolumn{4}{c}{Wasted slots (\%)} & Mean & No cycle &
 \multicolumn{2}{c}{Leaks, $k=8$ (\%)} \\
\cmidrule(lr){3-6}\cmidrule(l){9-10}
Class & Instances & $k=4$ & $k=8$ & $k=12$ & $k=16$ & $|J(v)|$ & (\%) &
 $N^{\mathrm{dis}}$ & $N^{\mathrm{cyc}}$ \\
\midrule
C1 & 9 & 67.9 & 74.0 & 75.2 & 75.5 & 22.1 & 58.4 & 91.8 & \textbf{81.5} \\
C2 & 8 & 42.3 & 49.4 & 53.9 & 59.1 & 29.4 & 31.8 & 88.0 & \textbf{79.2} \\
R1 & 12 & 48.1 & 48.8 & 49.9 & 50.5 & 34.7 & 38.0 & 89.7 & \textbf{83.6} \\
R2 & 11 & 26.8 & 26.9 & 26.6 & 26.9 & 66.8 & 0.6 & 92.3 & \textbf{89.6} \\
RC1 & 8 & 40.5 & 45.3 & 48.6 & 52.0 & 24.9 & 24.6 & 84.6 & \textbf{76.6} \\
RC2 & 8 & 33.2 & 33.6 & 34.5 & 35.0 & 56.2 & 0.1 & 91.7 & \textbf{87.6} \\
\bottomrule
\end{tabular*}}

\smallskip
\begin{minipage}{\textwidth}
\footnotesize\baselineskip=10.5pt
\emph{Note.} \tblcol{No cycle} denotes the percentage of customers that cannot be visited twice in any feasible route. \tblcol{Wasted slots}, \tblcol{Mean $|J(v)|$}, and \tblcol{No cycle} are averaged across instances, whereas \tblcol{Leaks} reports the pooled percentage of open feasible $2$-cycles in each class (bold marks the smaller value).
\end{minipage}
\end{table}

\subsubsection{Bound improvements and interaction with clustering.}
\label{sec:solomon}

Table~\ref{tab:solomon} compares the relaxation gaps of $N^{\mathrm{dis}}$, $N^{\mathrm{cyc}}$, and $N^{\mathrm{cyc+hub}}$ on the 51 Solomon instances whose elementary bound was computed within the time limit. Cycle-based \textit{ng}-sets nearly halve the overall mean gap, from $1.51\%$ to $0.86\%$ at $k=4$ and from $0.28\%$ to $0.15\%$ at $k=8$. The largest improvements occur in long-horizon classes R2 and RC2, where, as shown in Table~\ref{tab:census}, many feasible $2$-cycles remain open while a substantial share of \textit{ng}-set slots is wasted. By reallocating wasted slots to inexpensive feasible $2$-cycles, $N^{\mathrm{cyc}}$ strengthens the relaxation without increasing \textit{ng}-set sizes, as established in Theorem~\ref{thm:return}. Across all 56 instances, mean pricing time also decreases, from $7.46$ to $7.05$ seconds at $k=4$ and from $16.67$ to $14.65$ seconds at $k=8$.

Comparing Tables~\ref{tab:census} and~\ref{tab:solomon} further illustrates how resource constraints and customer clustering interact. In class C1, all three collections recover the elementary bound despite up to $74.0\%$ of distance-based slots being wasted at $k\in\{4,8\}$, because tight time windows already make many $2$-cycles infeasible. Classes RC1 and RC2 contain similarly sized customer clusters of eight to ten customers, yet their mean gaps under $N^{\mathrm{dis}}$ at $k=4$ differ substantially ($0.44\%$ versus $7.78\%$). The longer planning horizon and larger vehicle capacity in RC2 allow more cycles within clusters, making both misplaced \textit{ng}-sets and missing hubs consequential. Cycle-based \textit{ng}-sets reduce the mean gap in RC2 to $3.80\%$, and establishing hubs further reduces it to $2.86\%$ with only $0.15$ additional items per \textit{ng}-set on average. The Solomon comparison demonstrates the complementary roles of cycle-based \textit{ng}-sets and hub allocation. Additional results on 25- and 50-customer Solomon prefixes and time-staggering experiments are presented in Section~\ref{ec:misplaced_supp} of the e-companion.

\begin{table}[htbp]
\centering
\caption{Relaxation gaps (\%) on the 100-customer Solomon VRPTW instances.}
\label{tab:solomon}
{\footnotesize
\begin{tabular*}{\textwidth}{@{\extracolsep{\fill}}lr rrrrrr rrrrrr@{}}
\toprule
 & & \multicolumn{6}{c}{$k=4$} & \multicolumn{6}{c}{$k=8$} \\
\cmidrule(lr){3-8}\cmidrule(l){9-14}
 & & \multicolumn{2}{c}{$N^{\mathrm{dis}}$} & \multicolumn{2}{c}{$N^{\mathrm{cyc}}$} & \multicolumn{2}{c}{$N^{\mathrm{cyc+hub}}$} &
 \multicolumn{2}{c}{$N^{\mathrm{dis}}$} & \multicolumn{2}{c}{$N^{\mathrm{cyc}}$} & \multicolumn{2}{c}{$N^{\mathrm{cyc+hub}}$} \\
\cmidrule(lr){3-4}\cmidrule(lr){5-6}\cmidrule(lr){7-8}\cmidrule(lr){9-10}\cmidrule(lr){11-12}\cmidrule(l){13-14}
Class & Instances & Mean & Max & Mean & Max & Mean & Max & Mean & Max & Mean & Max & Mean & Max \\
\midrule
C1 & 9 & 0.00 & 0.00 & 0.00 & 0.00 & 0.00 & 0.00 & 0.00 & 0.00 & 0.00 & 0.00 & 0.00 & 0.00 \\
C2 & 8 & 0.03 & 0.19 & \textbf{0.01} & 0.08 & \textbf{0.01} & 0.08 & 0.00 & 0.00 & 0.00 & 0.00 & 0.00 & 0.00 \\
R1 & 12 & 0.23 & 0.69 & \textbf{0.15} & 0.46 & \textbf{0.15} & 0.46 & 0.07 & 0.19 & \textbf{0.04} & 0.11 & \textbf{0.04} & 0.11 \\
R2 & 8 & 2.98 & 5.30 & 2.12 & 3.51 & \textbf{2.10} & 3.51 & 0.80 & 1.40 & \textbf{0.56} & 0.94 & \textbf{0.56} & 0.94 \\
RC1 & 8 & 0.44 & 1.08 & 0.31 & 0.95 & \textbf{0.30} & 0.95 & 0.10 & 0.23 & \textbf{0.05} & 0.22 & \textbf{0.05} & 0.22 \\
RC2 & 6 & 7.78 & 10.61 & 3.80 & 9.43 & \textbf{2.86} & 6.14 & 1.02 & 1.49 & \textbf{0.35} & 0.79 & \textbf{0.35} & 0.79 \\
\bottomrule
\end{tabular*}}

\smallskip
\begin{minipage}{\textwidth}
\footnotesize\baselineskip=10.5pt
\emph{Note.} Bold marks the smallest mean gap in each row when collections differ.
\end{minipage}
\end{table}

\subsection{Capacitated Vehicle Routing}
\label{sec:expCrowded}

\subsubsection{Customer clustering and hub allocation.}
\label{sec:xml100}

Because $z_E$ cannot be computed within the time limit on many clustered instances with long routes, Table~\ref{tab:xmlgain} reports the relative bound increase over distance-based \textit{ng}-sets on clustered XML100 instances in the longer-route classes $\{4,5,6\}$ (for $n=50$) and $\{4,5\}$ (for $n=100$). The improvements are concentrated on instances where customer clusters are larger than the \textit{ng}-sets but small enough for a vehicle to form cycles within a single stay, particularly the 50-customer instances in classes $\{5,6\}$. Instances with randomly distributed customers lack remote clusters and show little change (Table~\ref{tab:xml} of the e-companion). Increasing $k$ from 4 to 8 substantially reduces the benefits of hub allocation in most classes, as larger \textit{ng}-sets can already establish hubs in moderately sized clusters. However, when clusters remain larger than the \textit{ng}-sets, as on the centered-depot instances in class 6, hub allocation still improves the bound by an average of $2.59\%$ and up to $12.68\%$ at $k=8$. This pattern agrees with Propositions~\ref{prop:entry} and~\ref{prop:nearest} and Theorem~\ref{thm:entry}.

\begin{table}[htbp]
\centering
\caption{Bound increases (\%) over distance-based \textit{ng}-sets on clustered XML100 instances.}
\label{tab:xmlgain}
{\footnotesize
\begin{tabular*}{\textwidth}{@{\extracolsep{\fill}}rlc rrrrr rrrrr@{\hphantom{$^{a}$}}}
\toprule
 & & & \multicolumn{5}{c}{$k=4$} & \multicolumn{5}{c}{$k=8$} \\
\cmidrule(lr){4-8}\cmidrule(l){9-13}
 & & & \multicolumn{2}{c}{$N^{\mathrm{hub}}$} & \multicolumn{2}{c}{$N^{\mathrm{cyc+hub}}$} & &
   \multicolumn{2}{c}{$N^{\mathrm{hub}}$} & \multicolumn{2}{c}{$N^{\mathrm{cyc+hub}}$} & \\
\cmidrule(lr){4-5}\cmidrule(lr){6-7}\cmidrule(lr){9-10}\cmidrule(lr){11-12}
$n$ & Depot & Class & Mean & Max & Mean & Max & Added & Mean & Max & Mean & Max & Added \\
\midrule
50 & Centered & 4 & 0.39 & 2.48 & \textbf{0.54} & 2.11 & 0.73 & 0.30 & 2.51 & \textbf{0.34} & 2.30 & 0.45 \\
 & & 5 & 3.31 & 10.46 & \textbf{3.63} & 10.80 & 0.68 & 0.04 & 0.62 & \textbf{0.05} & 0.30 & 0.39 \\
 & & 6 & 3.63 & 12.41 & \textbf{3.65} & 12.73 & 0.70 & 2.36 & 12.37 & \textbf{2.59} & 12.68 & 0.36 \\
 & Corner & 4 & $-0.09$ & 0.23 & \textbf{0.09} & 0.23 & 0.78 & $-0.13$ & 0.05 & 0.00 & 0.00 & 0.51 \\
 & & 5 & 0.13 & 2.24 & \textbf{0.57} & 2.98 & 1.05 & $-0.40$ & $-0.01$ & 0.00 & 0.00 & 0.71 \\
 & & 6 & 0.50 & 1.80 & \textbf{0.85} & 1.64 & 1.01 & $-0.41$\rlap{$^{a}$} & 0.01\rlap{$^{a}$} & \textbf{0.32}\rlap{$^{a}$} & 0.87\rlap{$^{a}$} & 0.76\rlap{$^{a}$} \\
\midrule
100 & Centered & 4 & $-0.21$ & 0.02 & \textbf{0.01} & 0.02 & 0.95 & $-0.01$ & 0.02 & 0.00 & 0.01 & 0.73 \\
 & & 5 & 0.51 & 2.22 & \textbf{0.71} & 2.99 & 0.98 & 0.19 & 2.27 & \textbf{0.38} & 2.59 & 0.75 \\
 & Corner & 4 & $-0.13$ & $-0.01$ & \textbf{0.03} & 0.12 & 1.14 & $-0.02$ & 0.08 & \textbf{0.01} & 0.10 & 0.92 \\
 & & 5 & $-0.09$ & 0.29 & \textbf{0.13} & 0.36 & 1.20 & $-0.19$ & 0.00 & \textbf{0.02} & 0.09 & 0.94 \\
\bottomrule
\end{tabular*}}

\smallskip
\begin{minipage}{\textwidth}
\footnotesize\baselineskip=10.5pt
\emph{Note.} Columns \tblcol{Mean} and \tblcol{Max} report $100(z_N-z_{N^{\mathrm{dis}}})/z_{N^{\mathrm{dis}}}$ for the collection named above them, \tblcol{Added} denotes the mean number of hub items added per \textit{ng}-set beyond $k$ by $N^{\mathrm{cyc+hub}}$, and bold marks the larger positive mean increase in each row. $^{a}$Values are based on five of the seven instances completed within the time limit.
\end{minipage}
\end{table}

On the centered-depot instances where hub allocation yields substantial gains, the fixed-size hub-based collection $N^{\mathrm{hub}}$ achieves improvements close to those of $N^{\mathrm{cyc+hub}}$ without increasing \textit{ng}-set sizes. On instances where hub allocation offers little benefit, however, reallocating \textit{ng}-set slots can open other feasible $2$-cycles, explaining the negative values for $N^{\mathrm{hub}}$. In contrast, $N^{\mathrm{cyc+hub}}$ never weakens the distance-based bound (Theorems~\ref{thm:return}(a) and~\ref{thm:anchors}(a)). More broadly, across the 50- and 100-customer XML100 instances at $k=8$, $85.1\%$ and $92.2\%$ of feasible $2$-cycles lie on directed cycles of the leak digraph, respectively, yet Table~\ref{tab:xml} of the e-companion shows that the mean gaps under $N^{\mathrm{dis}}$ are only $0.28\%$ across the 82 solved 50-customer instances in classes $\{2,3,4\}$ and $0.21\%$ across the 92 solved 100-customer instances. These small gaps support our analysis in Sections~\ref{sec:model} and~\ref{sec:strong} that relaxation strength depends more on which leaks remain open than on how many.

\subsubsection{Customer interchangeability and visit counting.}
\label{sec:counting}

\begin{figure}[htbp]
\centering
\caption{Relaxation gaps and exact-pricing effort on the MultiSite CVRP instances.}
\label{fig:counting}
\smallskip
\includegraphics[width=0.92\textwidth]{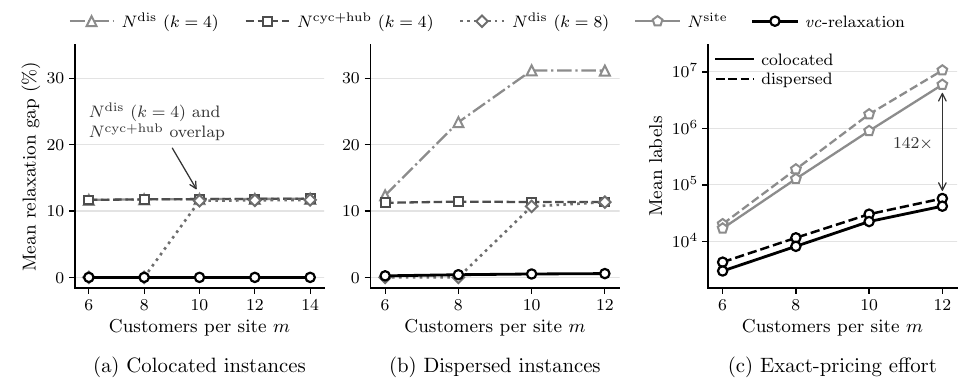}

\smallskip
\begin{minipage}{\textwidth}
\footnotesize\baselineskip=10.5pt
\emph{Note.} Each point averages 20 instances, except that $N^{\mathrm{site}}$ completes 12 dispersed runs at $m=12$ and times out on all colocated $m=14$ runs (omitted in panel~(c)). $N^{\mathrm{site}}$ attains a $0.00\%$ gap on every completed run.
\end{minipage}
\end{figure}

Figure~\ref{fig:counting} compares the relaxation gaps and exact-pricing effort of different relaxations on the MultiSite instances, including the site-based collection $N^{\mathrm{site}}$ in which each customer remembers all $m$ customers at its site. On the colocated instances, distance-based \textit{ng}-sets recover the elementary bound when $k\geq m$. When $m>k$, however, both $N^{\mathrm{dis}}$ and $N^{\mathrm{cyc+hub}}$ yield mean gaps of $11.54\%$--$11.84\%$. Although establishing a hub ensures at least one entry per site, it does not prevent repeated visits to other customers during the same stay. With $Q=3m/2$, such repetitions allow a vehicle to fill its capacity without leaving the site. Enlarging the \textit{ng}-sets to cover the entire site recovers the elementary bound on every completed instance, but the mean number of labels increases from $1.70\times 10^{4}$ at $m=6$ to $5.96\times 10^{6}$ at $m=12$, and all 20 runs reach the time limit at $m=14$. In contrast, the \textit{vc}-relaxation recovers the elementary bound on all 100 colocated instances. At $m=12$, it generates approximately $142\times$ fewer labels than the site-based collection and reduces mean pricing time from $64.01$ to $0.07$ seconds. These results confirm the advantage of visit counting over subset tracking in Theorem~\ref{thm:counting}.

On the dispersed instances, the mean gap under $N^{\mathrm{dis}}$ at $k=4$ increases from $12.35\%$ at $m=6$ to $31.17\%$ at $m=10$. Hub augmentation keeps the mean gaps between $11.23\%$ and $11.41\%$, whereas the \textit{vc}-relaxation reduces them to $0.23\%$--$0.57\%$. On the colocated instances, identical distances and consistent tie-breaking naturally establish hubs, whereas spatial dispersion can leave sites without hubs. At $m=12$, the \textit{vc}-relaxation generates an average of $5.76\times 10^{4}$ labels in $0.10$ seconds across all 20 instances ($5.89\times 10^{4}$ labels in $0.10$ seconds on the 12 instances completed by $N^{\mathrm{site}}$), compared with $1.07\times 10^{7}$ labels in $145.65$ seconds for $N^{\mathrm{site}}$. Thus, even when customers are no longer fully interchangeable, counting visits can retain a strong relaxation with far less pricing effort.

\subsection{Machine Scheduling with Sequence-Dependent Setup Costs}
\label{sec:cells}

\subsubsection{Opening-cost threshold and cross-family \textit{ng}-sets.}
\label{sec:mssc_threshold}

\begin{figure}[htbp]
\centering
\caption{Relaxation gaps and bound certificates across shift-opening costs in the MSSC instances.}
\label{fig:het_sweep}
\smallskip
\includegraphics[width=0.88\textwidth]{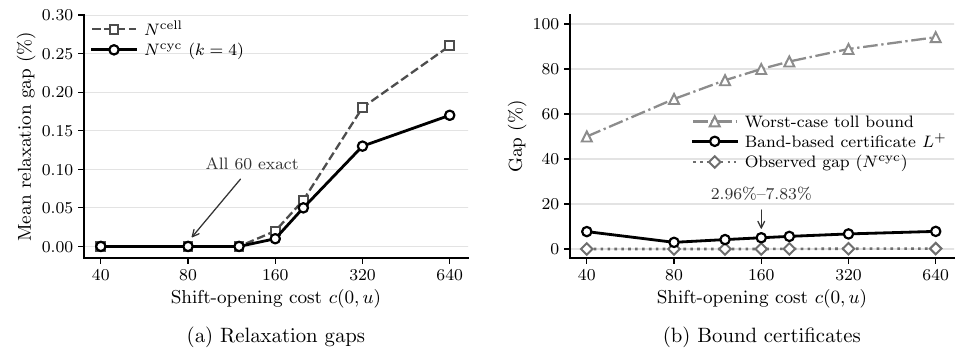}

\smallskip
\begin{minipage}{\textwidth}
\footnotesize\baselineskip=10.5pt
\emph{Note.} Both panels average over 60 instances. Panel~(b) reports $100(\bar z_E-L^+(N^{\mathrm{cyc}}))/\bar z_E$ ($N^{\mathrm{cell}}$ differs by at most $0.10$ percentage points) and the toll bound $100\kappa_N/(1+\kappa_N)$.
\end{minipage}
\end{figure}

Figure~\ref{fig:het_sweep}(a) compares two collections that eliminate all within-cell leaks, the cell-only \textit{ng}-sets $N^{\mathrm{cell}}_v:=C_{g,p}$ for $v\in C_{g,p}$ and the cycle-based \textit{ng}-sets $N^{\mathrm{cyc}}$ with $k=4$. The cell-only collection leaves $88.3\%$ of feasible $2$-cycles open, whereas the cycle-based collection reduces this proportion to $80.0\%$ by remembering additional jobs across families. At shift-opening costs of 40 and 80, both collections recover the elementary bound on all 60 instances. As the opening cost increases to 640, the mean gap under $N^{\mathrm{cell}}$ increases to $0.26\%$ (with 38 of the 60 instances remaining bound-exact). Remembering cross-family jobs under $N^{\mathrm{cyc}}$ lowers this mean gap to $0.17\%$ and raises the number of bound-exact instances to 41.

Varying the shift-opening cost illustrates the mechanism established in Proposition~\ref{prop:twospeed}. As opening costs increase, repeating jobs with short processing times can reduce the total column weight of a fractional solution and thus its total opening cost. For example, at $c(0,u)=640$, the mean total column weight drops from $3.048$ in the elementary master problem to $3.036$ under $N^{\mathrm{cell}}$, whereas cross-family memory under $N^{\mathrm{cyc}}$ raises it to $3.041$, partially restoring the opening cost.

\subsubsection{Bound certificates.}
\label{sec:mssc_cert}

Figure~\ref{fig:het_sweep}(b) compares the toll bound of Theorem~\ref{thm:toll} with $L^+(N)$ of Proposition~\ref{prop:sharp}, using a heuristic upper bound $\bar z_E$ to bound the gap. As the shift-opening cost increases from 40 to 640, the largest gap allowed by the toll bound increases from $50.00\%$ to $94.12\%$. In contrast, the band-based certificate gives a mean upper bound on the gap of $7.74\%$ at $c(0,u)=40$ (where $\omega=0$ and $\bar\sigma<\sigma_{\mathrm{out}}$), $2.96\%$ at $c(0,u)=80$, and $7.83\%$ at $c(0,u)=640$, with an average computation time of $54.6$ milliseconds per instance. At $c(0,u)=80$, the simpler tree-based certificate $L(N^{\mathrm{cyc}})$ of Proposition~\ref{prop:certificate} already bounds the mean gap at $4.15\%$.

At $c(0,u)=80$, the heuristic upper bound $\bar z_E$ exceeds $z_E$ by $2.41\%$ on average. The corresponding mean shortfalls of $L(N^{\mathrm{cyc}})$ and $L^+(N^{\mathrm{cyc}})$ relative to $z_E$ are $1.86\%$ and $0.64\%$, respectively. Even for distance-based \textit{ng}-sets $N^{\mathrm{dis}}$ ($k=4$, observed mean gap $12.30\%$), $L(N^{\mathrm{dis}})$ bounds the mean gap at $20.65\%$. Certificate decompositions are presented in Section~\ref{ec:diag_supp} of the e-companion.

\section{Conclusion}
\label{sec:conclusion}

Our analysis answers what a column must remember to preserve the LP bound across vehicle routing and other sequencing applications such as machine scheduling. By Lemma~\ref{lem:detour}, cycles weaken the bound only when repeated-visit dual prices exceed their extra cost, as when avoiding costly group entries or lowering column weights at high opening costs.

This anatomy yields four guidelines for relaxation design. First, \textit{ng}-sets should spend no slots on infeasible $2$-cycles and allocate their slots to the cheapest feasible $2$-cycles ($N^{\mathrm{cyc}}$). Second, groups with high entry costs that permit repeated visits in one stay should receive hubs via augmentation ($N^{\mathrm{cyc+hub}}$) or fixed-size selection ($N^{\mathrm{hub}}$). Third, when item durations are heterogeneous and opening costs are high, \textit{ng}-sets should break mutual forgetting between fast items in different groups, even if only in one direction. Fourth, within groups of interchangeable items, replacing subset tracking with the \textit{vc}-relaxation can recover the elementary bound without exponential state growth. Certificate $L(N)$ needs no pricing, while $L^+(N)$ prices each band separately, greatly reducing effort when $P\geq 2$. Both give strong, inexpensive bounds to guide \textit{ng}-set selection before full column generation.

Beyond vehicle routing, these relaxations are well suited to hereditary set-partitioning problems with sequence-dependent setup or transition costs, costly group entries, or interchangeable items, such as machine scheduling, shift sequencing, and batching. They are most valuable when exact elementary pricing is prohibitive. Our analysis rests on heredity, leaving nonhereditary constraints such as pickup-and-delivery pairing or precedence outside this framework. We also fix \textit{ng}-sets and visit-counted groups before column generation, and the \textit{vc}-relaxation does not directly address strong within-group heterogeneity. Directions for future work include extending our anatomy to nonhereditary models, refining these memory structures dynamically alongside subset-row inequalities \citep{jepsen2008subset} using our dual characterization and certificates, and automating the partition between visit counters and subset memory. In each case, the central question remains what a column must remember to preserve the master LP bound without unnecessary pricing states.

\paragraph{Code and data availability.}
The Solomon and XML100 benchmark instances are publicly available; the synthetic instance generators and solver code will be released upon acceptance.

\bibliographystyle{informs2014}
\bibliography{references}

@article{altinkemer1990technical,
  title = {Technical {{Note}}---{{Heuristics}} for {{Delivery Problems}} with {{Constant Error Guarantees}}},
  author = {Altinkemer, Kemal and Gavish, Bezalel},
  year = 1990,
  month = nov,
  journal = {Transportation Science},
  volume = {24},
  number = {4},
  pages = {294--297},
  issn = {0041-1655, 1526-5447},
  doi = {10.1287/trsc.24.4.294},
  url = {https://pubsonline.informs.org/doi/10.1287/trsc.24.4.294}
}

@article{baldacci2011new,
  title = {New {{Route Relaxation}} and {{Pricing Strategies}} for the {{Vehicle Routing Problem}}},
  author = {Baldacci, Roberto and Mingozzi, Aristide and Roberti, Roberto},
  year = 2011,
  month = oct,
  journal = {Operations Research},
  volume = {59},
  number = {5},
  pages = {1269--1283},
  issn = {0030-364X, 1526-5463},
  doi = {10.1287/opre.1110.0975},
  url = {https://pubsonline.informs.org/doi/10.1287/opre.1110.0975}
}

@article{boland2006accelerated,
  title = {Accelerated Label Setting Algorithms for the Elementary Resource Constrained Shortest Path Problem},
  author = {Boland, Natashia and Dethridge, John and Dumitrescu, Irina},
  year = 2006,
  month = jan,
  journal = {Operations Research Letters},
  volume = {34},
  number = {1},
  pages = {58--68},
  issn = {01676377},
  doi = {10.1016/j.orl.2004.11.011},
  url = {https://linkinghub.elsevier.com/retrieve/pii/S0167637705000040}
}

@article{bramel1997effectiveness,
  title = {On the {{Effectiveness}} of {{Set Covering Formulations}} for the {{Vehicle Routing Problem}} with {{Time Windows}}},
  author = {Bramel, Julien and {Simchi-Levi}, David},
  year = 1997,
  month = apr,
  journal = {Operations Research},
  volume = {45},
  number = {2},
  pages = {295--301},
  issn = {0030-364X, 1526-5463},
  doi = {10.1287/opre.45.2.295},
  url = {https://pubsonline.informs.org/doi/10.1287/opre.45.2.295}
}

@article{bulhoes2018branch,
  title = {A Branch-and-Price Algorithm for the {{Minimum Latency Problem}}},
  author = {Bulh{\~o}es, Teobaldo and Sadykov, Ruslan and Uchoa, Eduardo},
  year = 2018,
  month = may,
  journal = {Computers \& Operations Research},
  volume = {93},
  pages = {66--78},
  issn = {03050548},
  doi = {10.1016/j.cor.2018.01.016},
  url = {https://linkinghub.elsevier.com/retrieve/pii/S0305054818300248}
}

@article{christofides1981state-space,
  title = {State-space Relaxation Procedures for the Computation of Bounds to Routing Problems},
  author = {Christofides, Nicos and Mingozzi, A. and Toth, P.},
  year = 1981,
  month = jun,
  journal = {Networks},
  volume = {11},
  number = {2},
  pages = {145--164},
  issn = {0028-3045, 1097-0037},
  doi = {10.1002/net.3230110207},
  url = {https://onlinelibrary.wiley.com/doi/10.1002/net.3230110207}
}

@article{contardo2015reaching,
  title = {Reaching the Elementary Lower Bound in the Vehicle Routing Problem with Time Windows},
  author = {Contardo, Claudio and Desaulniers, Guy and Lessard, Fran{\c c}ois},
  year = 2015,
  month = jan,
  journal = {Networks},
  volume = {65},
  number = {1},
  pages = {88--99},
  issn = {0028-3045, 1097-0037},
  doi = {10.1002/net.21594},
  url = {https://onlinelibrary.wiley.com/doi/10.1002/net.21594}
}

@article{costa2019exact,
  title = {Exact {{Branch-Price}}-and-{{Cut Algorithms}} for {{Vehicle Routing}}},
  author = {Costa, Luciano and Contardo, Claudio and Desaulniers, Guy},
  year = 2019,
  month = jul,
  journal = {Transportation Science},
  volume = {53},
  number = {4},
  pages = {946--985},
  issn = {0041-1655, 1526-5447},
  doi = {10.1287/trsc.2018.0878},
  url = {https://pubsonline.informs.org/doi/10.1287/trsc.2018.0878}
}

@article{desaulniers2008tabu,
  title = {Tabu {{Search}}, {{Partial Elementarity}}, and {{Generalized}} {\emph{k}}-{{Path Inequalities}} for the {{Vehicle Routing Problem}} with {{Time Windows}}},
  author = {Desaulniers, Guy and Lessard, Fran{\c c}ois and Hadjar, Ahmed},
  year = 2008,
  month = aug,
  journal = {Transportation Science},
  volume = {42},
  number = {3},
  pages = {387--404},
  issn = {0041-1655, 1526-5447},
  doi = {10.1287/trsc.1070.0223},
  url = {https://pubsonline.informs.org/doi/10.1287/trsc.1070.0223}
}

@article{desaulniers2016exact,
  title = {Exact {{Algorithms}} for {{Electric Vehicle-Routing Problems}} with {{Time Windows}}},
  author = {Desaulniers, Guy and Errico, Fausto and Irnich, Stefan and Schneider, Michael},
  year = 2016,
  month = dec,
  journal = {Operations Research},
  volume = {64},
  number = {6},
  pages = {1388--1405},
  publisher = {INFORMS},
  issn = {0030-364X},
  doi = {10.1287/opre.2016.1535},
  url = {https://pubsonline.informs.org/doi/abs/10.1287/opre.2016.1535}
}

@article{desrochers1992new,
  title = {A {{New Optimization Algorithm}} for the {{Vehicle Routing Problem}} with {{Time Windows}}},
  author = {Desrochers, Martin and Desrosiers, Jacques and Solomon, Marius},
  year = 1992,
  month = apr,
  journal = {Operations Research},
  volume = {40},
  number = {2},
  pages = {342--354},
  issn = {0030-364X, 1526-5463},
  doi = {10.1287/opre.40.2.342},
  url = {https://pubsonline.informs.org/doi/10.1287/opre.40.2.342}
}

@article{dror1994note,
  title = {Note on the {{Complexity}} of the {{Shortest Path Models}} for {{Column Generation}} in {{VRPTW}}},
  author = {Dror, Moshe},
  year = 1994,
  month = oct,
  journal = {Operations Research},
  volume = {42},
  number = {5},
  pages = {977--978},
  issn = {0030-364X, 1526-5463},
  doi = {10.1287/opre.42.5.977},
  url = {https://pubsonline.informs.org/doi/10.1287/opre.42.5.977}
}

@article{feillet2004exact,
  title = {An Exact Algorithm for the Elementary Shortest Path Problem with Resource Constraints: {{Application}} to Some Vehicle Routing Problems},
  shorttitle = {An Exact Algorithm for the Elementary Shortest Path Problem with Resource Constraints},
  author = {Feillet, Dominique and Dejax, Pierre and Gendreau, Michel and Gueguen, Cyrille},
  year = 2004,
  month = oct,
  journal = {Networks},
  volume = {44},
  number = {3},
  pages = {216--229},
  issn = {0028-3045, 1097-0037},
  doi = {10.1002/net.20033},
  url = {https://onlinelibrary.wiley.com/doi/10.1002/net.20033}
}

@article{flajolet1979number,
  title = {The Number of Registers Required for Evaluating Arithmetic Expressions},
  author = {Flajolet, P. and Raoult, J.C. and Vuillemin, J.},
  year = 1979,
  month = jul,
  journal = {Theoretical Computer Science},
  volume = {9},
  number = {1},
  pages = {99--125},
  issn = {03043975},
  doi = {10.1016/0304-3975(79)90009-4},
  url = {https://linkinghub.elsevier.com/retrieve/pii/0304397579900094}
}

@article{haimovich1985bounds,
  title = {Bounds and {{Heuristics}} for {{Capacitated Routing Problems}}},
  author = {Haimovich, M. and Rinnooy Kan, A. H. G.},
  year = 1985,
  month = nov,
  journal = {Mathematics of Operations Research},
  volume = {10},
  number = {4},
  pages = {527--542},
  issn = {0364-765X, 1526-5471},
  doi = {10.1287/moor.10.4.527},
  url = {https://pubsonline.informs.org/doi/10.1287/moor.10.4.527}
}

@article{held1962dynamic,
  title = {A {{Dynamic Programming Approach}} to {{Sequencing Problems}}},
  author = {Held, Michael and Karp, Richard M.},
  year = 1962,
  month = mar,
  journal = {Journal of the Society for Industrial and Applied Mathematics},
  volume = {10},
  number = {1},
  pages = {196--210},
  issn = {0368-4245, 2168-3484},
  doi = {10.1137/0110015},
  url = {https://epubs.siam.org/doi/10.1137/0110015}
}

@article{irnich2006shortest,
  title = {The {{Shortest-Path Problem}} with {{Resource Constraints}} and {\emph{k}}-{{Cycle Elimination}} for {\emph{k}} {$\geq$} 3},
  author = {Irnich, Stefan and Villeneuve, Daniel},
  year = 2006,
  month = aug,
  journal = {INFORMS Journal on Computing},
  volume = {18},
  number = {3},
  pages = {391--406},
  issn = {1091-9856, 1526-5528},
  doi = {10.1287/ijoc.1040.0117},
  url = {https://pubsonline.informs.org/doi/10.1287/ijoc.1040.0117}
}

@article{jepsen2008subset,
  title = {Subset-{{Row Inequalities Applied}} to the {{Vehicle-Routing Problem}} with {{Time Windows}}},
  author = {Jepsen, Mads and Petersen, Bj{\o}rn and Spoorendonk, Simon and Pisinger, David},
  year = 2008,
  month = apr,
  journal = {Operations Research},
  volume = {56},
  number = {2},
  pages = {497--511},
  issn = {0030-364X, 1526-5463},
  doi = {10.1287/opre.1070.0449},
  url = {https://pubsonline.informs.org/doi/10.1287/opre.1070.0449}
}

@incollection{karp1972reducibility,
  title = {Reducibility among {{Combinatorial Problems}}},
  booktitle = {Complexity of {{Computer Computations}}},
  author = {Karp, Richard M.},
  editor = {Miller, Raymond E. and Thatcher, James W. and Bohlinger, Jean D.},
  year = 1972,
  pages = {85--103},
  publisher = {Springer US},
  address = {Boston, MA},
  doi = {10.1007/978-1-4684-2001-2_9},
  url = {http://link.springer.com/10.1007/978-1-4684-2001-2\_9},
  isbn = {978-1-4684-2003-6 978-1-4684-2001-2}
}

@article{kruskal1956shortest,
  title = {On the Shortest Spanning Subtree of a Graph and the Traveling Salesman Problem},
  author = {Kruskal, Joseph B.},
  year = 1956,
  month = feb,
  journal = {Proceedings of the American Mathematical Society},
  volume = {7},
  number = {1},
  pages = {48--50},
  issn = {1088-6826, 0002-9939},
  doi = {10.1090/S0002-9939-1956-0078686-7},
  url = {https://www.ams.org/proc/1956-007-01/S0002-9939-1956-0078686-7/}
}

@article{martinelli2014efficient,
  title = {Efficient Elementary and Restricted Non-Elementary Route Pricing},
  author = {Martinelli, Rafael and Pecin, Diego and Poggi, Marcus},
  year = 2014,
  month = nov,
  journal = {European Journal of Operational Research},
  volume = {239},
  number = {1},
  pages = {102--111},
  issn = {03772217},
  doi = {10.1016/j.ejor.2014.05.005},
  url = {https://linkinghub.elsevier.com/retrieve/pii/S0377221714004123}
}

@article{michelini2026comparative,
  title = {A Comparative Study of Branch-and-price Algorithms for Vehicle Routing with Time Windows and Waiting Time Costs},
  author = {Michelini, Stefano and K{\"u}{\c c}{\"u}kayd{\i}n, Hande and Arda, Yasemin},
  year = 2026,
  month = feb,
  journal = {International Transactions in Operational Research},
  pages = {itor.70170},
  issn = {0969-6016, 1475-3995},
  doi = {10.1111/itor.70170},
  url = {https://onlinelibrary.wiley.com/doi/10.1111/itor.70170}
}

@article{morais2024exact,
  title = {Exact and Heuristic Algorithms for Minimizing the Makespan on a Single Machine Scheduling Problem with Sequence-Dependent Setup Times and Release Dates},
  author = {Morais, Rafael and Bulh{\~o}es, Teobaldo and Subramanian, Anand},
  year = 2024,
  month = jun,
  journal = {European Journal of Operational Research},
  volume = {315},
  number = {2},
  pages = {442--453},
  issn = {03772217},
  doi = {10.1016/j.ejor.2023.11.024},
  url = {https://linkinghub.elsevier.com/retrieve/pii/S0377221723008652}
}

@article{pessoa2020generic,
  title = {A Generic Exact Solver for Vehicle Routing and Related Problems},
  author = {Pessoa, Artur and Sadykov, Ruslan and Uchoa, Eduardo and Vanderbeck, Fran{\c c}ois},
  year = 2020,
  month = sep,
  journal = {Mathematical Programming},
  volume = {183},
  number = {1},
  pages = {483--523},
  issn = {1436-4646},
  doi = {10.1007/s10107-020-01523-z},
  url = {https://doi.org/10.1007/s10107-020-01523-z}
}

@inproceedings{queiroga202110000,
  title = {10,000 Optimal {{CVRP}} Solutions for Testing Machine Learning Based Heuristics},
  booktitle = {{{AAAI-22 Workshop}} on {{Machine Learning}} for {{Operations Research}}},
  author = {Queiroga, Eduardo and Sadykov, Ruslan and Uchoa, Eduardo and Vidal, Thibaut},
  year = 2022,
  url = {https://openreview.net/forum?id=yHiMXKN6nTl}
}

@article{righini2006symmetry,
  title = {Symmetry Helps: {{Bounded}} Bi-Directional Dynamic Programming for the Elementary Shortest Path Problem with Resource Constraints},
  shorttitle = {Symmetry Helps},
  author = {Righini, Giovanni and Salani, Matteo},
  year = 2006,
  month = sep,
  journal = {Discrete Optimization},
  volume = {3},
  number = {3},
  pages = {255--273},
  issn = {15725286},
  doi = {10.1016/j.disopt.2006.05.007},
  url = {https://linkinghub.elsevier.com/retrieve/pii/S1572528606000417}
}

@article{righini2008new,
  title = {New Dynamic Programming Algorithms for the Resource Constrained Elementary Shortest Path Problem},
  author = {Righini, Giovanni and Salani, Matteo},
  year = 2008,
  month = may,
  journal = {Networks},
  volume = {51},
  number = {3},
  pages = {155--170},
  issn = {0028-3045, 1097-0037},
  doi = {10.1002/net.20212},
  url = {https://onlinelibrary.wiley.com/doi/10.1002/net.20212}
}

@article{roberti2014dynamic,
  title = {Dynamic {{{\emph{ng}}}}-{{Path Relaxation}} for the {{Delivery Man Problem}}},
  author = {Roberti, Roberto and Mingozzi, Aristide},
  year = 2014,
  month = aug,
  journal = {Transportation Science},
  volume = {48},
  number = {3},
  pages = {413--424},
  issn = {0041-1655, 1526-5447},
  doi = {10.1287/trsc.2013.0474},
  url = {https://pubsonline.informs.org/doi/10.1287/trsc.2013.0474}
}

@article{sadykov2021bucket,
  title = {A {{Bucket Graph}}--{{Based Labeling Algorithm}} with {{Application}} to {{Vehicle Routing}}},
  author = {Sadykov, Ruslan and Uchoa, Eduardo and Pessoa, Artur},
  year = 2021,
  month = jan,
  journal = {Transportation Science},
  volume = {55},
  number = {1},
  pages = {4--28},
  issn = {0041-1655, 1526-5447},
  doi = {10.1287/trsc.2020.0985},
  url = {https://pubsonline.informs.org/doi/10.1287/trsc.2020.0985}
}

@article{solomon1987algorithms,
  title = {Algorithms for the {{Vehicle Routing}} and {{Scheduling Problems}} with {{Time Window Constraints}}},
  author = {Solomon, Marius M.},
  year = 1987,
  month = apr,
  journal = {Operations Research},
  volume = {35},
  number = {2},
  pages = {254--265},
  issn = {0030-364X, 1526-5463},
  doi = {10.1287/opre.35.2.254},
  url = {https://pubsonline.informs.org/doi/10.1287/opre.35.2.254}
}

@article{spliet2023technical,
  title = {Technical {{Note}}---{{The Complexity}} of the {{Pricing Problem}} of the {{Set Partitioning Formulation}} of {{Vehicle Routing Problems}}},
  author = {Spliet, Remy},
  year = 2023,
  month = sep,
  journal = {Operations Research},
  volume = {71},
  number = {5},
  pages = {1454--1457},
  issn = {0030-364X, 1526-5463},
  doi = {10.1287/opre.2023.2481},
  url = {https://pubsonline.informs.org/doi/10.1287/opre.2023.2481}
}

@article{tilk2018branch,
  title = {Branch-and-{{Price}}-and-{{Cut}} for the {{Active-Passive Vehicle-Routing Problem}}},
  author = {Tilk, Christian and Bianchessi, Nicola and Drexl, Michael and Irnich, Stefan and Meisel, Frank},
  year = 2018,
  month = mar,
  journal = {Transportation Science},
  volume = {52},
  number = {2},
  pages = {300--319},
  issn = {0041-1655, 1526-5447},
  doi = {10.1287/trsc.2016.0730},
  url = {https://pubsonline.informs.org/doi/10.1287/trsc.2016.0730}
}

@article{uchoa2017new,
  title = {New Benchmark Instances for the {{Capacitated Vehicle Routing Problem}}},
  author = {Uchoa, Eduardo and Pecin, Diego and Pessoa, Artur and Poggi, Marcus and Vidal, Thibaut and Subramanian, Anand},
  year = 2017,
  month = mar,
  journal = {European Journal of Operational Research},
  volume = {257},
  number = {3},
  pages = {845--858},
  issn = {03772217},
  doi = {10.1016/j.ejor.2016.08.012},
  url = {https://linkinghub.elsevier.com/retrieve/pii/S0377221716306270}
}

@article{you2026routeopt,
  title = {{{RouteOpt}}: {{An Open-Source Modular Exact Solver}} for {{Vehicle Routing Problems}}},
  shorttitle = {{{RouteOpt}}},
  author = {You, Zhengzhong and Yang, Yu},
  year = 2026,
  month = may,
  journal = {INFORMS Journal on Computing},
  doi = {10.1287/ijoc.2025.1415},
  url = {https://pubsonline.informs.org/doi/10.1287/ijoc.2025.1415}
}

\ECSwitch
\renewcommand{\theHsection}{EC.\arabic{section}}
\renewcommand{\theHfigure}{EC.\arabic{figure}}
\renewcommand{\theHtable}{EC.\arabic{table}}
\renewcommand{\theHequation}{EC.\arabic{equation}}
\renewcommand{\theHtheorem}{EC.\arabic{theorem}}
\renewcommand{\theHlemma}{EC.\arabic{lemma}}
\renewcommand{\theHproposition}{EC.\arabic{proposition}}
\setcounter{algocf}{0}
\renewcommand{\thealgocf}{EC.\arabic{algocf}}
\renewcommand{\theHalgocf}{EC.\arabic{algocf}}

\ECHead{Proofs, Supplementary Results, and Additional Computational Experiments}

\section{Proofs for Section~\ref{sec:model}}
\label{ec:model}

\subsection{Proof of Lemma~\ref{lem:three}}
\label{ec:proofThree}

\proof{Proof.}
Let $s=(v_1,\ldots,v_\ell)$.

\emph{Step 1. Memory sets along $s$.} The labeling rules start from
$M=\emptyset$, so the memory set after the first visit is
$M_1=\{v_1\}$, and the memory set after visit $j+1$ is
$M_{j+1}=(M_j\cap N_{v_{j+1}})\cup\{v_{j+1}\}$ for $j<\ell$. The extension rule~(i)
admits visit $j+1$ if and only if $v_{j+1}\notin M_j$, so $s$ is an
\textit{ng}-sequence if and only if $v_{j+1}\notin M_j$ for every
$j<\ell$. For an item $u$ and a position $j\le\ell$, we say that
condition $(\ast)$ holds if some position $p\le j$ satisfies $v_p=u$
and $v_r\in R_u$ for all $r$ with $p<r\le j$. We show by induction on
$j$ that $u\in M_j$ if and only if $(\ast)$ holds for $u$ and $j$. For
$j=1$, both statements say that $u=v_1$. Suppose that the equivalence
holds for some $j<\ell$. By the update rule, $u\in M_{j+1}$ if and only
if $u=v_{j+1}$, or $u\in M_j$ and $u\in N_{v_{j+1}}$. By the induction hypothesis and the definition of the region, the second
alternative means that $(\ast)$ holds for $u$ and $j$ and that
$v_{j+1}\in R_u$. By the definition of $(\ast)$, these two alternatives say exactly that $(\ast)$ holds for $u$ and $j+1$ with $p=j+1$ and with some $p\le j$, respectively. Hence the equivalence
holds for $j+1$.

\emph{Step 2. Equivalence of (a) and (b).} Fix $j<\ell$ and let
$u=v_{j+1}$. If $s$ does not visit $u$ before position $j+1$, then
$u\notin M_j$ by Step~1. Otherwise, let $p^\star\le j$ be the last
position before $j+1$ with $v_{p^\star}=u$. The segment
$(v_{p^\star},\ldots,v_{j+1})$ is a cycle at $u$ by the choice of $p^\star$. If this cycle passes through an
item $v_r\notin R_u$, every position $p\le p^\star$ with $v_p=u$ is
followed by $v_r$ before position $j+1$, so $(\ast)$ fails for $u$ and
$j$, and $u\notin M_j$. If the cycle passes only through items of
$R_u$, the position $p^\star$ satisfies $(\ast)$, and $u\in M_j$. Every
cycle $(v_p,\ldots,v_q)$ at an item $u$ in $s$ arises in this way with
$q=j+1$, since $p$ is the position of the last visit to $u$ before position $q$. Hence
$s$ is an \textit{ng}-sequence if and only if every cycle at an item
$u$ passes through an item outside $R_u$, that is, an item that forgets $u$, so statements
(a) and (b) are equivalent.

\emph{Step 3. Equivalence of (b) and (c).} Since $u\in N_u$, every item
$u$ belongs to its region $R_u$. Suppose that (b) holds and that a stay
of $s$ in $R_u$ visits $u$ twice. Two visits to $u$ within
this stay with no visit to $u$ between them bound a cycle at $u$ whose intermediate items lie in the stay
and hence in $R_u$, which contradicts (b). Conversely, suppose that (c)
holds, and consider a cycle at $u$. Its first and last visits equal $u\in R_u$. If
all its intermediate items belonged to $R_u$, the cycle would lie in
one stay of $s$ in $R_u$, and this stay would visit $u$ twice, which
contradicts (c). The cycle therefore passes through an item outside
$R_u$, which forgets $u$.
\Halmos\endproof

\subsection{Proof of Proposition~\ref{prop:leaks}}
\label{ec:proofLeaks}

\proof{Proof.}
\emph{Step 1. Leaks determine the admitted sequences.} Suppose that
$\Lambda_N\subseteq\Lambda_{N'}$, and let $s\in\mathcal S_N$. Consider a
cycle at an item $u$ in $s$. By Lemma~\ref{lem:three}(b), it passes
through an item $v$ that forgets $u$ under $N$. The sequence $(u,v,u)$
is a subsequence of $s$ and is therefore feasible by
Assumption~\ref{ass:heredity}(i), so $(u,v)\in\Phi$. Hence
$(u,v)\in\Lambda_N\subseteq\Lambda_{N'}$, and $v$ forgets $u$ under
$N'$ as well. Every cycle in $s$ thus passes through an item that
forgets the returning item under $N'$, and $s\in\mathcal S_{N'}$ by
Lemma~\ref{lem:three}. Conversely, suppose that $\mathcal
S_N\subseteq\mathcal S_{N'}$, and let $(u,v)\in\Lambda_N$. The sequence
$(u,v,u)$ is feasible because $(u,v)\in\Phi$, and its only cycle
passes through $v$, which forgets $u$ under $N$. By
Lemma~\ref{lem:three}, $(u,v,u)\in\mathcal S_N\subseteq\mathcal
S_{N'}$, and the same lemma applied to $N'$ shows that $v$ forgets $u$
under $N'$. Hence $(u,v)\in\Lambda_{N'}$.

\emph{Step 2. Column-exactness.} Let $N'$ be the \textit{ng}-set collection with $N'_v=V$
for every $v\in V$. It has no leaks, and every region $R_u$ equals $V$,
so the only stay of a sequence in $R_u$ is the sequence itself.
Lemma~\ref{lem:three}(c) therefore gives $\mathcal S_{N'}=\mathcal
S_E$. An elementary sequence has no cycles, so
Lemma~\ref{lem:three}(b) gives $\mathcal S_E\subseteq\mathcal S_N$ for
every \textit{ng}-set collection $N$. Consequently, $\mathcal S_N=\mathcal S_E$ if and only
if $\mathcal S_N\subseteq\mathcal S_{N'}$, which by Step~1 holds if and
only if $\Lambda_N\subseteq\Lambda_{N'}=\emptyset$. Finally,
$\Lambda_N=\emptyset$ means that $u\in N_v$ for every $(u,v)\in\Phi$,
that is, $J(v)\subseteq N_v$ for every $v\in V$.
\Halmos\endproof

\subsection{Proof of Theorem~\ref{thm:toll}}
\label{ec:proofToll}

\proof{Proof.}
\emph{Part (a).} The first inequality holds because $\mathcal
S_E\subseteq\mathcal S_N$. For the second, suppose first that
$\kappa_N=\infty$. If $z_N>0$, the right side is infinite. If $z_N=0$, every
sequence with positive weight in an optimal solution of
Eq.~\eqref{eq:master} over $\mathcal S_N$ costs zero, and every item $u$
is visited by such a sequence $s$. The triangle inequality bounds $c(0,u)$ by the cost of the
part of $s$ before the visit and $c(u,0)$ by the cost of the part after
it, so $\rho_u\le c(s)=0$. The single-item sequences then cover every
item at cost $\sum_u\rho_u=0$, and $z_E=0$.

Suppose now that $\kappa_N<\infty$, so that $\rho_u\le\kappa_N\,t_u(N)$
for every item $u$ with an outgoing leak. We turn every sequence
$s=(v_1,\ldots,v_\ell)\in\mathcal S_N$ into elementary sequences. Scan
$s$ in order, and start a new block whenever the next item already
appears in the current block. Each block is an elementary segment of $s$
and is feasible by Assumption~\ref{ass:heredity}(i). The blocks
partition the visits of $s$, so replacing $s$ by its blocks, each with
the weight of $s$, preserves every covering constraint of
Eq.~\eqref{eq:master}.

Consider a split before position $j$, where $v_j=u$, and let $w=v_{j-1}$
be the last item of the current block. The split replaces the arc
$(w,u)$ by the arcs $(w,0)$ and $(0,u)$. The triangle inequality
$c(w,0)\le c(w,u)+c(u,0)$ shows that the split adds at most
$c(0,u)+c(u,0)=\rho_u$ to the cost. Let $i<j$ be the position of the visit to
$u$ in the current block. The segment $(v_i,\ldots,v_j)$ is a cycle at
$u$ because the current block is elementary. By Lemma~\ref{lem:three}(b), it passes through an item $v$ that
forgets $u$, and $(u,v,u)$ is a subsequence of $s$ and hence feasible,
so $(u,v)\in\Lambda_N$. By the triangle inequality, the arcs of this cycle cost at least $c(u,v)+c(v,u)=r(u,v)\ge t_u(N)$. The split
therefore adds at most $\rho_u\le\kappa_N\,t_u(N)$, which is at most
$\kappa_N$ times the cost of the arcs of its cycle. These arcs leave
positions $i,\ldots,j-1$ of the block that the split ends, and different
splits end different blocks, so the cycles of different splits share no
arc of $s$. The blocks of $s$ thus cost at most $(1+\kappa_N)\,c(s)$.
Applying this construction to an optimal solution of
Eq.~\eqref{eq:master} over $\mathcal S_N$ yields a feasible solution
over $\mathcal S_E$ of cost at most $(1+\kappa_N)z_N$, so $z_E\le
(1+\kappa_N)z_N$.

\emph{Part (b), general costs.} Let $\kappa\ge 1$, $m\ge 2$, $d>0$, and
$L=\kappa md$. Let $V=\{1,\ldots,m\}$, set $c(0,v)=L$ and $c(v,0)=0$
for all $v\in V$, and set $c(u,v)=((v-u)\bmod m)\,d$ for distinct
$u,v\in V$. These costs are cyclic distances on $V$, so they satisfy
the triangle inequality on $V$. Since $\kappa\ge 1$, we also have
$c(u,w)\le(m-1)d<L=c(u,0)+c(0,w)$, and the triangle inequality holds on
$V_0$. Let every item remember only itself, and let the feasible
sequences be the sequences with at most $Q$ visits, where
$Q\ge\max\{3,m\}$. Every ordered pair of distinct items is a leak
with $r(u,v)=md$ and $\rho_u=L$, so $\kappa_N=\kappa$.

A sequence $s$ with $\ell$ visits pays $L$ on opening and at least $d$
on each of its $\ell-1$ transitions, so $c(s)\ge\ell d+(L-d)$. Summing
the covering constraints shows that every feasible solution $\lambda$ of
Eq.~\eqref{eq:master} satisfies $\sum_s\ell(s)\lambda_s=m$, where
$\ell(s)$ is the number of visits of $s$. If every sequence of a
relaxation has at most $\bar\ell$ visits, then $c(s)\ge
\ell(s)\bigl(d+(L-d)/\bar\ell\bigr)$ because $L\ge 2d>d$, and the relaxation
has value at least $m\bigl(d+(L-d)/\bar\ell\bigr)$. Elementary sequences
have at most $m$ visits, so $z_E\ge L+(m-1)d$, and the sequences of
$\mathcal S_N$ have at most $Q$ visits, so $z_N\ge(m/Q)(L+(Q-1)d)$. For
$i=1,\ldots,m$, the sequence that starts at $i$ and visits
$i,i+1,\ldots$ cyclically pays exactly $d$ per transition. When these $m$ sequences make the same number of visits, together they visit every item equally often. With $m$
visits and weight $1/m$ each, these $m$ sequences form an elementary
solution of cost $L+(m-1)d$. With $Q$ visits and weight $1/Q$ each, they
form a solution over $\mathcal S_N$ of cost $(m/Q)(L+(Q-1)d)$, because
every cycle passes through an item that forgets the revisited item.
Hence $z_E=L+(m-1)d$ and $z_N=(m/Q)(L+(Q-1)d)$, and as $Q$ grows,
$z_E/z_N$ tends to $(\kappa m+m-1)/m=\kappa+1-1/m$. Choosing $m>1/\varepsilon$
and then $Q$ large enough gives $z_E/z_N>1+\kappa-\varepsilon$.

\emph{Part (b), symmetric costs.} Let $\kappa\ge 1/2$, $d>0$, and
$L=\kappa d$. Take two items, $1$ and $2$, at cost $L$ from $0$ in both
directions and at cost $d$ from each other. The triangle inequality
holds because $d\le 2L$. Let each item remember only itself, and
let the feasible sequences be the sequences with at most $Q$ visits,
where $Q\ge 3$. Both arcs between the items are leaks, and
$\kappa_N=2L/(2d)=\kappa$. A feasible sequence with $\ell$ visits
alternates between the items and costs $2L-d+\ell d$. Since every
solution $\lambda$ of Eq.~\eqref{eq:master} satisfies
$\sum_s\ell(s)\lambda_s=2$, its cost is $(2L-d)\sum_s\lambda_s+2d$, with
$2L-d\ge 0$. Over $\mathcal S_N$, the bound $\ell(s)\le Q$ gives
$\sum_s\lambda_s\ge 2/Q$, and the two alternating sequences with $Q$
visits, each with weight $1/Q$, cover both items at this bound, so
$z_N=2d+2(2L-d)/Q$. Over $\mathcal S_E$, the bound $\ell(s)\le 2$ gives
$\sum_s\lambda_s\ge 1$, and the sequence $(1,2)$ attains it, so
$z_E=2L+d$. As $Q$ grows, $z_E/z_N$ tends to $L/d+1/2=\kappa+1/2$, and a
large $Q$ gives $z_E/z_N>\kappa+1/2-\varepsilon$.
\Halmos\endproof

\subsection{Proof of Lemma~\ref{lem:detour}}
\label{ec:proofDetour}

\proof{Proof.}
\emph{Step 1. Covering and partitioning have the same value.} Let
$z_E^{\ge}$ denote the optimal value of the set-covering relaxation, in
which the partitioning constraints of Eq.~\eqref{eq:master} over $\mathcal S_E$ become
$\sum_{s\in\mathcal S_E}a_u(s)\lambda_s\ge 1$ for $u\in V$. Every
solution of Eq.~\eqref{eq:master} is feasible for this relaxation, so
$z_E^{\ge}\le z_E$. Conversely, let $\lambda$ be feasible for the
covering relaxation, and treat the items one at a time. Suppose that the
current item $u$ has coverage $1+\xi$ with $\xi>0$. An elementary
sequence visits $u$ at most once, so the sequences that visit $u$ have
total weight $1+\xi$, and we can choose $\alpha_s\in[0,\lambda_s]$ for
these sequences with $\sum_s\alpha_s=\xi$. For each such $s$, move the
weight $\alpha_s$ from $s$ to the sequence $s\setminus u$ obtained by
deleting the visit to $u$, or remove the weight if $s=(u)$. The sequence
$s\setminus u$ is elementary and feasible by
Assumption~\ref{ass:heredity}(i), and the triangle inequality gives
$c(s\setminus u)\le c(s)$. Removing weight from $(u)$ saves
$\alpha_{(u)}\rho_u\ge 0$. The moves therefore do not increase the
cost, they reduce the coverage of $u$ to $1$, and they preserve the
coverage of every other item. Moves for later items replace sequences by
sequences with the same coverage of $u$, so the coverage of $u$ stays
$1$. After all items have been treated, the modified $\lambda$ is a solution of
Eq.~\eqref{eq:master} over $\mathcal S_E$ of no greater cost. Hence
$z_E=z_E^{\ge}$.

\emph{Step 2. A bounded optimal dual vector.} By
Assumption~\ref{ass:heredity}(ii), every single-item sequence belongs to
$\mathcal S_E$, so the covering relaxation is feasible, and its value is
at least zero. By strong LP duality, it has an optimal dual vector
$y^\star\ge 0$ with $\sum_{u\in V}y^\star_u=z_E^{\ge}=z_E$ and
$\sum_{u\in V(s')}y^\star_u\le c(s')$ for all $s'\in\mathcal S_E$. The
dual of Eq.~\eqref{eq:master} over $\mathcal S_E$ has the same
constraints, but its variables are free in sign, so $y^\star$ is feasible for it. Because the value of $y^\star$ equals
$z_E$, weak LP duality makes $y^\star$ optimal for this dual. The dual constraint for the single-item sequence $(u)$
gives $y^\star_u\le c((u))=\rho_u$.

\emph{Step 3. Proof of Eq.~\eqref{eq:detour}.} Let $y^\star$ be an
optimal dual vector of Eq.~\eqref{eq:master} over $\mathcal S_E$, and
let $s\in\mathcal S_N$. Choose $s'\in\mathcal S_E$ with $V(s')=V(s)$ and
$c(s')=c(s)-\delta_E(s)$. Dual feasibility of $y^\star$ at $s'$ gives
$\sum_{u\in V(s)}y^\star_u\le c(s)-\delta_E(s)$, and therefore
\[
  \sum_{u\in V}a_u(s)y^\star_u-c(s)
  =\sum_{u\in V(s)}y^\star_u+\sum_{u\in V(s)}(a_u(s)-1)y^\star_u-c(s)
  \le\sum_{u\in V(s)}(a_u(s)-1)y^\star_u-\delta_E(s).
\]
Let $\lambda$ be a feasible solution of Eq.~\eqref{eq:master} over
$\mathcal S_N$. Substituting the covering constraints
$1=\sum_{s}a_u(s)\lambda_s$ into $z_E=\sum_{u}y^\star_u$ gives
$z_E-\sum_{s}c(s)\lambda_s=\sum_{s}\lambda_s\bigl(\sum_{u}a_u(s)y^\star_u-c(s)\bigr)$.
Because
$\lambda\ge 0$, bounding each bracket by the preceding right side and then by its positive part gives Eq.~\eqref{eq:detour}.

\emph{Step 4. Exactness.} By Assumption~\ref{ass:heredity}, the set
$\mathcal S_N$ is finite and contains every single-item sequence, so
Eq.~\eqref{eq:master} over $\mathcal S_N$ is feasible with value at least zero and, by strong LP duality, has an optimal dual vector.
If $z_N=z_E$, an optimal dual vector over $\mathcal S_N$ has value $z_E$
and satisfies the constraints of all sequences of $\mathcal
S_N\supseteq\mathcal S_E$, so it is an optimal dual vector over
$\mathcal S_E$ with the stated property. Conversely, if an optimal dual
vector $y^\star$ over $\mathcal S_E$ satisfies $\sum_u
a_u(s)y^\star_u\le c(s)$ for every $s\in\mathcal S_N$, then weak LP
duality over $\mathcal S_N$ gives $z_N\ge\sum_u y^\star_u=z_E$, and
$z_N\le z_E$ holds because $\mathcal S_E\subseteq\mathcal S_N$.
\Halmos\endproof

\section{Proofs for Section~\ref{sec:weak}}
\label{ec:weak}

\subsection{Proof of Proposition~\ref{prop:misplaced}}
\label{ec:proofMisplaced}

\proof{Proof.}
Write $N:=N^{\mathrm{dis}}$ for the distance-based \textit{ng}-sets of size $k$.
Since $z_N\le z_E$, an instance that proves the claim for $\varepsilon=1$
also proves it for $\varepsilon>1$, so we may assume $\varepsilon\le 1$.

\emph{Step 1. The instance.} Let $m\ge 2$ and $D\ge m$ be integers. The
instance has $m$ sites. Site $j$ has two locations, and each location
has one \emph{flexible} customer and $k-1$ \emph{punctual} customers.
We write $x_j$ and $y_j$ for the flexible customers of site $j$. Costs
are symmetric and equal to travel times, there are no service times,
and there is no capacity constraint. The travel time is $0$ between customers at
the same location, $1$ between the two locations of a site, $2m$
between locations of different sites, and $D$ between the depot and
every customer. Since $1\le 2m\le 2D$, these costs satisfy the triangle
inequality. Every flexible customer has the time window $[D,D+2m-1]$.
Every punctual customer has a time window that consists of a single
instant. These instants are later than $D+2m-1$, they are pairwise at
least $2m$ apart, and they increase site by site and, within a site,
location by location. A sequence leaves the depot at time $0$ or later,
may wait at a customer, and may return to the depot at any time. Because
waiting is allowed and travel times satisfy the triangle inequality,
deleting a visit does not delay later visits, so subsequences of
feasible sequences are feasible. Every single customer can be served,
because every window lies at or after time $D$.

\emph{Step 2. Feasible sequences and the $2$-cycle digraph.} Two visits to
a punctual customer would take place at the same instant, and every
visit between them would take place at this instant as well. No other
customer can be served at this instant, so a punctual customer is never
visited twice. No flexible customer can follow a punctual one, because
the instants are later than the windows of the flexible customers. Two
flexible customers of different sites cannot be visited in the same
sequence, because their travel time $2m$ exceeds the window length
$2m-1$. The flexible visits of a feasible sequence therefore come first,
alternate between $x_j$ and $y_j$ for one site $j$, and lie at least one
time unit apart within $[D,D+2m-1]$, so there are at most $2m$ of them.
The remaining visits go to distinct punctual customers. The number of
visits is thus bounded, and with Step~1 this verifies all four conditions of Assumption~\ref{ass:heredity}. The
sequence $(x_j,y_j,x_j)$ is feasible with visits at times $D$, $D+1$,
and $D+2\le D+2m-1$, and so is $(y_j,x_j,y_j)$. By the previous
observations, no other sequence $(u,v,u)$ is feasible, so the arcs of
$\Phi$ are the pairs $(x_j,y_j)$ and $(y_j,x_j)$.

\emph{Step 3. \textit{ng}-Sets.} The $k-1$ other customers at the location
of a customer have $2$-cycle cost $0$ through it, and all other customers have
positive $2$-cycle cost. Every distance-based \textit{ng}-set $N_v$ therefore
consists of the $k$ customers at the location of $v$. No arc of $\Phi$
joins two customers at the same location, so every item $u\in
N_v\setminus\{v\}$ is wasted. The \textit{ng}-sets
$N'_{x_j}=N'_{y_j}=\{x_j,y_j\}$ and $N'_u=\{u\}$ for punctual $u$
satisfy $J(v)\subseteq N'_v$ for all $v$, so $N'$ is column-exact by
Proposition~\ref{prop:leaks}.

\emph{Step 4. Comparison of the bounds.} Every sequence costs at least
$2D$, and, by Step~2, a feasible elementary sequence visits at most one of the
customers $x_1,\ldots,x_m$. The covering constraints for these customers
therefore require total weight at least $m$, and $z_E\ge 2Dm$. For an
upper bound on $z_N$, use for each site $j$ the sequence that starts at
$x_j$ and alternates between $x_j$ and $y_j$ for $2m$ visits, at times
$D,D+1,\ldots,D+2m-1$. Every cycle at $x_j$ in this sequence passes
through $y_j$, and every cycle at $y_j$ passes through $x_j$. By Step~3, these two
customers forget each other under $N$, so the sequence is an
\textit{ng}-sequence by Lemma~\ref{lem:three}(b). It visits each of
$x_j$ and $y_j$ exactly $m$ times and costs $2D+2m-1$, so with weight
$1/m$ it covers both customers once, and the $m$ sites contribute
$2D+2m-1$ in total. Add one sequence with weight
one that visits all punctual customers in the order of their instants.
It is feasible because consecutive instants are at least $2m$ apart.
Its cost is $2D$ for leaving and returning to the depot, plus $1$
between the two locations of each site and $2m$ between consecutive
sites, which gives $2D+m+2m(m-1)$.
Hence
\[
  z_N\le(2D+2m-1)+2D+m+2m(m-1)=4D+(2m-1)(m+1),
\]
and dividing by $z_E\ge 2Dm$ gives
$z_N/z_E\le 2/m+(2m-1)(m+1)/(2Dm)<2/m+(m+1)/D$. For
$m=\lceil 4/\varepsilon\rceil$ and $D=\lceil 2(m+1)/\varepsilon\rceil$,
each of the two terms is at most $\varepsilon/2$, and this choice
satisfies $m\ge 2$ and $D\ge m$ because $\varepsilon\le 1$.
\Halmos\endproof

\subsection{Proof of Theorem~\ref{thm:return}}
\label{ec:proofReturn}

\proof{Proof.}
\emph{Part (a), Step 1. Inclusion of leaks.} Let $(u,v)$ be a leak of
$N^{\mathrm{cyc}}$. Then $u\in J(v)$ and $u\notin N^{\mathrm{cyc}}_v$.
Hence $|J(v)|\ge k$, since otherwise $N^{\mathrm{cyc}}_v$ would contain
$J(v)$. The $k-1$ members of $J(v)$ in
$N^{\mathrm{cyc}}_v\setminus\{v\}$ therefore precede $u$ in the order of $v$ that defines $N^{\mathrm{dis}}_v$, so $u\notin
N^{\mathrm{dis}}_v$, and $(u,v)$ is a leak of $N^{\mathrm{dis}}$.
Thus $\Lambda_{N^{\mathrm{cyc}}}\subseteq\Lambda_{N^{\mathrm{dis}}}$, and
Proposition~\ref{prop:leaks} gives
$\mathcal S_{N^{\mathrm{cyc}}}\subseteq\mathcal S_{N^{\mathrm{dis}}}$
and hence $z_{N^{\mathrm{cyc}}}\ge z_{N^{\mathrm{dis}}}$.

\emph{Step 2. A matching leak of $N$.} Let $N$ be an \textit{ng}-set collection with
$|N_v|\le k$ for every $v$, and let $(u,v)$ be a leak of
$N^{\mathrm{cyc}}$. By Step~1, the $k-1$ members of $J(v)$ in
$N^{\mathrm{cyc}}_v\setminus\{v\}$ together with $u$ are $k$ distinct
members of $J(v)$ whose $2$-cycle cost through $v$ is at most $r(u,v)$. The
\textit{ng}-set $N_v$ holds at most $k-1$ items other than $v$, so it omits
one of them, say $w$. Then $(w,v)\in\Phi$ and $w\notin N_v$, so
$(w,v)\in\Lambda_N$ and $r(w,v)\le r(u,v)$.

\emph{Step 3. The toll ratio.} There is nothing to prove if $\kappa_N=\infty$, or if $N^{\mathrm{cyc}}$ has no leak, because then
$\kappa_{N^{\mathrm{cyc}}}=0$. Suppose otherwise, let $(u,v)$ be a leak of
$N^{\mathrm{cyc}}$, and let $(w,v)$ be the leak of $N$ given by Step~2. Since
$\kappa_N<\infty$ and a ratio with a zero denominator counts as infinite, the toll $t_w(N)\le r(w,v)$ is positive, so
$0<r(w,v)\le r(u,v)$. Adding the triangle inequalities $c(0,u)\le
c(0,v)+c(v,u)$ and $c(u,0)\le c(u,v)+c(v,0)$ gives $\rho_u\le
\rho_v+r(u,v)$, and the same argument for $v$ and $w$ gives $\rho_v\le
\rho_w+r(w,v)$. Hence
\[
  \frac{\rho_u}{r(u,v)}\le 1+\frac{\rho_v}{r(u,v)}
  \le 1+\frac{\rho_v}{r(w,v)}
  \le 2+\frac{\rho_w}{r(w,v)}
  \le 2+\frac{\rho_w}{t_w(N)}\le 2+\kappa_N.
\]
Since $\rho_u/t_u(N^{\mathrm{cyc}})$ is the largest ratio
$\rho_u/r(u,v)$ over the leaks $(u,v)$ of $N^{\mathrm{cyc}}$ that leave $u$, taking
the maximum over all leaks of $N^{\mathrm{cyc}}$ gives $\kappa_{N^{\mathrm{cyc}}}\le
\kappa_N+2$.

\emph{Step 4. Equality for every $k\ge 2$.} Fix $k\ge 2$, and consider
the CVRP instance on a line with the depot at position $0$, customers
$1,\ldots,k-1$ at position $1$, customer $k$ at position $2$, and
customer $k+1$ at position $3$, with distances on the line as costs.
Customer $k$ has demand $1$, every other customer has demand $2$, and
the capacity is $5$. By the discussion after
Assumption~\ref{ass:heredity}, this instance is a hereditary model. The
$2$-cycle $(u,v,u)$ carries a load of twice the demand of $u$ plus the
demand of $v$, so it is feasible if and only if $k\in\{u,v\}$. Hence
$J(k)=V\setminus\{k\}$ and $J(u)=\{k\}$ for $u\ne k$. Every $u\ne k$
has the $2$-cycle cost $r(u,k)=2$, and the restart costs are $\rho_u=2$ for
$u\le k-1$ and $\rho_{k+1}=6$.

Since $k\ge 2$, the cycle-based collection has
$N^{\mathrm{cyc}}_u=\{u,k\}$ for $u\ne k$. The $k$ members of $J(k)$
tie at $2$-cycle cost $2$, and ties are broken by index, so
$N^{\mathrm{cyc}}_k=\{1,\ldots,k\}$. No arc $(k,u)$ of $\Phi$ is a leak
of $N^{\mathrm{cyc}}$ because $k\in N^{\mathrm{cyc}}_u$, and no arc
$(u,k)$ with $u\le k-1$ is a leak because $u\in N^{\mathrm{cyc}}_k$. The
only leak of $N^{\mathrm{cyc}}$ is therefore $(k+1,k)$, and
$\kappa_{N^{\mathrm{cyc}}}=\rho_{k+1}/r(k+1,k)=3$.

Now let $N$ be an \textit{ng}-set collection with $|N_v|\le k$ for all $v$. The \textit{ng}-set
$N_k$ holds at most $k-1$ of the $k$ members of $J(k)$, so some $u\in
J(k)$ gives a leak $(u,k)$ of $N$. Then $t_u(N)\le r(u,k)=2$ and
$\rho_u\ge 2$, so $\kappa_N\ge\rho_u/t_u(N)\ge 1$. The \textit{ng}-set collection with
$N_k=\{2,\ldots,k+1\}$ and $N_u=\{u,k\}$ for $u\ne k$ has no leak
$(k,u)$ and no leak $(u,k)$ with $u\ne 1$, so its only leak is $(1,k)$,
and it attains $\kappa_N=\rho_1/r(1,k)=1$. By the lower bound above, it
minimizes $\kappa_N$, and $\kappa_{N^{\mathrm{cyc}}}=3=\kappa_N+2$.

\emph{Part (b).} If $|J(v)|<k$ for every $v$, then
$N^{\mathrm{cyc}}_v$ contains $J(v)$ for every $v$, and
Proposition~\ref{prop:leaks} gives $\mathcal S_{N^{\mathrm{cyc}}}=\mathcal
S_E$ and hence $z_{N^{\mathrm{cyc}}}=z_E$.
\Halmos\endproof

\subsection{Proof of Theorem~\ref{thm:hubs}}
\label{ec:proofHubs}

\proof{Proof.}
\emph{Part (a).} Let $u$ be a hub of $U$, and suppose that a sequence
$s\in\mathcal S_N$ visits $u$ twice during one stay in $U$. Two
visits to $u$ within this stay with no visit to $u$ between them bound a cycle at $u$ whose
intermediate items belong to $U$. By Lemma~\ref{lem:three}(b), one of
these items, say $v$, forgets $u$. The subsequence $(u,v,u)$ of $s$ is
feasible by Assumption~\ref{ass:heredity}(i), so $(u,v)\in\Phi$ and
hence $(u,v)\in\Lambda_N$ with $v\in U$, which contradicts the
definition of a hub. Every stay in $U$ therefore visits $u$ at most
once. Every visit to $u$ lies in a stay in $U$, so $a_u(s)\le\nu_U(s)$
for every $s\in\mathcal S_N$. For a feasible solution $\lambda$ of
Eq.~\eqref{eq:master} over $\mathcal S_N$, the covering constraint for $u$
then gives $e_\lambda(U)=\sum_s\nu_U(s)\lambda_s\ge\sum_s
a_u(s)\lambda_s=1$.

\emph{Part (b).} Suppose that $U$ has no hub. A singleton $\{u\}$ has
the hub $u$, because $\Phi$ contains no arc $(u,u)$, so $U$ has at
least two members. Let $u\in U$. Since $u$ is not a hub of $U$, there is
a leak $(u,v)$ with $v\in U$. As in Step~1 of the proof of Proposition~\ref{prop:leaks}, $(u,v,u)\in\mathcal S_N$, and this
sequence is a single stay in $U$ that visits $u$ twice. Now let a
sequence repeat an ordering of $U$. Consecutive visits are distinct
because $U$ has at least two members. A cycle at an item $u$ in this
sequence passes through all other members of $U$, and one of them
forgets $u$ because $u$ is not a hub. By Lemma~\ref{lem:three}, the
sequence is an \textit{ng}-sequence.

\emph{Part (c).} Suppose that $\Lambda_N$ contains a directed cycle with
vertex set $W$. Every member of $W$ has a leak to its successor on the
cycle, which lies in $W$, so $W$ has no hub. Conversely, suppose that a
nonempty set $U$ has no hub. Every member of $U$ then has a leak to
another member of $U$. Starting from any member and following such leaks
until a vertex repeats, which happens because $U$ is finite, produces a walk in $U$,
and the part of the walk between the two occurrences of the repeated vertex is a
directed cycle of $\Lambda_N$. Hence every nonempty subset of $V$ has a
hub if and only if $\Lambda_N$ is acyclic.
\Halmos\endproof

\subsection{Entry Arcs and Kruskal Groups}
\label{ec:kruskal}

Algorithm~\ref{alg:kruskal} formalizes the Kruskal-group construction of Section~\ref{sec:hubs}, and Lemma~\ref{lem:ec:kruskal} collects the arc-counting facts behind both constructions of entry-cost certificates in that section.

\begin{algorithm}[htbp]
\caption{Construction of Kruskal groups and lifetimes}
\label{alg:kruskal}
\setlength{\linewidth}{\hsize}
\setlength{\columnwidth}{\linewidth}
\small
\linespread{1.}\selectfont
\DontPrintSemicolon
\KwIn{$V_0=V\cup\{0\}$ and symmetric costs $c(u,v)=c(v,u)\ge 0$ for $u,v\in V_0$.}
\KwOut{Family $\mathcal K$, lifetimes $(\gamma_U)_{U\in\mathcal K}$, and MST weight $T$.}
$\mathcal M\leftarrow\{\{0\}\}\cup\{\{v\}:v\in V\}$,\quad $\mathcal K\leftarrow\emptyset$,\quad $T\leftarrow 0$,\quad $c_{\{v\}}^-\leftarrow 0\;\;(\forall v\in V)$\;
Sort edges $e=\{u,v\}\subseteq V_0$ by nondecreasing $c(e):=c(u,v)$\;
\For{each $e=\{u,v\}$ in sorted order}{
  Let $U_1,U_2\in\mathcal M$ with $u\in U_1$ and $v\in U_2$\;
  \If{$U_1\neq U_2$}{
    $T\leftarrow T+c(e)$,\quad $\mathcal M\leftarrow(\mathcal M\setminus\{U_1,U_2\})\cup\{U_1\cup U_2\}$\;
    \For{each $U\in\{U_1,U_2\}$ with $0\notin U$}{
      $c_U^+\leftarrow c(e)$,\quad $\gamma_U\leftarrow c_U^+-c_U^-$\;
      \If{$\gamma_U>0$}{$\mathcal K\leftarrow\mathcal K\cup\{U\}$\;}
    }
    \If{$0\notin U_1\cup U_2$}{$c_{U_1\cup U_2}^-\leftarrow c(e)$\;}
  }
}
\Return $(\mathcal K,(\gamma_U)_{U\in\mathcal K},T)$\;
\end{algorithm}

\begin{lemma}[Entry arcs and Kruskal groups]\label{lem:ec:kruskal}
Let $s=(v_1,\ldots,v_\ell)$ be a sequence, and set $v_0:=0$.
\begin{enumerate}
    \item[(a)] For a nonempty set $U\subseteq V$, let $I_U(s)$ be the set of indices $j\in\{1,\ldots,\ell\}$ with $v_j\in U$ and $v_{j-1}\notin U$. Then $|I_U(s)|=\nu_U(s)$, and $I_U(s)\cap I_{U'}(s)=\emptyset$ whenever $U\cap U'=\emptyset$.
    \item[(b)] Suppose that the costs are symmetric. For $t\geq 0$, let $H_t$ be the undirected graph on $V_0$ whose edges are the pairs $\{u,v\}$ of distinct vertices with $c(u,v)\leq t$. The vertex sets of the connected components of $H_t$ that do not contain $0$ are exactly the members of $\mathcal K_t:=\{U\in\mathcal K:c_U^-\leq t<c_U^+\}$.
    \item[(c)] If the costs are symmetric, then $\sum_{j=1}^{\ell}c(v_{j-1},v_j)\geq\sum_{U\in\mathcal K}\gamma_U\,\nu_U(s)$ and $T=\sum_{U\in\mathcal K}\gamma_U$.
\end{enumerate}
\end{lemma}

\proof{Proof.}
\emph{Part (a).} Let $(v_p,\ldots,v_q)$ be a stay of $s$ in $U$. Then
$v_p\in U$, and $v_{p-1}\notin U$ because either $p=1$ and $v_0=0$, or
$p>1$ and the stay is maximal. Hence $p\in I_U(s)$. Conversely, for
$j\in I_U(s)$, the longest segment of $s$ that starts at position $j$
and consists of members of $U$ is a stay in $U$, because $v_{j-1}\notin
U$. The map that sends a stay to its first position is therefore a
bijection onto $I_U(s)$, and $|I_U(s)|=\nu_U(s)$. If $U\cap
U'=\emptyset$, an index $j$ in both sets would give $v_j\in U\cap U'$,
which is impossible.

\emph{Part (b).} Algorithm~\ref{alg:kruskal} scans the edges in
nondecreasing order of cost, so the edges of cost at most $t$ form an
initial segment of the scan. Each scanned edge merges the parts of
$\mathcal M$ that contain its endpoints, so by induction over the scan
the parts of $\mathcal M$ are the vertex sets of the connected
components of the graph formed by the edges scanned so far. After the
initial segment, these are the components of $H_t$. Let $U$ be such a component with $0\notin U$. The
algorithm formed $U$ either at initialization, with $c_U^-=0$, or by a
merge at an edge of the initial segment, with $c_U^-\le t$. The
algorithm scans all pairs of vertices, so it ends with the single part
$V_0$. Hence $U$ later merges at an edge scanned after the initial
segment, whose cost is $c_U^+>t$. Then $\gamma_U=c_U^+-c_U^->0$, so
$U\in\mathcal K$ and $U\in\mathcal K_t$. Conversely, a member $U$ of
$\mathcal K_t$ is formed at cost $c_U^-\le t$, at initialization or during the initial
segment, and merges with another part at cost $c_U^+>t$, after the initial segment. Hence $U$ is a part
of $\mathcal M$ after the initial segment and is a component of $H_t$
that does not contain $0$.

\emph{Part (c).} Fix $t\ge 0$. By part~(b), the members of
$\mathcal K_t$ are pairwise disjoint. Let $U\in\mathcal K_t$ and $j\in
I_U(s)$. Then $v_j\in U$ and $v_{j-1}\notin U$, so $v_{j-1}$ and $v_j$
are distinct vertices in different components of $H_t$, and the definition of $H_t$ gives
$c(v_{j-1},v_j)>t$. By part~(a), the number of indices
$j\in\{1,\ldots,\ell\}$ with $c(v_{j-1},v_j)>t$ is therefore at least
$\sum_{U\in\mathcal K_t}\nu_U(s)$. Since $\int_0^\infty\mathbf
1[c>t]\,dt=c$ for every $c\ge 0$, integrating the number of such
indices over $t\ge 0$ gives $\sum_{j=1}^{\ell}c(v_{j-1},v_j)$. A group
$U\in\mathcal K$ belongs to $\mathcal K_t$ exactly for $t$ in the
interval $[c_U^-,c_U^+)$ of length $\gamma_U$, so integrating
$\sum_{U\in\mathcal K_t}\nu_U(s)$ gives $\sum_{U\in\mathcal
K}\gamma_U\nu_U(s)$, which proves the inequality.

For the identity, the spanning tree built by Algorithm~\ref{alg:kruskal}
consists of the $n$ merge edges. Its edges of cost at most $t$ are the
merge edges in the initial segment of part~(b). Each merge reduces the number of parts by one, so their number equals $(n+1)$ minus the
number of components of $H_t$. By part~(b), $H_t$ has $|\mathcal K_t|+1$
components, so exactly $|\mathcal K_t|$ tree edges cost more than $t$.
Integrating over $t\ge 0$ gives
$T=\int_0^\infty|\mathcal K_t|\,dt=\sum_{U\in\mathcal K}\gamma_U$.
\Halmos\endproof

Lemma~\ref{lem:ec:kruskal} yields two additional properties used in our certificate constructions. First, a set $U$ belongs to
$\mathcal K$ exactly when it belongs to $\mathcal K_t$ for some $t\ge
0$, and then $c_U^-$ is the least such $t$ and $c_U^+$ the supremum of
such $t$. By part~(b), $\mathcal K$ and the lifetimes are therefore
determined by the graphs $H_t$, which do not depend on how
Algorithm~\ref{alg:kruskal} breaks ties between edges of equal cost.
Second, the graph on $C\cup\{0'\}$ that Section~\ref{sec:cert} builds for a cell has
symmetric nonnegative costs, because $\sigma_{\mathrm{in}}\le
\sigma_{\mathrm{out}}$ and $\sigma_{\mathrm{in}}\le\rho_{\min}$ give
$\bar\sigma\ge\sigma_{\mathrm{in}}\ge 0$. Applied to this graph,
part~(c) shows that the lifetimes in $\mathcal K(C)$ sum to the weight
of an MST of the graph, which is the within-cell MST weight in
$T_{\mathrm{cell}}$.

\subsection{Proof of Proposition~\ref{prop:entry}}
\label{ec:proofEntryProp}

\proof{Proof.}
Let $\lambda$ be a feasible solution of
Eq.~\eqref{eq:master} over $\mathcal S_N$. Multiplying the certificate
inequality of each sequence $s$ by $\lambda_s\ge 0$ and summing gives
$\sum_s c(s)\lambda_s\ge\sum_{U\in\mathcal F}\gamma_U\,e_\lambda(U)$. By
Theorem~\ref{thm:hubs}(a), $e_\lambda(U)\ge 1$ for every
$U\in\mathcal F_N$, and the remaining terms are nonnegative, so the
cost of $\lambda$ is at least $\sum_{U\in\mathcal F_N}\gamma_U$. An
optimal $\lambda$ gives the bound on $z_N$. For the bound on $z_E$, let
$N'$ be the \textit{ng}-set collection with $N'_v=V$ for every $v\in V$. It has no leaks, so
every member of every set is a hub of the set and $\mathcal
F_{N'}=\mathcal F$. Proposition~\ref{prop:leaks} gives $\mathcal
S_{N'}=\mathcal S_E$, and the bound for $N'$ reads
$z_E\ge\sum_{U\in\mathcal F}\gamma_U$. If every feasible sequence makes at most $Q$ visits, then each sequence $s$ satisfies $\sum_{u\in U}a_u(s)\le Q\,\nu_U(s)$ for every $U\in\mathcal F$, so summing the covering constraints over $U$ gives $e_\lambda(U)\ge|U|/Q$. Combining this with Theorem~\ref{thm:hubs}(a) gives $e_\lambda(U)\ge\max\{1,|U|/Q\}=|U|/Q+(1-|U|/Q)^+$ for every $U\in\mathcal F_N$. Substituting these bounds into the weighted certificate inequality gives the last bound on $z_N$.
\Halmos\endproof

\subsection{Proof of Theorem~\ref{thm:entry}}
\label{ec:proofEntry}

\proof{Proof.}
\emph{Part (a).} Let $(\mathcal F,\gamma)$ be the groups and weights of construction~(i), and let $s=(v_1,\ldots,v_\ell)$ be any sequence with $v_0:=0$. For each $U\in\mathcal F$ and each $j\in I_U(s)$, the arc $(v_{j-1},v_j)$ enters $U$ from $V_0\setminus U$ and incurs cost at least $\gamma_U$. By Lemma~\ref{lem:ec:kruskal}(a), the index sets $I_U(s)$ are pairwise disjoint with $|I_U(s)|=\nu_U(s)$. Summing the lower bounds on the entering arcs and dropping the remaining arcs, whose costs are nonnegative, gives $c(s)\ge\sum_{U\in\mathcal F}\gamma_U\nu_U(s)$, so $(\mathcal F,\gamma)$ forms an entry-cost certificate.

\emph{Part (b).} Under symmetric costs, Lemma~\ref{lem:ec:kruskal}(c) and $c(v_\ell,0)\ge
0$ show that every sequence $s=(v_1,\ldots,v_\ell)$ satisfies
$c(s)\ge\sum_{U\in\mathcal K}\gamma_U\nu_U(s)$, so the Kruskal groups
with their lifetimes form an entry-cost certificate. Proposition~\ref{prop:entry} and the
identity $T=\sum_{U\in\mathcal K}\gamma_U$ of the same lemma then give $z_E\ge T$ and
$z_N\ge\sum_{U\in\mathcal K:U\text{ has a hub}}\gamma_U
=T-\sum_{U\in\mathcal K:U\text{ has no hub}}\gamma_U$.
\Halmos\endproof

\subsection{Proof of Proposition~\ref{prop:small}}
\label{ec:proofSmall}

\proof{Proof.}
\emph{Step 1. Hubs when all $2$-cycles are feasible.} Every ordered pair of
distinct members of $U$ belongs to $\Phi$, so a pair $(u,v)$ of distinct
members of $U$ is a leak exactly when $v$ forgets $u$. Hence, for
$W\subseteq U$, an item $u\in W$ is a hub of $W$ if and only if every
other member of $W$ remembers $u$.

\emph{Step 2. A large subset without a hub.} We remove hubs one at a time.
Set $U_0=U$. While $U_t$ is nonempty and has a hub, let $u_{t+1}$ be a
hub of $U_t$ and set $U_{t+1}=U_t\setminus\{u_{t+1}\}$. The removal
stops at some $t\le m$ with $U_t$ empty or without a hub. By Step~1,
every member of $U_{j-1}\setminus\{u_j\}$ remembers $u_j$, and
$U_t\subseteq U_{j-1}\setminus\{u_j\}$ for all $j\le t$, so every
member of $U_t$ remembers $u_1,\ldots,u_t$. If $U_t$ were empty, then
$t=m$, and by the same argument $u_m$ would remember $u_1,\ldots,u_{m-1}$ and itself, so
$|N_{u_m}|\ge m>k$, a contradiction. Hence $U_t$ is nonempty and has no
hub. Each member $v$ of $U_t$ remembers $u_1,\ldots,u_t$ and itself, so
$t+1\le|N_v|\le k$, and $|U_t|=m-t\ge m-k+1$.

\emph{Step 3. Acyclicity.} Suppose that the subgraph of $\Lambda_N$
induced by $U$ is acyclic. Every nonempty subset of $U$ then has a hub,
since otherwise following leaks inside the subset would close a directed
cycle as in the proof of Theorem~\ref{thm:hubs}(c). The removal of
Step~2 therefore continues until $U_m=\emptyset$, and it produces an
ordering $u_1,\ldots,u_m$ of $U$. By Step~1, $u_j$ remembers
$u_1,\ldots,u_{j-1}$, and it remembers itself, so
$\{u_1,\ldots,u_j\}\subseteq N_{u_j}$ for every $j$. Conversely,
suppose that an ordering $u_1,\ldots,u_m$ of $U$ satisfies
$\{u_1,\ldots,u_j\}\subseteq N_{u_j}$ for every $j$. A leak $(u_i,u_j)$
inside $U$ requires that $u_j$ forget $u_i$, so $i>j$. Every leak
inside $U$ thus points from a later to an earlier item of the ordering,
and the induced subgraph has no directed cycle.
\Halmos\endproof

\subsection{Proof of Proposition~\ref{prop:nearest}}
\label{ec:proofNearest}

\proof{Proof.}
\emph{Part (a).} Let $v\in U$. Every other member of $U$ has a smaller
$2$-cycle cost through $v$ than every item outside $U$, so the at most
$k-1$ other members of $U$ precede all items outside $U$ in the order of
$v$ and belong to $N_v$. The members of $U$ thus remember one another,
no leak joins two members of $U$, and every member of a nonempty subset
of $U$ is a hub of the subset.

\emph{Part (b).} Place $k$ customers at each of two sites on a ray from
the depot, at distances $L>0$ and $L+\xi$ with $0<\xi\le\varepsilon L$,
and let the feasible sequences be the sequences with at most $2k\beta$
visits. Customers at the same site have $2$-cycle cost $0$ through one
another, and customers at different sites have $2$-cycle cost $2\xi>0$, so
every customer remembers exactly the customers at its own site.
Consider the sequence that visits all customers of the first site, then
all customers of the second site, and repeats this $\beta$ times. It has
$2k\beta$ visits, so it is feasible. A cycle at a customer passes through
the customers of the other site, which forget it, so the sequence is an
\textit{ng}-sequence by Lemma~\ref{lem:three}(b). It costs
$2L+2\beta\xi$ and visits every customer $\beta$ times, so with weight $1/\beta$ it
covers every customer once, and $z_N\le(2L+2\beta\xi)/\beta$. Every elementary
sequence costs at least $2L$ and visits a given customer at most once,
so the covering constraint for this customer requires total weight at
least one, and $z_E\ge 2L$. Hence $z_N/z_E\le 1/\beta+\xi/L\le
1/\beta+\varepsilon$.
\Halmos\endproof

\subsection{Proof of Theorem~\ref{thm:anchors}}
\label{ec:proofAnchors}

\proof{Proof.}
\emph{Part (a), Step 1. Hubs.} Algorithm~\ref{alg:hubs} only adds items
to \textit{ng}-sets, so leaks only disappear during the algorithm, and a
hub of a set remains a hub. When the algorithm processes a set $U$
without a hub, it adds $h=h(U)\in U$ to $N^+_v$ for every $v\in U$ with
$(h,v)\in\Phi$. Afterwards no leak $(h,v)$ with $v\in U$ remains, so
$h$ is a hub of $U$. Every set of $\mathcal F$ therefore has a hub under
the final collection $N^+$. Since $N_v\subseteq N^+_v$ for every $v$, we have
$\Lambda_{N^+}\subseteq\Lambda_N$, and Proposition~\ref{prop:leaks}
gives $\mathcal S_{N^+}\subseteq\mathcal S_N$ and hence $z_{N^+}\ge
z_N$. Proposition~\ref{prop:entry} with $\mathcal F_{N^+}=\mathcal F$
gives $z_{N^+}\ge\sum_{U\in\mathcal F}\gamma_U$.

\emph{Step 2. Growth of an \textit{ng}-set.} Fix an item $v$, and
let $U_1,U_2,\ldots$ be the sets of $\mathcal F$, in the order of
processing, at which $N^+_v$ receives an item that it does not yet
contain. These sets contain $v$, so the laminar family $\mathcal F$
makes them nested, and the processing order gives $U_1\subsetneq
U_2\subsetneq\cdots$. At $U_1$, the \textit{ng}-set of $v$ receives an item $h\neq v$ of $U_1$,
so $|U_1|\ge 2$. Consider $U=U_{j+1}$ and its new item $h=h(U)$. The algorithm adds items only when it processes a set without a hub, so $U$ had no hub when the algorithm processed it. The set
$U_j$ is a member of $\mathcal F$ properly contained in $U$, so the
algorithm takes $h=h(U')$ for a largest such member $U'$, and
$|U'|\ge|U_j|$. The set $U'$ was processed before $U$, so $h$ is a hub
of $U'$ by Step~1. If $v$ belonged to $U'$, the arc $(h,v)\in\Phi$ would
not be a leak, $v$ would already remember $h$, and $N^+_v$ would receive
no new item at $U$. Hence $v\notin U'$. Since $v\in U_j$, the set $U_j$
is not contained in $U'$, and $U'$ is not properly contained in $U_j$
because $|U'|\ge|U_j|$. The laminar family $\mathcal F$ therefore makes
$U_j$ and $U'$ disjoint, and $|U_{j+1}|\ge|U_j|+|U'|\ge 2|U_j|$. It
follows that $|U_j|\ge 2^j$, and since $|U_j|\le n$, the \textit{ng}-set of
$v$ receives at most $\lfloor\log_2 n\rfloor$ new items.

\emph{Part (b), Step 1. Lower bounds.} As in the proof of Theorem~\ref{thm:toll}(a), the triangle inequality gives $c(s)\ge\rho_u$ for every sequence $s$ and
every item $u$ that $s$ visits. Averaging over the at most $Q$ visits of
$s$ gives $c(s)\ge\frac1Q\sum_{u\in V}a_u(s)\rho_u$. Weighting by
$\lambda_s$ and using the covering constraints shows that $z(\mathcal
S_R)\ge\frac1Q\sum_{u\in V}\rho_u$ for every relaxation $\mathcal S_R$,
in particular for $\mathcal S_{N^+}$. Part~(a) gives every Kruskal group a hub, so Theorem~\ref{thm:entry}(b)
yields $z_{N^+}\ge T$.

\emph{Step 2. An integer solution by tour partitioning.} We
use tour partitioning \citep{haimovich1985bounds}. Doubling an MST of
$V_0$ and skipping repeated vertices gives, by the triangle inequality,
a tour $(0,u_1,\ldots,u_n,0)$ of cost at most $2T$. For
$j\in\{1,\ldots,Q\}$, split the tour into sequences by ending a sequence after each of the items
$u_j,u_{j+Q},u_{j+2Q},\ldots$ and after $u_n$. Every resulting sequence
is elementary and has at most $Q$ items, so the sequences form an
integer solution of Eq.~\eqref{eq:master} over $\mathcal S_E$. Ending a
sequence after $u_t$ with $t<n$ replaces the edge from $u_t$ to
$u_{t+1}$ by two edges through $0$ and adds at most
$c(u_t,0)+c(0,u_{t+1})$ to the cost. Each $t<n$ ends a sequence for exactly one
$j$, so the added costs summed over $j$ are at most
$\sum_{t<n}(c(u_t,0)+c(0,u_{t+1}))\le\sum_{u\in V}\rho_u$, and some $j$
adds at most $\frac1Q\sum_{u\in V}\rho_u$. Hence $z^\star\le
2T+\frac1Q\sum_{u\in V}\rho_u$.

\emph{Step 3. Conclusion.} By Step~1, $2T\le 2z_{N^+}$ and
$\frac1Q\sum_{u\in V}\rho_u\le z_{N^+}$, so Step~2 gives $z^\star\le
3z_{N^+}$.
\Halmos\endproof

\subsection{Hub Selection Under Fixed \textit{ng}-Set Sizes}
\label{ec:budget}

We formalize the fixed-size hub-selection problem that
Algorithm~\ref{alg:budget} solves in Section~\ref{sec:crowded}. For a
family $\mathcal F$ of nonempty subsets of $V$ with weights $w_U\ge 0$
and \textit{ng}-set size limits $k=(k_v)_{v\in V}$ with integers $k_v\ge
1$, let $\Gamma(\mathcal F,k)$ denote the maximum, over all \textit{ng}-set collections $N$ satisfying
$|N_v|\le k_v$ for all $v\in V$, of the sum of $w_U$ over the sets
$U\in\mathcal F$ that have a hub under $N$. We call a laminar family $\mathcal F$
\emph{binary} if it contains $V$ and every singleton $\{v\}$, and every
set in $\mathcal F$ of size at least two is the union of two disjoint
sets in $\mathcal F$. For such a family, define the register function
$\chi(\{v\}):=1$ for all $v\in V$ and, for a set $U=U_1\cup U_2$ that is the union of two disjoint sets of the family,
$\chi(U):=\max\{\chi(U_1),\chi(U_2)\}$ if $\chi(U_1)\ne\chi(U_2)$ and
$\chi(U):=\chi(U_1)+1$ otherwise \citep{flajolet1979number}.

\begin{proposition}[Complexity of fixed-size hub selection]\label{prop:budget}
Suppose that every ordered pair of distinct items is an arc of $\Phi$.
\begin{enumerate}
\item[(a)] If $\mathcal F$ is laminar, then $\Gamma(\mathcal F,k)$ and a collection that attains it can be computed in $O(n^2)$ time by Algorithm~\ref{alg:budget}.
\item[(b)] For a binary laminar family $\mathcal F$, the smallest integer $\bar k$ such that some \textit{ng}-set collection with $|N_v|\le\bar k$ for all $v\in V$ gives every set of $\mathcal F$ a hub is $\chi(V)$ (in particular, $\chi(V)=\log_2 n+1$ when $n$ is a power of two and $\mathcal F$ halves $V$ recursively, matching Theorem~\ref{thm:anchors}(a), by which hub augmentation adds at most $\lfloor\log_2 n\rfloor$ items to each initial \textit{ng}-set $N_v=\{v\}$).
\item[(c)] For families that need not be laminar, it is $\mathcal{NP}$-complete to decide whether $\Gamma(\mathcal F,k)\ge\Gamma_0$ for a given threshold $\Gamma_0$, even if every set of $\mathcal F$ has two or four items, $w_U=1$ for all $U\in\mathcal F$, and $k_v=2$ for all $v\in V$.
\end{enumerate}
\end{proposition}

\proof{Proof.}
Since every ordered pair of distinct items is an arc of $\Phi$, an item
$h\in U$ is a hub of $U$ exactly when $h\in N_v$ for every $v\in
U\setminus\{h\}$. We use two consequences. First, whether a set $U$ has
a hub depends only on the sets $N_v\cap U$ with $v\in U$. Second, if $h$
is a hub of $U$ and $h\in U_1\subseteq U$, then $h$ is a hub of $U_1$.

\emph{Part (a), Step 1. A binary family.} An \textit{ng}-set has at most $n$
items, so we may assume $k_v\le n$ for every $v$. Add to $\mathcal F$ the
set $V$ and every singleton, with weight zero unless they already belong
to $\mathcal F$. For a set $U$ of the enlarged family with more than one
item, the maximal sets of the family that are properly contained in $U$
partition $U$, because every item of $U$ forms a set of the family and
two distinct maximal sets are disjoint by laminarity. If there are $\ell\ge 3$ of them,
$U_1,\ldots,U_\ell$, add the sets $U_1\cup\cdots\cup U_j$ for $2\le j\le
\ell-1$ with weight zero. Sets of weight zero do not change
$\Gamma(\mathcal F,k)$. The resulting family $\mathcal F'$ is laminar,
every set of $\mathcal F'$ with more than one item is the union of two
disjoint sets of $\mathcal F'$, which we call its children, and
$\mathcal F'$ has $2n-1$ sets. It can be built in $O(n^2)$ time by
processing the sets in order of nonincreasing size and recording, for
each item, the last processed set that contains it. Since $\mathcal F'$
is laminar and the children of $U$ partition $U$, every set of
$\mathcal F'$ properly contained in $U$ is contained in one of the
children.

\emph{Step 2. The recursion.} For $U\in\mathcal F'$ and an
integer $t\ge 0$, we call \textit{ng}-sets $\tilde N_v$, $v\in U$,
\emph{admissible} for $(U,t)$ if $v\in\tilde N_v\subseteq U$ and
$|\tilde N_v|\le k_v-t$ for every $v\in U$. We
call the sum of $w_{U'}$ over the sets $U'\in\mathcal F'$ with
$U'\subseteq U$ that have a hub with respect to $\tilde N$ the
\emph{weight} of $\tilde N$. Let $\Omega_U(t)$ be the largest weight
over all \textit{ng}-sets admissible for $(U,t)$, and let $\Psi_U(t)$ be
the same maximum over the admissible \textit{ng}-sets with respect to which
$U$ has a hub. Both maxima are $-\infty$ if $t\ge k_v$ for some $v\in
U$, since no \textit{ng}-sets are admissible then. Every \textit{ng}-set collection with
$|N_v|\le k_v$ is admissible for $(V,0)$, so $\Gamma(\mathcal
F,k)=\Omega_V(0)$. For an item $v$ and $t<k_v$,
$\Omega_{\{v\}}(t)=\Psi_{\{v\}}(t)=w_{\{v\}}$. If $U$ has the children
$U_1$ and $U_2$, then
\begin{align*}
\Psi_U(t)&=w_U+\max\bigl\{\Psi_{U_1}(t)+\Omega_{U_2}(t+1),\,
\Omega_{U_1}(t+1)+\Psi_{U_2}(t)\bigr\},\\
\Omega_U(t)&=\max\bigl\{\Psi_U(t),\,\Omega_{U_1}(t)+\Omega_{U_2}(t)\bigr\}.
\end{align*}

We first show that $\Psi_U(t)$ is at most the right side of the first
equation. Let $\tilde N$ be admissible for $(U,t)$ with respect to which $U$ has a hub $h$, say $h\in U_1$. By the second consequence, $h$ is a hub of
$U_1$. Since $h$ is a hub of $U$ that lies in $U_1$, every $v\in U_2$ has $h\in\tilde N_v\setminus U_2$. Hence the
\textit{ng}-sets $\tilde N_v\cap U_1$, $v\in U_1$, are admissible for
$(U_1,t)$ and give $U_1$ the hub $h$, and the \textit{ng}-sets $\tilde
N_v\cap U_2$, $v\in U_2$, are admissible for $(U_2,t+1)$. By the first
consequence, a set of $\mathcal F'$ contained in $U_1$ or in $U_2$ has a
hub with respect to these \textit{ng}-sets exactly when it has one with
respect to $\tilde N$. By Step~1, every set of $\mathcal F'$ properly
contained in $U$ is contained in $U_1$ or in $U_2$, so the weight of
$\tilde N$ is at most $w_U+\Psi_{U_1}(t)+\Omega_{U_2}(t+1)$. The case
$h\in U_2$ is symmetric. Conversely, take \textit{ng}-sets admissible for
$(U_1,t)$ that attain $\Psi_{U_1}(t)$, with a hub $h$ of $U_1$, and
\textit{ng}-sets admissible for $(U_2,t+1)$ that attain $\Omega_{U_2}(t+1)$,
and add $h$ to the \textit{ng}-sets of the members of $U_2$. The resulting
\textit{ng}-sets are admissible for $(U,t)$, $h$ is a hub of $U$, and the
sets contained in $U_1$ or in $U_2$ keep their hubs by the first
consequence, so the weight of these \textit{ng}-sets is $w_U+\Psi_{U_1}(t)+\Omega_{U_2}(t+1)$. The case $h\in U_2$ is again symmetric.

For the second equation, \textit{ng}-sets admissible for $(U,t)$ with
respect to which $U$ has a hub have weight at most $\Psi_U(t)$. If $U$
has no hub, restricting the \textit{ng}-sets to $U_1$ and to $U_2$ as above
shows that their weight is at most $\Omega_{U_1}(t)+\Omega_{U_2}(t)$.
Conversely, combining \textit{ng}-sets admissible for $(U_1,t)$ and for
$(U_2,t)$ that attain the two maxima gives \textit{ng}-sets admissible for $(U,t)$ whose weight is at least
$\Omega_{U_1}(t)+\Omega_{U_2}(t)$ because $w_U\ge 0$.

\emph{Step 3. Running time.} The values are needed for $0\le
t\le\max_v k_v\le n$ at the $2n-1$ sets of $\mathcal F'$, and each takes
constant time given the values at the children, so
Algorithm~\ref{alg:budget} runs in $O(n^2)$ time. Recording the
maximizing terms gives \textit{ng}-sets admissible for $(V,0)$ that attain
$\Omega_V(0)$, and these \textit{ng}-sets form an \textit{ng}-set collection with $|N_v|\le
k_v$.

\emph{Part (b).} For $U\in\mathcal F$, let $k(U)$ be the smallest integer
$\bar k$ for which there are \textit{ng}-sets $\tilde N_v$, $v\in U$, with
$v\in\tilde N_v\subseteq U$ and $|\tilde N_v|\le\bar k$ that give every
set of $\mathcal F$ contained in $U$ a hub. By definition, the smallest
$\bar k$ in part~(b) is $k(V)$. We show $k(U)=\chi(U)$ by
induction on $|U|$. For an item $v$, $k(\{v\})=1=\chi(\{v\})$. Let
$U=U_1\cup U_2$ with disjoint $U_1,U_2\in\mathcal F$. Since $\mathcal F$
is laminar, every set of $\mathcal F$ properly contained in $U$ is
contained in $U_1$ or in $U_2$. Let \textit{ng}-sets give every set of
$\mathcal F$ contained in $U$ a hub, and let $h$ be a hub of $U$. If
$h\in U_1$, the \textit{ng}-sets $\tilde N_v\cap U_1$ give every set
contained in $U_1$ a hub by the first consequence, so some $v\in U_1$
has $|\tilde N_v|\ge k(U_1)$. The \textit{ng}-sets $\tilde N_v\cap U_2$
give every set contained in $U_2$ a hub, and $h\in\tilde N_v\setminus
U_2$ for every $v\in U_2$, so some $v\in U_2$ has $|\tilde N_v|\ge
k(U_2)+1$. Some \textit{ng}-set therefore has at least
$\max\{k(U_1),k(U_2)+1\}$ items, and if $h\in U_2$, some \textit{ng}-set
has at least $\max\{k(U_2),k(U_1)+1\}$ items. Conversely, take
\textit{ng}-sets on $U_1$ and on $U_2$ with at most $k(U_1)$ and $k(U_2)$
items that give every set contained in $U_1$ or in $U_2$ a hub, and add
a hub of $U_1$ to the \textit{ng}-sets of the members of $U_2$. Then $U$
has a hub, the other sets keep theirs, and no \textit{ng}-set has more than
$\max\{k(U_1),k(U_2)+1\}$ items. With the symmetric construction,
\[
k(U)=\min\bigl\{\max\{k(U_1),k(U_2)+1\},\,\max\{k(U_2),k(U_1)+1\}\bigr\}.
\]
If $k(U_1)=k(U_2)$, the right side is $k(U_1)+1$. If $k(U_1)>k(U_2)$,
the first term is $k(U_1)$ and the second is $k(U_1)+1$, so the right
side is $k(U_1)$, and the case $k(U_2)>k(U_1)$ is symmetric. By the
induction hypothesis $k(U_1)=\chi(U_1)$ and $k(U_2)=\chi(U_2)$, so
$k(U)=\chi(U)$.

For the example, let $n$ be a power of two and let $\mathcal F$ halve
$V$ recursively. By induction on $i$, every set of $\mathcal F$ with
$2^i$ items has $\chi=i+1$, since for $i\ge 1$ its two children have
$2^{i-1}$ items each and hence equal values $\chi=i$. In particular,
$\chi(V)=\log_2 n+1$.

\emph{Part (c).} Given \textit{ng}-sets, one can check in polynomial time
which sets have a hub, so the problem belongs to $\mathcal{NP}$. We reduce
three-dimensional matching, which is $\mathcal{NP}$-complete
\citep{karp1972reducibility}, to it. An instance of three-dimensional matching consists of three
disjoint sets with $q$ elements each, whose union we denote by $W$, and
of subsets $W_1,\ldots,W_m$ of $W$ with one element from each of the
three sets, and it asks whether $q$ of these subsets are pairwise
disjoint. Let $a$ be the largest number of pairwise disjoint sets among
$W_1,\ldots,W_m$. In the constructed hub-selection instance, the items are the elements of $W$ and $3m$ new items
$h_j,x_j,y_j$ for $1\le j\le m$. The family $\mathcal F$ consists of the
sets $\{h_j,x_j\}$, $\{x_j,y_j\}$, $\{y_j,h_j\}$, and
$W'_j=W_j\cup\{h_j\}$ for $1\le j\le m$, with unit weights, and $k_v=2$
for every item $v$. We show $\Gamma(\mathcal F,k)=3m+a$, so the matching instance
has the answer yes exactly when $\Gamma(\mathcal F,k)\ge\Gamma_0$ for
$\Gamma_0=3m+q$.

With $k_v=2$, the \textit{ng}-set of $v$ holds at most one item other than
$v$, which we denote by $\pi(v)$. An item $h$ is a hub of a set $U$
exactly when $\pi(v)=h$ for every $v\in U\setminus\{h\}$, and in
particular a set $\{u,u'\}$ has a hub exactly when $\pi(u)=u'$ or
$\pi(u')=u$. Let the sets $W_j$ with $j$ in a set $A$ of $a$ indices be
pairwise disjoint. Setting $\pi(h_j)=x_j$, $\pi(x_j)=y_j$, and
$\pi(y_j)=h_j$ for every $j$, and $\pi(u)=h_j$ for $u\in W_j$ and $j\in
A$, is consistent because these sets $W_j$ are disjoint. This assignment gives hubs
to the $3m$ sets with two items and to the sets $W'_j$ with $j\in A$, so
$\Gamma(\mathcal F,k)\ge 3m+a$.

Conversely, fix an \textit{ng}-set collection with $|N_v|\le 2$ for all $v$, and let $1\le
j\le m$. Each of the sets $\{h_j,x_j\}$, $\{x_j,y_j\}$, $\{y_j,h_j\}$
that has a hub contains an item whose value of $\pi$ is the other member
of the set, and each of the items $h_j,x_j,y_j$ serves at most one of
the three sets in this way. All three sets therefore have a hub only if
$\pi(h_j)\in\{x_j,y_j\}$. If $W'_j$ has a hub $u\in W_j$, then
$\pi(h_j)=u$, and at most three of the four sets $\{h_j,x_j\}$,
$\{x_j,y_j\}$, $\{y_j,h_j\}$, $W'_j$ have a hub. Let $I$ be the set of
indices $j$ for which $h_j$ is a hub of $W'_j$. At most three of the
four sets of index $j$ have a hub if $j\notin I$, and at most four if
$j\in I$. For $j\in I$, every $u\in W_j$ has $\pi(u)=h_j$, so the sets
$W_j$ with $j\in I$ are pairwise disjoint and $|I|\le a$. Hence at most
$3m+a$ sets of $\mathcal F$ have a hub. The construction takes
polynomial time, which completes the reduction.
\Halmos\endproof

\subsection{Proof of Theorem~\ref{thm:counting}}
\label{ec:proofCounting}

\proof{Proof.}
\emph{Part (a), Step 1. Cost per visit.} Let $s$ be a feasible sequence with
$\ell(s)$ visits in which every stay at a site has at most $m$ visits.
If $s$ visits one site, it consists of one stay, so $\ell(s)\le m$ and
$c(s)=1\ge\ell(s)/m$. If $s$ visits both sites, then
$c(s)\ge 3/2=Q/m\ge\ell(s)/m$. In both cases $c(s)\ge\ell(s)/m$.
Summing the $2m$ covering constraints shows that every feasible solution
$\lambda$ of Eq.~\eqref{eq:master} satisfies
$\sum_s\ell(s)\lambda_s=2m$, so a solution that uses only such
sequences costs at least $2$. Elementary sequences visit distinct
customers in each stay and are therefore such sequences, so $z_E\ge 2$, and serving each site by one
sequence of cost $1$ shows $z_E=2$.

\emph{Step 2. A cheap fractional solution.} Fix a site with
customer set $U$, and form a graph on $U$ in which two customers are
adjacent if at least one of them forgets the other. Take a maximum
matching, let $a$ be its size, and write each matched pair as $(u,v)$
with $v$ forgetting $u$. Concatenate the triples $(u,v,u)$ of the
matched pairs and the unmatched customers into a sequence $s$. The
cycles in $s$ are the triples $(u,v,u)$, in which $v$ forgets $u$, so
$s$ is an \textit{ng}-sequence by Lemma~\ref{lem:three}(b). It has
$m+a\le 3m/2$ visits and costs $1$. Give $s$ the weight
$\alpha=m/(2(m+a))\le 1/2$. The coverage that remains to be provided to
a customer of $U$ lies in $[0,1]$, and these amounts sum to
$m-\alpha(m+a)=m/2$. The vertices of the polytope of vectors in
$[0,1]^U$ with coordinate sum $m/2$ are integral, because a vertex has
at most one fractional coordinate and the sum, an integer because each site has an even number of customers, then makes this
coordinate integral. The remaining coverage is therefore a convex
combination of indicator vectors of subsets of $U$ with $m/2$ elements.
For each subset in the combination, use the elementary sequence that
visits the subset and then all customers of the other site. It has
$3m/2$ visits and costs $3/2$. The resulting solution of
Eq.~\eqref{eq:master} over $\mathcal S_N$ costs
$\alpha+3/2=z_E\,(1-a/(4(m+a)))$.

\emph{Step 3. Customers that remember one another.} If
$z_N\ge(1-\varepsilon)z_E$, Step~2 gives $a/(4(m+a))\le\varepsilon$,
that is, $a\le 4\varepsilon m/(1-4\varepsilon)$. The $m-2a$ unmatched
customers are pairwise nonadjacent because the matching is maximum, so
they pairwise remember one another, and $m-2a\ge
m(1-12\varepsilon)/(1-4\varepsilon)$.

\emph{Step 4. Memory states.} Let $U'$ be a set of $m'$
customers of $U$ that pairwise remember one another, and let $v\in U'$.
For a subset $A\subseteq U'\setminus\{v\}$, consider a sequence that
visits the members of $A$ and then $v$. It has at most $m$ visits and is
feasible. Each newly visited member remembers all earlier ones, so by
the update rule the memory set after the visits to $A$ is $A$, and the
memory set at $v$ is $A\cup\{v\}$. The $2^{m'-1}$ subsets $A$ thus give
$2^{m'-1}$ reachable memory states at $v$.

\emph{Part (b).} The visit counters are applied to the two sites, so
$U_{\mathrm{cnt}}=V$, the set $M$ stays empty, and Rule~(i) restricts an
extension only through feasibility and the counter. By Rule~(ii), the
counter is $1$ at the first visit of a stay and increases by one with
every further visit in the stay, and by Rule~(i) a further visit
requires $b<m$. Every stay at a site thus has at most $m$ visits, and
the admitted sequences are exactly the feasible sequences with this
property. They include $\mathcal S_E$, so
the bound is at most $z_E$, and Step~1 of part~(a) shows that it is at
least $2=z_E$.
At a customer, the counter takes one of the $m$ values $1,\ldots,m$.
\Halmos\endproof

\section{Proofs for Section~\ref{sec:strong}}
\label{ec:strong}

We prove Proposition~\ref{prop:certificate} before Theorem~\ref{thm:grouped} because the proof of the theorem uses the proposition and Step~6 of its proof.

\subsection{Proof of Proposition~\ref{prop:certificate}}
\label{ec:proofCertificate}

\proof{Proof.}
\emph{Step 1. Charges.} If $\rho_{\min}-\sigma_{\mathrm{in}}\ge
P(\sigma_{\mathrm{out}}-\sigma_{\mathrm{in}})$, then
$\bar\sigma=\sigma_{\mathrm{out}}$ and
$\omega=\rho_{\min}-\sigma_{\mathrm{in}}-P(\sigma_{\mathrm{out}}-\sigma_{\mathrm{in}})$.
Otherwise,
$\bar\sigma=\sigma_{\mathrm{in}}+(\rho_{\min}-\sigma_{\mathrm{in}})/P$
and $\omega=0$. In both cases
$P\bar\sigma+\omega=\rho_{\min}+(P-1)\sigma_{\mathrm{in}}$. Moreover,
$\bar\sigma\ge\sigma_{\mathrm{in}}\ge 0$ because
$\sigma_{\mathrm{in}}\le\sigma_{\mathrm{out}}$ and
$\sigma_{\mathrm{in}}\le\rho_{\min}$.

\emph{Step 2. Arcs between stays.} Let $s=(v_1,\ldots,v_\ell)$ be a
feasible sequence. Since the cells partition $V$, the sequence $s$ is
the concatenation of its stays $s_1,\ldots,s_\eta$ in cells,
where $\eta=\sum_{C\in\mathcal C}\nu_C(s)\ge 1$. Let $s_j$ lie in
the cell $C_{g_j,p_j}$, and let $P(s)\le P$ be the number of bands that
$s$ visits. Because the bands are ordered, $p_1\le\cdots\le p_\eta$, so
$p_{j+1}>p_j$ for exactly $P(s)-1$ indices $j<\eta$. For each other
index $j<\eta$, the stays $s_j$ and $s_{j+1}$ lie in different
cells of the same band, hence in different groups, and the arc from the
last item of $s_j$ to the first item of $s_{j+1}$ costs at least
$\sigma_{\mathrm{out}}\ge\bar\sigma$. When $p_{j+1}>p_j$, the corresponding arc joins
two distinct items, so it costs at least $\sigma_{\mathrm{in}}$ whether or not it changes groups. Together
with $c(0,v_1)+c(v_\ell,0)\ge\rho_{\min}$ and Step~1, the arcs of $s$
that do not lie inside a stay cost at least
\[
  \rho_{\min}+(\eta-P(s))\bar\sigma+(P(s)-1)\sigma_{\mathrm{in}}
  =\omega+\eta\bar\sigma+(P-P(s))(\bar\sigma-\sigma_{\mathrm{in}})
  \ge\omega+\eta\bar\sigma.
\]

\emph{Step 3. Arcs inside stays.} Fix a cell $C$, and let
$c_{\mathrm{in}}(s,C)$ be the total cost of the arcs of $s$ inside its
stays in $C$. By definition, $\mathcal K(C)$ and its lifetimes are the
output of Algorithm~\ref{alg:kruskal} for the auxiliary model with item
set $C$, start state $0'$, and symmetric costs
$c'(u,v)=\min\{c(u,v),c(v,u)\}$ for distinct $u,v\in C$ and
$c'(0',u)=\bar\sigma$ for $u\in C$. These costs are symmetric, and
they are nonnegative because $c\ge 0$ and $\bar\sigma\ge 0$ by Step~1,
so Lemma~\ref{lem:ec:kruskal} applies to the auxiliary model. A stay
$s_j=(w_1,\ldots,w_{\ell_j})$ of $s$ in $C$ is a sequence of the
auxiliary model, and the definition of the auxiliary costs together with part~(c) of the lemma gives
$\bar\sigma+\sum_{i=2}^{\ell_j}c(w_{i-1},w_i)\ge
c'(0',w_1)+\sum_{i=2}^{\ell_j}c'(w_{i-1},w_i)\ge\sum_{U\in\mathcal
K(C)}\gamma_U\nu_U(s_j)$. For $U\subseteq C$, the stays of $s$ in $U$
are exactly the stays in $U$ of the stays of $s$ in $C$, so the numbers
$\nu_U(s_j)$ over the stays of $s$ in $C$ sum to $\nu_U(s)$. Summing over the $\nu_C(s)$ stays
of $s$ in $C$ therefore gives
$\bar\sigma\,\nu_C(s)+c_{\mathrm{in}}(s,C)\ge\sum_{U\in\mathcal
K(C)}\gamma_U\nu_U(s)$.

\emph{Step 4. A cost bound for every feasible sequence.} The cost of $s$
is the cost of the arcs that do not lie inside a stay plus $\sum_{C\in\mathcal
C}c_{\mathrm{in}}(s,C)$. Steps~2 and~3 and
$\eta=\sum_{C}\nu_C(s)$ give
\begin{equation}
  c(s)\ge\omega+\sum_{C\in\mathcal C}\sum_{U\in\mathcal K(C)}
  \gamma_U\,\nu_U(s).
  \label{eq:ec:wordcost}
\end{equation}

\emph{Step 5. The certificate.} Let $\lambda$ be a feasible solution of
Eq.~\eqref{eq:master} over $\mathcal S_N$. Weighting
Eq.~\eqref{eq:ec:wordcost} by $\lambda_s$ and using $\omega\ge 0$ and
$\sum_s\lambda_s\ge\zeta_{\min}$ gives $\sum_s c(s)\lambda_s\ge
\omega\,\zeta_{\min}+\sum_{C}\sum_{U\in\mathcal
K(C)}\gamma_U\,e_\lambda(U)$. Let $U\in\mathcal K(C)$ with $C\in\mathcal
C_p$. A sequence $s\in\mathcal S_N$ that visits $U$ makes at most $K_p$
visits in $B_p\supseteq U$ and has at least one stay in $U$, so $\sum_{u\in U}a_u(s)\le K_p\,\nu_U(s)$, and both sides of this inequality vanish for the other
sequences. Summing the covering constraints for the members of $U$ then gives
$e_\lambda(U)\ge|U|/K_p$. If $\mathbf 1_N(U)=1$,
Theorem~\ref{thm:hubs}(a) gives $e_\lambda(U)\ge 1$. Hence
$e_\lambda(U)\ge\max\{\mathbf 1_N(U),|U|/K_p\}$, and an optimal
$\lambda$ gives $z_N\ge L(N)$. Since $z_N\le z_E\le\bar z_E$, we obtain
$z_E-z_N\le\bar z_E-L(N)$, and if $L(N)>0$, also $z_E/z_N\le\bar
z_E/L(N)$.

\emph{Step 6. The homogeneous grouped model.}
The transition costs are $\sigma_{\mathrm{in}}\ge 0$ and
$\sigma_{\mathrm{out}}$, and $c(0,u)+c(v,0)=\rho$ for all $u,v$ gives
$\rho_{\min}=\rho\ge\sigma_{\mathrm{in}}$, where the inequality follows from the cost condition of the model. Every feasible sequence makes
at most $qm$ visits in each band, so $K_p=qm$ is valid. Summing the
covering constraints over the $Gm$ items of a band gives
$Gm\le qm\sum_s\lambda_s$, so $\zeta_{\min}=G/q$ is valid. The condition
$\rho\ge\sigma_{\mathrm{in}}+P(\sigma_{\mathrm{out}}-\sigma_{\mathrm{in}})$
gives $\bar\sigma=\sigma_{\mathrm{out}}$ and
$\omega=\rho-\sigma_{\mathrm{in}}-P(\sigma_{\mathrm{out}}-\sigma_{\mathrm{in}})$
by the first case of Step~1.

In a cell $C$, every pair of distinct items costs $\sigma_{\mathrm{in}}$
in the auxiliary model, and every item costs $\sigma_{\mathrm{out}}$ from
$0'$. If $m\ge 2$ and $\sigma_{\mathrm{in}}<\sigma_{\mathrm{out}}$,
Algorithm~\ref{alg:kruskal} scans the edges inside $C$ first. Every
singleton then has lifetime $\sigma_{\mathrm{in}}$ and belongs to
$\mathcal K(C)$ if $\sigma_{\mathrm{in}}>0$, the intermediate sets have
lifetime zero, and $C$ has lifetime
$\sigma_{\mathrm{out}}-\sigma_{\mathrm{in}}$. Otherwise, every singleton
has lifetime $\sigma_{\mathrm{out}}$, and every larger set formed by
the algorithm has lifetime zero. In both cases the lifetimes in
$\mathcal K(C)$ sum to $(m-1)\sigma_{\mathrm{in}}+\sigma_{\mathrm{out}}$.
A singleton is its own hub, $C$ has a hub by assumption, and
$|U|\le m\le qm=K_p$, so every
term $\max\{\mathbf 1_N(U),|U|/K_p\}$ equals $1$. Since there are $PG$
cells,
\[
  L(N)=\omega\,\frac Gq+PG\bigl((m-1)\sigma_{\mathrm{in}}
  +\sigma_{\mathrm{out}}\bigr).
\]

It remains to show $z_E\le L(N)$. Number the groups $0,\ldots,G-1$. For
$j\in\{0,\ldots,G-1\}$, let $s^{(j)}$ visit, in the bands
$p=1,\ldots,P$ in order, all $m$ items of the cells
$C_{(j+(p-1)(q-1)+d)\bmod G,\,p}$ for $d=0,\ldots,q-1$ in this order.
Because $q\le G$, these $q$ cells are distinct, so $s^{(j)}$ is
elementary with $qm$ visits in each band, and it is feasible. Within
band $p$, the last cell has group index $(j+p(q-1))\bmod G$, which is
also the group index of the first cell in band $p+1$. Hence $s^{(j)}$
pays $\sigma_{\mathrm{in}}$ on each of its $P-1$ band crossings,
$\sigma_{\mathrm{out}}$ on each of the $q-1$ changes of group inside a
band, and $(m-1)\sigma_{\mathrm{in}}$ inside each of its $Pq$ cells. Its
cost is
\[
  \rho+Pq(m-1)\sigma_{\mathrm{in}}+P(q-1)\sigma_{\mathrm{out}}
  +(P-1)\sigma_{\mathrm{in}}
  =\omega+Pq\bigl((m-1)\sigma_{\mathrm{in}}+\sigma_{\mathrm{out}}\bigr).
\]
A cell $C_{g,p}$ is visited by $s^{(j)}$ exactly when $j\equiv
g-(p-1)(q-1)-d\pmod G$ for some $d\in\{0,\ldots,q-1\}$, which holds for
exactly $q$ indices $j$. Giving each $s^{(j)}$ the weight $1/q$
therefore covers every item once at cost $L(N)$. Hence $z_E\le L(N)\le
z_N\le z_E$.
\Halmos\endproof

\subsection{Proof of Theorem~\ref{thm:grouped}}
\label{ec:proofGrouped}

\proof{Proof.}
\emph{Part (a), Step 1. The elementary bound and the case with hubs.}
The \textit{ng}-set collection with $N_v=V$ for all $v$ admits exactly the elementary
sequences and has a hub in every cell, so the last claim of
Proposition~\ref{prop:certificate} and Step~6 of its proof give
$z_E=\omega G/q+PG((m-1)\sigma_{\mathrm{in}}+\sigma_{\mathrm{out}})$
with
$\omega=\rho-\sigma_{\mathrm{in}}-P(\sigma_{\mathrm{out}}-\sigma_{\mathrm{in}})$.
If every cell has a hub under $N$, the same proposition gives
$z_N=z_E$.

\emph{Step 2. No cell has a hub.} A $2$-cycle $(u,v,u)$ with $u$ and $v$
in different bands violates the band order, and one with $u$ and $v$ in
the same band makes three visits in that band. Hence $(u,v)\in\Phi$ if
and only if $u$ and $v$ are distinct items of the same band and $qm\ge
3$. Suppose that no cell has a hub. Since a cell with a single item has that item as a hub,
$m\ge 2$. If $qm\le 2$, then $\Phi$ is empty, so $\Lambda_N$ is empty
and every item is a hub of its cell. Hence $qm\ge 3$. We
evaluate $L(N)$ with $K_p=qm$ and $\zeta_{\min}=G/q$, which are valid by
Step~6 of the proof of Proposition~\ref{prop:certificate}. By the same
step, if $\sigma_{\mathrm{in}}<\sigma_{\mathrm{out}}$, the singletons
in a cell $C$ have lifetime $\sigma_{\mathrm{in}}$, the set $C$ has
lifetime $\sigma_{\mathrm{out}}-\sigma_{\mathrm{in}}$, and all other
sets formed by Algorithm~\ref{alg:kruskal} have lifetime zero. If
$\sigma_{\mathrm{in}}=\sigma_{\mathrm{out}}$, the singletons have
lifetime $\sigma_{\mathrm{out}}$ and all larger sets have lifetime zero.
A singleton is its own hub, so its term in Eq.~\eqref{eq:grouped} is
its lifetime, and the term of $C$ is
$(\sigma_{\mathrm{out}}-\sigma_{\mathrm{in}})\max\{0,m/(qm)\}
=(\sigma_{\mathrm{out}}-\sigma_{\mathrm{in}})/q$ because $C$ has no hub.
The members of $\mathcal K(C)$ are the sets with positive lifetime, so in
both cases a cell contributes
$m\sigma_{\mathrm{in}}+(\sigma_{\mathrm{out}}-\sigma_{\mathrm{in}})/q$,
and
\[
  z_N\ge L(N)=\omega\,\frac Gq+PG\Bigl(m\sigma_{\mathrm{in}}
  +\frac{\sigma_{\mathrm{out}}-\sigma_{\mathrm{in}}}{q}\Bigr)
  =\frac Gq\bigl(\rho+(Pqm-1)\sigma_{\mathrm{in}}\bigr).
\]
For each group $U_g$, let $s^{(g)}$ visit, in the bands $p=1,\ldots,P$
in order, the items of $C_{g,p}$ in a fixed order repeated $q$ times.
It makes $qm$ visits in each band, and consecutive visits are distinct
because $m\ge 2$, so it is feasible. No item occurs in two bands, so
every cycle in $s^{(g)}$ lies within one band and passes through all
other members of the cell $C_{g,p}$ of its item. The cell $C_{g,p}$ has
no hub, so one of these members forgets the returning item, and
$s^{(g)}\in\mathcal S_N$ by Lemma~\ref{lem:three}(b). All $Pqm-1$
transitions of $s^{(g)}$ join distinct items of $U_g$, so $s^{(g)}$
costs $\rho+(Pqm-1)\sigma_{\mathrm{in}}$. Giving each $s^{(g)}$ the
weight $1/q$ covers every item once at cost
$(G/q)(\rho+(Pqm-1)\sigma_{\mathrm{in}})$, which equals $L(N)$. Hence
$z_N=L(N)$, and subtracting it from $z_E$ in Step~1 gives
$z_E-z_N=PG(1-1/q)(\sigma_{\mathrm{out}}-\sigma_{\mathrm{in}})$.

\emph{Step 3. Feasible $2$-cycles between groups.} Let $qm\ge 3$. By
Step~2, the arcs of $\Phi$ between groups are the ordered pairs of items
of different groups in the same band, $G(G-1)m^2$ per band and
$PG(G-1)m^2$ in all. Under the \textit{ng}-set collection in which $N_v$ is the cell of $v$,
no leak lies inside a cell, so every member of a cell is a hub of it.
Hence $z_N=z_E$ by Step~1. Every one of these arcs is a leak because the \textit{ng}-set of an item contains no item of another group.

\emph{Part (b), Step 1. Exactness without leaks inside groups.} Here
$P=1$, so the cells are the groups. Write
$\Delta=\sigma_{\mathrm{out}}-\sigma_{\mathrm{in}}\ge 0$, and write
$\ell(s)$ for the number of visits of a sequence $s$. Suppose that no
leak lies inside a group. Every member of a group is then a hub of the
group, and by Theorem~\ref{thm:hubs}(a) every stay of a sequence of
$\mathcal S_N$ in a group visits distinct items and thus has at most $m$
visits. A sequence $s\in\mathcal S_N$ with $\ell$ visits therefore makes
$\eta\ge\lceil\ell/m\rceil$ stays in groups. It pays $\sigma_{\mathrm{in}}$ on the $\ell-\eta$ within-stay transitions and
$\sigma_{\mathrm{out}}$ on the $\eta-1$ inter-stay transitions between
different groups, so
\[
  c(s)=\rho+(\ell-1)\sigma_{\mathrm{in}}+(\eta-1)\Delta
  \ge c_E(\ell):=\rho+(\ell-1)\sigma_{\mathrm{in}}
  +(\lceil\ell/m\rceil-1)\Delta.
\]
The same bound holds for every elementary sequence, whose stays also
visit distinct items. Since $\lceil\ell/m\rceil\le\lceil Q/m\rceil\le
G$, an elementary sequence with $\ell$ visits that enters
$\lceil\ell/m\rceil$ groups in turn, with one stay per group, attains
$c_E(\ell)$, so $c_E(\ell)$ is the least cost of an elementary sequence
with $\ell$ visits. Let $\Pi$ be the set of permutations of $V$ that
map every group onto a group, and let $\pi(s)$ apply $\pi\in\Pi$ to
every visit of $s$. Feasibility depends only on the number of visits,
and costs depend only on whether consecutive items share a group, so
$\pi(s)$ is feasible and elementary when $s$ is, and $c(\pi(s))=c(s)$.
Since all groups have the same size, $\Pi$ maps any item to any other. For an elementary $s^\star$ that attains $c_E(\ell)$, the uniform average of $\pi(s^\star)$
over $\pi\in\Pi$ therefore covers every item with multiplicity $\ell/(Gm)$ at cost
$c_E(\ell)$. Let $\lambda$ be an optimal solution of
Eq.~\eqref{eq:master} over $\mathcal S_N$, and replace every sequence
$s$ in its support by this average for $\ell=\ell(s)$, with weight
$\lambda_s$. Summing the covering constraints gives
$\sum_s\ell(s)\lambda_s=Gm$, so the result covers every item once, uses
elementary sequences, and, by the cost bound above, costs at most $\sum_s c(s)\lambda_s=z_N$.
Hence $z_E\le z_N$, and $z_N=z_E$. Since $Q\ge 3$, every ordered pair
of distinct items belongs to $\Phi$, and $G(G-1)m^2$ of these pairs
join items of different groups. Under the \textit{ng}-set collection in which $N_v$ is the
group of $v$, no leak lies inside a group, so $z_N=z_E$, and all of
these pairs are leaks.

\emph{Step 2. The elementary bound for $Q=qm+m_0$.} Let $Q=qm+m_0$ with
$1\le q<G$ and $1\le m_0<m$, let $\Delta>0$, write
$R=\rho-\sigma_{\mathrm{in}}$, assume $R>(qm/m_0-q+1)\Delta$, and let
$|N_v|<m$ for all $v\in V$. Since $Q<(q+1)m\le Gm$, Step~1
gives $c_E(\ell)=\ell\sigma_{\mathrm{in}}+R
+(\lceil\ell/m\rceil-1)\Delta$ for $\ell\le Q$. Because $m>m_0$ and $q\ge
1$, we have $qm/m_0-q+1=q(m-m_0)/m_0+1>1$, so $R>\Delta$. For a fixed
$j=\lceil\ell/m\rceil$, the ratio
$c_E(\ell)/\ell=\sigma_{\mathrm{in}}+(R+(j-1)\Delta)/\ell$ is smallest at
the largest such length, which is $jm$ for $j\le q$ and $Q$ for $j=q+1$. The
ratio $c_E(jm)/(jm)=\sigma_{\mathrm{in}}+\Delta/m+(R-\Delta)/(jm)$
decreases in $j$ because $R>\Delta$. Finally,
$c_E(Q)=Q\sigma_{\mathrm{in}}+R+q\Delta$ and
$c_E(qm)=qm\sigma_{\mathrm{in}}+R+(q-1)\Delta$, so
$c_E(Q)/Q<c_E(qm)/(qm)$ holds if and only if
$qm(R+q\Delta)<(qm+m_0)(R+(q-1)\Delta)$, that is,
$(qm-m_0 q+m_0)\Delta<m_0 R$, which is the hypothesis. Every elementary sequence
thus costs at least $c_E(Q)/Q$ per visit, and every elementary solution
costs at least $(c_E(Q)/Q)\,Gm$. Since $q+1\le G$, there is an
elementary sequence $s^\star$ of length $Q$ that visits $q$ groups
completely and $m_0$ items of another group, which we call its partial
group, with one stay per group and cost $c_E(Q)$. By Step~1, the uniform
average of the sequences $\pi(s^\star)$, $\pi\in\Pi$, with total weight
$Gm/Q$ covers every item once, so it attains the bound. Hence
$z_E=(Gm/Q)\,c_E(Q)$, and this average is an optimal solution of
Eq.~\eqref{eq:master} over $\mathcal S_E$ whose support is
$\Pi(s^\star)=\{\pi(s^\star):\pi\in\Pi\}$.

\emph{Step 3. Every optimal dual vector is constant.} Let $y$ be an
optimal dual vector of Eq.~\eqref{eq:master} over $\mathcal S_E$. By
complementary slackness with the optimal solution of Step~2, the total
dual price $\sum_{u\in V}a_u(s)y_u$ collected on $s$ equals $c_E(Q)$
for every $s\in\Pi(s^\star)$. Fix a group $U_g$. Since $\Pi$ maps any group onto
any other, some $s\in\Pi(s^\star)$ has $U_g$ as its partial group. Since
$1\le m_0<m$, the sequence $s$ visits some items of $U_g$ and misses
others. For a visited item $u$ and a missed item $u'$ of $U_g$, the
transposition of $u$ and $u'$ belongs to $\Pi$ and maps $s$ to a
sequence of $\Pi(s^\star)$ that visits $u'$ in place of $u$. Both sequences collect the same price, so
$y_u=y_{u'}$. Hence $y$ is constant on $U_g$, with value $y_g$, say.
Now let $g\ne g'$. Since $q\ge 1$ and $\Pi$ maps any two distinct
groups onto any two distinct groups, some $s_1\in\Pi(s^\star)$ visits
$U_g$ completely and has $U_{g'}$ as its partial group. A permutation in $\Pi$ that
exchanges $U_g$ and $U_{g'}$ and maps every other group onto itself
sends $s_1$ to a sequence $s_2\in\Pi(s^\star)$ that visits $U_{g'}$
completely, makes $m_0$ visits in $U_g$, and makes as many visits as $s_1$
in every other group. Since $y$ is constant on groups, the prices
collected on $s_1$ and $s_2$ differ by $(m-m_0)(y_g-y_{g'})$, which is
zero because both sequences collect the same price, and $y_g=y_{g'}$. Thus $y$ is constant on $V$, and since
it collects $c_E(Q)$ on the $Q$ visits of $s^\star$, $y_u=c_E(Q)/Q$ for
every $u\in V$.

\emph{Step 4. A relaxed sequence inside $U_1$.} By Step~1, every ordered pair of
distinct members of $U_1$ belongs to $\Phi$, and $|N_v|\le m-1$ for
$v\in U_1$. Proposition~\ref{prop:small} with $k=m-1$ gives a set
$H\subseteq U_1$ with at least two items and without a hub. Let
$s^\circ$ be the sequence of length $Q$ that visits the items of
$U_1\setminus H$ once each and then follows a fixed cyclic ordering of
$H$ for its remaining visits. Consecutive visits of $s^\circ$ are
distinct because $|H|\ge 2$, and $s^\circ$ has $Q$ visits, so it is
feasible. Items of $U_1\setminus H$ are not revisited, and a cycle at a
member of $H$ passes through all other members of $H$, one of which
forgets it because $H$ has no hub, so $s^\circ\in\mathcal S_N$ by
Lemma~\ref{lem:three}(b). All $Q-1$ transitions of $s^\circ$ lie inside
$U_1$, so $c(s^\circ)=\rho+(Q-1)\sigma_{\mathrm{in}}=c_E(Q)-q\Delta$.

\emph{Step 5. Conclusion.} By Step~3, every optimal dual vector of
Eq.~\eqref{eq:master} over $\mathcal S_E$ collects $c_E(Q)$ on the $Q$
visits of $s^\circ$, which exceeds $c(s^\circ)=c_E(Q)-q\Delta$ because
$q\ge 1$ and $\Delta>0$. The last claim of Lemma~\ref{lem:detour}
therefore gives $z_N\ne z_E$, and since $z_N\le z_E$, we obtain
$z_N<z_E$.
\Halmos\endproof

\subsection{Proof of Proposition~\ref{prop:twospeed}}
\label{ec:proofTwospeed}

\proof{Proof.}
For a sequence $(v_1,\ldots,v_\ell)$, the start time of $v_j$ is
$\sum_{i=1}^{j-1}(d_{v_i}+\tau(v_i,v_{i+1}))$. For
$y\in\mathbb R^V$, we call $\sum_{u\in V}a_u(s)y_u$ the price that $y$
collects on $s$, and we say that $y$ is dual feasible over a relaxation
$\mathcal S_R$ if it collects at most $c(s)$ on every $s\in\mathcal
S_R$, in which case weak LP duality gives $z(\mathcal
S_R)\ge\sum_u y_u$. Since no leak joins two items of a group, both are hubs, so by
Theorem~\ref{thm:hubs}(a) every stay of $s\in\mathcal S_N$ in a group
visits distinct items and has at most two visits. Throughout,
$\{a,b\}=\{1,2\}$.

\emph{Step 1. Sequences with three or more visits.} Let
$s=(v_1,\ldots,v_\ell)\in\mathcal S_N$ with $\ell\ge 3$. Because each stay in a group has at most two visits, its first three
visits form at least two stays, so one of its first two
transitions joins different groups. If $v_1$ or $v_2$ were slow, the
start time of $v_3$ would be at least $d_f+d_s+\tau_{\mathrm{in}}
+\tau_{\mathrm{out}}>W$. Hence $(v_1,v_2)=(f_a,f_b)$ for some $a$. If
$\ell\ge 4$ and $v_3$ were slow, the start time of $v_4$ would be at
least $2d_f+d_s+2\tau_{\mathrm{in}}+\tau_{\mathrm{out}}>W$, so
$\ell\ge 4$ implies $v_3=f_a$. A visit $v_3=f_a$ closes the cycle
$(f_a,f_b,f_a)$, which by Lemma~\ref{lem:three}(b) requires $f_a\notin
N_{f_b}$. The start time of $v_4$ is then
$3d_f+\tau_{\mathrm{in}}+2\tau_{\mathrm{out}}$ if $v_4=h_a$ and
$3d_f+3\tau_{\mathrm{out}}$ if $v_4\in\{f_b,h_b\}$, and $v_4=f_b$ also
requires $f_b\notin N_{f_a}$. If $\ell\ge 5$, the start time of $v_5$
would be at least $4d_f+\tau_{\mathrm{in}}+3\tau_{\mathrm{out}}>W$ if
$v_4=f_b$, and at least $3d_f+d_s+2\tau_{\mathrm{in}}
+2\tau_{\mathrm{out}}>W$ otherwise. Every sequence of $\mathcal S_N$
with at least three visits thus lies in one of the following classes.
\begin{enumerate}
\item[(i)] The elementary sequences $(f_a,f_b,h_b)$, which are feasible by
Eq.~\eqref{eq:window}, and $(f_a,f_b,h_a)$.
\item[(ii)] The sequences $(f_a,f_b,f_a)$, which require $f_a\notin
N_{f_b}$.
\item[(iii)] The sequences $(f_a,f_b,f_a,h_a)$, which require $f_a\notin
N_{f_b}$ and $W\ge 3d_f+\tau_{\mathrm{in}}+2\tau_{\mathrm{out}}$, and
$(f_a,f_b,f_a,h_b)$ and $(f_a,f_b,f_a,f_b)$, which require $f_a\notin
N_{f_b}$ and $W\ge 3d_f+3\tau_{\mathrm{out}}$, where $(f_a,f_b,f_a,f_b)$ also requires
$f_b\notin N_{f_a}$.
\end{enumerate}
In particular, $\mathcal S_E$ contains no sequence with four visits.
Every sequence with one or two visits is feasible because the start
time of its last visit is at most $d_s+\tau_{\mathrm{out}}\le W$. Table~\ref{tab:ec:twospeed} lists the costs of all these sequences and the prices of the four
dual vectors used below.

\begin{table}[htbp]
\centering
\caption{Sequence costs and collected dual prices in the proof of
Proposition~\ref{prop:twospeed}.}
\label{tab:ec:twospeed}
{\footnotesize
\setlength{\tabcolsep}{3.5pt}
\begin{tabular}{@{}llllll@{}}
\toprule
Sequence class & Cost & $y^{(1)}$ & $y^{(2)}$ & $y^\star$ & $\tilde y$ \\
\midrule
$(f_1)$ & $\rho$ & $\sigma_{\mathrm{out}}$ &
 $\frac{\rho+\sigma_{\mathrm{out}}+2\sigma_{\mathrm{in}}}{4}$ &
 $\sigma_{\mathrm{out}}$ &
 $\frac{\rho+3\sigma_{\mathrm{out}}+2\sigma_{\mathrm{in}}}{6}$ \\
\addlinespace[2pt]
$(f_2)$ & $\rho$ & $\sigma_{\mathrm{out}}$ &
 $\frac{\rho+\sigma_{\mathrm{out}}+2\sigma_{\mathrm{in}}}{4}$ &
 $\frac{\rho-\sigma_{\mathrm{out}}}{2}+\sigma_{\mathrm{in}}$ &
 $\frac{\rho+3\sigma_{\mathrm{out}}+2\sigma_{\mathrm{in}}}{6}$ \\
\addlinespace[2pt]
$(h_g)$ & $\rho$ & $\rho+\sigma_{\mathrm{in}}-\sigma_{\mathrm{out}}$ &
 $\frac{\rho+\sigma_{\mathrm{out}}}{2}$ &
 $\frac{\rho+\sigma_{\mathrm{out}}}{2}$ &
 $\frac{\rho+\sigma_{\mathrm{out}}}{2}$ \\
\addlinespace[2pt]
$(f_g,h_g)$ & $\rho+\sigma_{\mathrm{in}}$ & $\rho+\sigma_{\mathrm{in}}$ &
 $\frac{3\rho+3\sigma_{\mathrm{out}}+2\sigma_{\mathrm{in}}}{4}$ &
 $\frac{\rho+3\sigma_{\mathrm{out}}}{2}$ or $\rho+\sigma_{\mathrm{in}}$ $^{\P}$ &
 $\frac{2\rho+3\sigma_{\mathrm{out}}+\sigma_{\mathrm{in}}}{3}$ \\
\addlinespace[2pt]
$(f_1,f_2)$ & $\rho+\sigma_{\mathrm{out}}$ & $2\sigma_{\mathrm{out}}$ &
 $\frac{\rho+\sigma_{\mathrm{out}}+2\sigma_{\mathrm{in}}}{2}$ &
 $\frac{\rho+\sigma_{\mathrm{out}}}{2}+\sigma_{\mathrm{in}}$ &
 $\frac{\rho+3\sigma_{\mathrm{out}}+2\sigma_{\mathrm{in}}}{3}$ \\
\addlinespace[2pt]
$(h_1,h_2)$ & $\rho+\sigma_{\mathrm{out}}$ & $2(\rho+\sigma_{\mathrm{in}}-\sigma_{\mathrm{out}})$ &
 $\rho+\sigma_{\mathrm{out}}$ & $\rho+\sigma_{\mathrm{out}}$ &
 $\rho+\sigma_{\mathrm{out}}$ \\
\addlinespace[2pt]
$(f_a,h_b)$ & $\rho+\sigma_{\mathrm{out}}$ & $\rho+\sigma_{\mathrm{in}}$ &
 $\frac{3\rho+3\sigma_{\mathrm{out}}+2\sigma_{\mathrm{in}}}{4}$ &
 $\frac{\rho+3\sigma_{\mathrm{out}}}{2}$ or $\rho+\sigma_{\mathrm{in}}$ $^{\P}$ &
 $\frac{2\rho+3\sigma_{\mathrm{out}}+\sigma_{\mathrm{in}}}{3}$ \\
\addlinespace[2pt]
(i) $(f_a,f_b,h_g)$ & $\rho+\sigma_{\mathrm{out}}+\sigma_{\mathrm{in}}$ $^{\dagger}$ &
 $\rho+\sigma_{\mathrm{out}}+\sigma_{\mathrm{in}}$ &
 $\rho+\sigma_{\mathrm{out}}+\sigma_{\mathrm{in}}$ &
 $\rho+\sigma_{\mathrm{out}}+\sigma_{\mathrm{in}}$ &
 $\frac{5\rho+9\sigma_{\mathrm{out}}+4\sigma_{\mathrm{in}}}{6}$ \\
\addlinespace[2pt]
(ii) $(f_a,f_b,f_a)$ & $\rho+2\sigma_{\mathrm{out}}$ & $3\sigma_{\mathrm{out}}$ &
 $\frac{3\rho+3\sigma_{\mathrm{out}}+6\sigma_{\mathrm{in}}}{4}$ &
 $\frac{\rho+3\sigma_{\mathrm{out}}+2\sigma_{\mathrm{in}}}{2}$ $^{\ddagger}$ &
 $\frac{\rho+3\sigma_{\mathrm{out}}+2\sigma_{\mathrm{in}}}{2}$ \\
\addlinespace[2pt]
(iii) $(f_a,f_b,f_a,h_g)$ & $\rho+2\sigma_{\mathrm{out}}+\sigma_{\mathrm{in}}$ $^{\dagger}$ &
 $\rho+2\sigma_{\mathrm{out}}+\sigma_{\mathrm{in}}$ &
 $^{\S}$ & $\rho+2\sigma_{\mathrm{out}}+\sigma_{\mathrm{in}}$ $^{\ddagger}$ &
 $\rho+2\sigma_{\mathrm{out}}+\sigma_{\mathrm{in}}$ \\
\addlinespace[2pt]
(iii) $(f_a,f_b,f_a,f_b)$ & $\rho+3\sigma_{\mathrm{out}}$ & $4\sigma_{\mathrm{out}}$ &
 $^{\S}$ & $^{\ddagger}$ & $\frac{2\rho+6\sigma_{\mathrm{out}}+4\sigma_{\mathrm{in}}}{3}$ \\
\bottomrule
\end{tabular}}

\smallskip
\begin{minipage}{\textwidth}
\footnotesize\baselineskip=10.5pt
\emph{Note.} $\{a,b\}=\{1,2\}$. Rows with two visits stand for both
orders of the listed items, and the rows $(f_1)$, $(f_2)$, and $(h_g)$
give the dual vectors.
$^{\dagger}$Costs shown are for $g=b$ in (i) and $g=a$ in (iii); the other
choice of $g$ costs $\sigma_{\mathrm{out}}-\sigma_{\mathrm{in}}$ more.
$^{\ddagger}$The dual vector of this column is used only when $f_2\in N_{f_1}$. Then only sequences with $a=1$ belong to
$\mathcal S_N\setminus\mathcal S_E$, and $(f_a,f_b,f_a,f_b)$ is
excluded.
$^{\S}$Not needed, because these sequences are not in $\mathcal S_E$ and are infeasible when
$W<3d_f+\tau_{\mathrm{in}}+2\tau_{\mathrm{out}}$.
$^{\P}$The first value holds when the sequence visits $f_1$, and the second
when it visits $f_2$.
\end{minipage}
\end{table}

\emph{Step 2. The elementary bound.} Suppose first that
$\sigma_{\mathrm{out}}\le\rho\le\rho^\star$, and let
$y^{(1)}_{f_g}=\sigma_{\mathrm{out}}$ and
$y^{(1)}_{h_g}=\rho+\sigma_{\mathrm{in}}-\sigma_{\mathrm{out}}$ for
$g=1,2$. In Table~\ref{tab:ec:twospeed}, the price of $y^{(1)}$ on
$(h_1,h_2)$ is at most its cost because $\rho\le\rho^\star$, and on
every other row it is at most the cost because
$\sigma_{\mathrm{in}}<\sigma_{\mathrm{out}}\le\rho$. By Step~1, the rows of the table cover every sequence of $\mathcal S_N$, so $y^{(1)}$ is
dual feasible over $\mathcal S_N$ for every \textit{ng}-set collection $N$ without a leak
inside a group, and $z_N\ge\sum_u
y^{(1)}_u=2(\rho+\sigma_{\mathrm{in}})$. The elementary solution
$(f_1,h_1)+(f_2,h_2)$, which gives weight one to each of these two sequences, has this cost, so
$z_N=z_E=2(\rho+\sigma_{\mathrm{in}})$.

Suppose next that $\rho>\rho^\star$. The elementary solution
$\frac12(f_1,f_2,h_2)+\frac12(f_2,f_1,h_1)+\frac12(h_1,h_2)$ covers
every item once and costs
$\frac32(\rho+\sigma_{\mathrm{out}})+\sigma_{\mathrm{in}}$. Let
$y^{(2)}_{f_g}=(\rho+\sigma_{\mathrm{out}}+2\sigma_{\mathrm{in}})/4$
and $y^{(2)}_{h_g}=(\rho+\sigma_{\mathrm{out}})/2$, whose four entries sum to this
cost. On $(f_g,h_g)$, the price
$(3\rho+3\sigma_{\mathrm{out}}+2\sigma_{\mathrm{in}})/4$ is less than
$\rho+\sigma_{\mathrm{in}}$ because $\rho>\rho^\star$, and on every
other row of Table~\ref{tab:ec:twospeed} with an elementary sequence,
the price is at most the cost because
$\sigma_{\mathrm{in}}<\sigma_{\mathrm{out}}\le\rho$. Hence $y^{(2)}$ is
dual feasible over $\mathcal S_E$, and
$z_E=\frac32(\rho+\sigma_{\mathrm{out}})+\sigma_{\mathrm{in}}$. Since
$2(\rho+\sigma_{\mathrm{in}})\le\frac32(\rho+\sigma_{\mathrm{out}})
+\sigma_{\mathrm{in}}$ exactly when $\rho\le\rho^\star$, both cases give the formula for $z_E$.

\emph{Part (a).} For $\rho\le\rho^\star$, Step~2 gives $z_N=z_E$, so
let $\rho>\rho^\star$. Suppose first that
$W<3d_f+\tau_{\mathrm{in}}+2\tau_{\mathrm{out}}$. Since
$3d_f+3\tau_{\mathrm{out}}\ge 3d_f+\tau_{\mathrm{in}}+2\tau_{\mathrm{out}}$,
no sequence of class (iii) is feasible, so every sequence of
$\mathcal S_N\setminus\mathcal S_E$ belongs to class (ii). On this
class, $y^{(2)}$ collects
$3(\rho+\sigma_{\mathrm{out}}+2\sigma_{\mathrm{in}})/4\le
\rho+2\sigma_{\mathrm{out}}$. Since $y^{(2)}$ is also dual feasible over the elementary sequences by Step~2, it is dual feasible over
$\mathcal S_N$, and $z_N\ge z_E$.

Suppose next that $f_2\in N_{f_1}$. The case $f_1\in N_{f_2}$ follows
by exchanging the groups. Since $f_1$ remembers $f_2$,
Lemma~\ref{lem:three}(b) excludes $(f_2,f_1,f_2)$, $(f_2,f_1,f_2,h_g)$,
$(f_1,f_2,f_1,f_2)$, and $(f_2,f_1,f_2,f_1)$, in each of which a cycle
at $f_2$ passes only through $f_1$. The sequences of $\mathcal
S_N\setminus\mathcal S_E$ are therefore among $(f_1,f_2,f_1)$,
$(f_1,f_2,f_1,h_1)$, and $(f_1,f_2,f_1,h_2)$. Let
$y^\star_{f_1}=\sigma_{\mathrm{out}}$,
$y^\star_{f_2}=(\rho-\sigma_{\mathrm{out}})/2+\sigma_{\mathrm{in}}$,
and $y^\star_{h_1}=y^\star_{h_2}=(\rho+\sigma_{\mathrm{out}})/2$, whose
sum is $z_E$. On the two-visit sequences that contain $f_1$ and a slow
item, the price $(\rho+3\sigma_{\mathrm{out}})/2$ is less than
$\rho+\sigma_{\mathrm{in}}$, and hence less than the cost, because
$\rho>\rho^\star$. Every other entry of the $y^\star$ column is at most
the cost because $\sigma_{\mathrm{in}}<\sigma_{\mathrm{out}}\le\rho$.
Hence $y^\star$ is dual feasible over $\mathcal S_N$, and $z_N\ge z_E$.
In both cases $z_N\le z_E$ completes the proof of $z_N=z_E$.

\emph{Part (b).} For $\rho\le\rho^\star$, Step~2 gives $z_N=z_E$, so
let $\rho>\rho^\star$. The sequences $(f_1,f_2,f_1,h_1)$ and
$(f_2,f_1,f_2,h_2)$ are feasible because
$W\ge 3d_f+\tau_{\mathrm{in}}+2\tau_{\mathrm{out}}$, and their only
cycles pass through a fast item that forgets the revisited one, so they
belong to $\mathcal S_N$. The solution
$\frac13(f_1,f_2,f_1,h_1)+\frac13(f_2,f_1,f_2,h_2)+\frac23(h_1,h_2)$
covers every item once at cost
$\frac43\rho+2\sigma_{\mathrm{out}}+\frac23\sigma_{\mathrm{in}}$. Let
$\tilde y_{f_g}=(\rho+3\sigma_{\mathrm{out}}+2\sigma_{\mathrm{in}})/6$
and $\tilde y_{h_g}=(\rho+\sigma_{\mathrm{out}})/2$, whose four entries sum to this
cost. Because $\rho>\rho^\star$, the prices of $\tilde y$ on
$(f_g,h_g)$ and on class (i) are below the costs, and on every other row
of Table~\ref{tab:ec:twospeed} the price is at most the cost because
$\sigma_{\mathrm{in}}<\sigma_{\mathrm{out}}\le\rho$. Hence $\tilde y$ is
dual feasible over $\mathcal S_N$, so
$z_N=\frac43\rho+2\sigma_{\mathrm{out}}+\frac23\sigma_{\mathrm{in}}$,
and Step~2 gives $z_E-z_N=(\rho-\rho^\star)/6$.
\Halmos\endproof

\subsection{Proof of Proposition~\ref{prop:sharp}}
\label{ec:proofSharp}

\proof{Proof.}
\emph{Step 1. Entry requirements.} No leak joins two items of the same
cell, so for every cell $C$, every member of a set $U\subseteq C$ is a hub of $U$. Let
$\lambda$ be a feasible solution of Eq.~\eqref{eq:master} over
$\mathcal S_N$, and fix a cell $C$. For $U\in\mathcal
K(C)\setminus\{C\}$, Theorem~\ref{thm:hubs}(a) gives $e_\lambda(U)\ge
1$. The same theorem applied to the reference hub $h_C$ of $C$ gives $\nu_C(s)\ge
a_{h_C}(s)$ for every $s\in\mathcal S_N$, and the covering constraint for
$h_C$ gives $e_\lambda(C)=1+\sum_s(\nu_C(s)-a_{h_C}(s))\lambda_s$. If
$C\notin\mathcal K(C)$, then $\gamma_C=0$. In all cases
$\sum_{U\in\mathcal K(C)}\gamma_U e_\lambda(U)\ge\sum_{U\in\mathcal
K(C)}\gamma_U+\gamma_C\sum_s(\nu_C(s)-a_{h_C}(s))\lambda_s$. Weighting Eq.~\eqref{eq:ec:wordcost} from Section~\ref{ec:proofCertificate}
by $\lambda_s$ gives
\[
  \sum_{s\in\mathcal S_N}c(s)\lambda_s\ge T_{\mathrm{cell}}
  +\sum_{s\in\mathcal S_N}\Bigl(\omega+\sum_{p=1}^P\sum_{C\in\mathcal
  C_p}\gamma_C\bigl(\nu_C(s)-a_{h_C}(s)\bigr)\Bigr)\lambda_s.
\]

\emph{Step 2. Splitting a sequence into bands.} Fix
$\omega_1,\ldots,\omega_P\ge 0$ with $\sum_p\omega_p=\omega$. The bands
are ordered and pairwise disjoint, so the visits of a sequence
$s\in\mathcal S_N$ in a band $B_p$ that it visits form one segment
$s_{[p]}$. The segment is feasible by Assumption~\ref{ass:heredity}(i),
and each of its cycles is a cycle of $s$, so $s_{[p]}\in\mathcal
S_N(B_p)$ by Lemma~\ref{lem:three}(b). The items before and after
$s_{[p]}$ lie outside $B_p$, so $\nu_C(s)=\nu_C(s_{[p]})$ and
$a_u(s)=a_u(s_{[p]})$ for all $C\in\mathcal C_p$ and $u\in B_p$. The
terms of the cells of a band that $s$ does not visit vanish, and
$\omega\ge\sum_p\omega_p$ over the bands that $s$ visits. The term of
$s$ in the inequality of Step~1 is therefore at least $\lambda_s$ times the sum,
over the bands $B_p$ that $s$ visits, of
$\omega_p+\sum_{C\in\mathcal
C_p}\gamma_C(\nu_C(s_{[p]})-a_{h_C}(s_{[p]}))$.

\emph{Step 3. Band programs.} For each band $p$, let
$\mu^{(p)}_{s'}=\sum_{s:\,s_{[p]}=s'}\lambda_s$ for $s'\in\mathcal
S_N(B_p)$. The vector $\mu^{(p)}$ is nonnegative, and $\sum_{s'}
a_u(s')\mu^{(p)}_{s'}=\sum_s a_u(s)\lambda_s=1$ for every $u\in B_p$,
so it is feasible for Eq.~\eqref{eq:bandlp}. By Steps~1 and~2,
\[
  \sum_{s\in\mathcal S_N}c(s)\lambda_s\ge T_{\mathrm{cell}}
  +\sum_{p=1}^P\sum_{s'\in\mathcal S_N(B_p)}\Bigl(\omega_p
  +\sum_{C\in\mathcal C_p}\gamma_C\bigl(\nu_C(s')-a_{h_C}(s')\bigr)\Bigr)
  \mu^{(p)}_{s'}\ge T_{\mathrm{cell}}+\sum_{p=1}^P g_{N,p}(\omega_p),
\]
which proves the first claim for an optimal $\lambda$. Assigning all of
$\omega$ to one band, or $\omega/P$ to every band, gives $z_N\ge
L^+(N)$.

\emph{Step 4. Comparison with $L(N)$.} As noted after Eq.~\eqref{eq:bandlp}, $g_{N,p}(\omega)\ge\omega\,\zeta_{N,p}$ and $g_{N,p}(0)\ge 0$, so
$L^+(N)\ge T_{\mathrm{cell}}+\omega\max_p\zeta_{N,p}$. By Step~1, every
$U\in\mathcal K(C)$ has a hub, so if $|U|\le K_p$ for all $p$,
$C\in\mathcal C_p$, and $U\in\mathcal K(C)$, every term
$\max\{\mathbf 1_N(U),|U|/K_p\}$ in Eq.~\eqref{eq:grouped} equals $1$,
and $L(N)=\omega\,\zeta_{\min}+T_{\mathrm{cell}}$. Since $\omega\ge 0$,
$L^+(N)\ge L(N)$ whenever $\zeta_{\min}\le\max_p\zeta_{N,p}$.
\Halmos\endproof

\section{Lower Bound on Total Column Weight for Timed Bands}
\label{ec:timed}

We call a band $B_p$ \emph{timed} with width $W_p\ge 0$ if there are
times $\delta_{uv}\ge 0$ for distinct $u,v\in B_p$ such that a sequence whose
visits in $B_p$ are $(v_1,\ldots,v_\ell)$ is infeasible unless
$\sum_{j=1}^{\ell-1}\delta_{v_jv_{j+1}}\le W_p$. For example, a band is
timed if every
item of $B_p$ must start within an interval of length $W_p$ and an item
$v$ that directly follows an item $u$ starts at least $\delta_{uv}$ after
$u$. In the MSSC problem, $\delta_{uv}=d_u+\tau(u,v)$. For $u\in B_p$ let
$\underline\delta_u=\min_{v\in B_p\setminus\{u\}}\delta_{uv}$, with
$\underline\delta_u=0$ if $B_p=\{u\}$, and let $\Theta_p(N)$ be the
largest value of $\sum_{u\in B_p}\underline\delta_u\,a_u(s)$ over
$s\in\mathcal S_N(B_p)$.

\begin{lemma}[Lower bound on total column weight for timed bands]\label{lem:timed}
Let $N$ be an \textit{ng}-set collection. If the band $B_p$ is timed with width $W_p$, then $\Theta_p(N)\le
W_p+\max_{u\in B_p}\underline\delta_u$, and every feasible solution $\lambda$ of
Eq.~\eqref{eq:master} over $\mathcal S_N$ satisfies
$\Theta_p(N)\sum_s\lambda_s\ge\sum_{u\in B_p}\underline\delta_u$. In
particular, $\zeta_{\min}=\sum_{u\in B_p}\underline\delta_u/\Theta_p(N)$ is
a valid choice in Proposition~\ref{prop:certificate} if
$\Theta_p(N)>0$.
\end{lemma}

\proof{Proof.}
\emph{Step 1. Sequences inside the band.} Let
$s'=(v_1,\ldots,v_\ell)\in\mathcal S_N(B_p)$. Consecutive items of $s'$
are distinct members of $B_p$, so $\delta_{v_jv_{j+1}}\ge
\underline\delta_{v_j}$ for $j<\ell$. All visits of $s'$ lie in $B_p$ and
$s'$ is feasible, so $\sum_{j<\ell}\underline\delta_{v_j}\le
\sum_{j<\ell}\delta_{v_jv_{j+1}}\le W_p$. Hence $\sum_{u\in
B_p}\underline\delta_u\,a_u(s')=\sum_{j\le\ell}\underline\delta_{v_j}\le
W_p+\underline\delta_{v_\ell}\le W_p+\max_{u\in B_p}\underline\delta_u$, and
taking the maximum over $s'$ proves the first claim.

\emph{Step 2. Arbitrary sequences.} Let $s\in\mathcal S_N$. If $s$ does
not visit $B_p$, then $\sum_{u\in B_p}\underline\delta_u\,a_u(s)=0$. Otherwise,
the visits of $s$ in $B_p$ form a segment $s_{[p]}\in\mathcal S_N(B_p)$
with $a_u(s)=a_u(s_{[p]})$ for $u\in B_p$, by Step~2 of the proof of
Proposition~\ref{prop:sharp}, whose argument does not use the
assumption on leaks. In both cases $\sum_{u\in
B_p}\underline\delta_u\,a_u(s)\le\Theta_p(N)$. Multiplying the covering constraint for each $u\in B_p$ by $\underline\delta_u$ and summing gives
$\sum_{u\in B_p}\underline\delta_u=\sum_s\lambda_s\sum_{u\in
B_p}\underline\delta_u\,a_u(s)\le\Theta_p(N)\sum_s\lambda_s$. If
$\Theta_p(N)>0$, dividing by $\Theta_p(N)$ shows that every feasible
solution has total column weight at least $\sum_{u\in
B_p}\underline\delta_u/\Theta_p(N)$, which is the requirement on
$\zeta_{\min}$ in Proposition~\ref{prop:certificate}.
\Halmos\endproof

\section{Additional Computational Experiments}
\label{ec:addExp}

\subsection{Prefix Benchmarks and Controlled Time-Staggering}
\label{ec:misplaced_supp}
\label{sec:stagger}
\label{sec:shifts}

Table~\ref{tab:solomon_sub} reports relaxation gaps on the 25- and 50-customer Solomon prefixes, complementing Section~\ref{sec:expMisplaced}. The patterns of Table~\ref{tab:solomon} are even more pronounced. The mean gap falls most at $k=4$ in class RC2, where $N^{\mathrm{cyc+hub}}$ adds only $0.20$ and $0.33$ items per \textit{ng}-set on average at $n=25$ and $n=50$. Across all solved prefixes, the overall mean gap at $k=4$ falls from $3.35\%$ to $2.44\%$ and $1.22\%$ at $n=25$ and from $3.45\%$ to $1.98\%$ and $1.02\%$ at $n=50$. On the seven long-horizon instances for which the computation of $z_E$ did not finish within 600 seconds, direct comparisons of the bounds confirm the same ordering at $k=4$. The collection $N^{\mathrm{cyc}}$ strictly improves the bound of $N^{\mathrm{dis}}$ on four of the five 100-customer instances (by up to $0.44\%$), and $N^{\mathrm{cyc+hub}}$ raises the bound by $14.19\%$ on average (up to $28.22\%$) at $n=50$ and $1.52\%$ (up to $3.52\%$) at $n=100$.

\begin{table}[htbp]
\centering
\caption{Relaxation gaps (\%) on the 25- and 50-customer Solomon VRPTW prefixes.}
\label{tab:solomon_sub}
{\footnotesize
\begin{tabular*}{\textwidth}{@{\extracolsep{\fill}}rlr rrrrrr rrrrrr@{}}
\toprule
 & & & \multicolumn{6}{c}{$k=4$} & \multicolumn{6}{c}{$k=8$} \\
\cmidrule(lr){4-9}\cmidrule(l){10-15}
 & & & \multicolumn{2}{c}{$N^{\mathrm{dis}}$} & \multicolumn{2}{c}{$N^{\mathrm{cyc}}$} & \multicolumn{2}{c}{$N^{\mathrm{cyc+hub}}$} &
 \multicolumn{2}{c}{$N^{\mathrm{dis}}$} & \multicolumn{2}{c}{$N^{\mathrm{cyc}}$} & \multicolumn{2}{c}{$N^{\mathrm{cyc+hub}}$} \\
\cmidrule(lr){4-5}\cmidrule(lr){6-7}\cmidrule(lr){8-9}\cmidrule(lr){10-11}\cmidrule(lr){12-13}\cmidrule(l){14-15}
$n$ & Class & Inst. & Mean & Max & Mean & Max & Mean & Max & Mean & Max & Mean & Max & Mean & Max \\
\midrule
25 & C1 & 9 & 0.00 & 0.00 & 0.00 & 0.00 & 0.00 & 0.00 & 0.00 & 0.00 & 0.00 & 0.00 & 0.00 & 0.00 \\
 & C2 & 8 & 0.16 & 0.67 & 0.16 & 0.67 & \textbf{0.07} & 0.58 & 0.07 & 0.58 & 0.07 & 0.58 & 0.07 & 0.58 \\
 & R1 & 12 & 0.09 & 0.63 & 0.03 & 0.26 & \textbf{0.02} & 0.26 & 0.00 & 0.00 & 0.00 & 0.00 & 0.00 & 0.00 \\
 & R2 & 11 & 1.71 & 3.84 & 1.60 & 3.84 & \textbf{1.53} & 3.80 & 0.23 & 1.32 & 0.23 & 1.32 & 0.23 & 1.32 \\
 & RC1 & 8 & 0.52 & 1.99 & 0.34 & 1.99 & \textbf{0.04} & 0.24 & 0.00 & 0.00 & 0.00 & 0.00 & 0.00 & 0.00 \\
 & RC2 & 8 & 20.29 & 34.49 & 14.35 & 34.08 & \textbf{6.27} & 15.89 & 0.31 & 2.50 & 0.31 & 2.50 & 0.31 & 2.50 \\
\midrule
50 & C1 & 9 & 0.00 & 0.00 & 0.00 & 0.00 & 0.00 & 0.00 & 0.00 & 0.00 & 0.00 & 0.00 & 0.00 & 0.00 \\
 & C2 & 8 & 0.00 & 0.00 & 0.00 & 0.00 & 0.00 & 0.00 & 0.00 & 0.00 & 0.00 & 0.00 & 0.00 & 0.00 \\
 & R1 & 12 & 0.19 & 0.61 & \textbf{0.14} & 0.43 & \textbf{0.14} & 0.43 & 0.07 & 0.28 & \textbf{0.02} & 0.13 & \textbf{0.02} & 0.13 \\
 & R2 & 10 & 2.19 & 4.16 & 1.64 & 3.48 & \textbf{1.56} & 3.18 & 0.52 & 1.10 & \textbf{0.31} & 0.98 & \textbf{0.31} & 0.97 \\
 & RC1 & 8 & 0.37 & 0.94 & \textbf{0.30} & 0.83 & \textbf{0.30} & 0.83 & 0.07 & 0.32 & \textbf{0.02} & 0.17 & \textbf{0.02} & 0.17 \\
 & RC2 & 7 & 22.73 & 29.31 & 12.32 & 29.31 & \textbf{5.04} & 9.21 & 1.34 & 3.39 & \textbf{0.68} & 3.36 & \textbf{0.68} & 3.36 \\
\bottomrule
\end{tabular*}}

\smallskip
\begin{minipage}{\textwidth}
\footnotesize\baselineskip=10.5pt
\emph{Note.} \tblcol{Inst.} denotes the number of instances completed within the time limit, and bold marks the smallest mean gap in each row when collections differ.
\end{minipage}
\end{table}

Individual 50-customer RC2 instances at $k=4$ cleanly separate misplaced \textit{ng}-sets from crowded groups. On RC201, where narrow time windows make the $2$-cycles with many spatial neighbors infeasible, $N^{\mathrm{cyc}}$ reduces the gap from $10.54\%$ to $0.15\%$ while hub augmentation brings no further improvement. On RC208, where wide windows leave nearby $2$-cycles feasible, $N^{\mathrm{cyc}}$ matches $N^{\mathrm{dis}}$ at $29.31\%$ and $N^{\mathrm{cyc+hub}}$ reduces the gap to $7.42\%$. On RC202, where mixed windows activate both mechanisms, $N^{\mathrm{cyc}}$ reduces the gap from $19.55\%$ to $12.38\%$ and $N^{\mathrm{cyc+hub}}$ reduces it further to $6.39\%$. Cycle-based \textit{ng}-sets and hub allocation thus remedy distinct failure mechanisms, which operate independently or additively depending on the tightness of the time windows.

\begin{figure}[htbp]
\centering
\caption{Effect of time-window and delivery-band staggering on mean relaxation gaps.}
\label{fig:stagger}
\smallskip
\includegraphics[width=\textwidth]{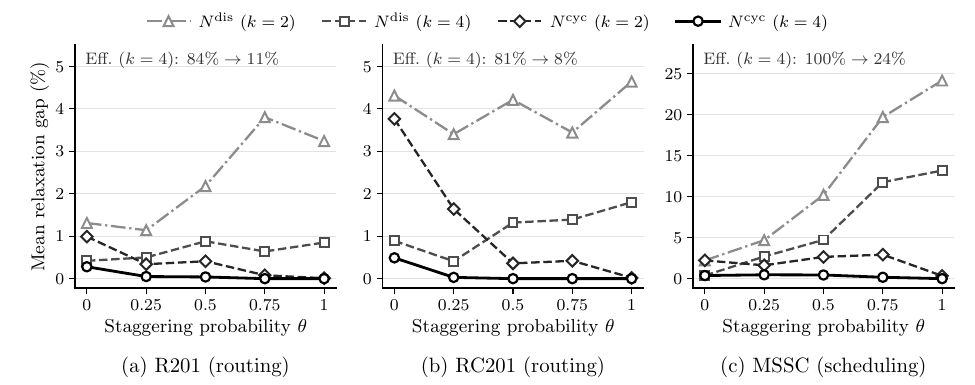}

\smallskip
\begin{minipage}{\textwidth}
\footnotesize\baselineskip=10.5pt
\emph{Note.} Points average 10 instances. \emph{Eff.}\ gives the share of effective items in $N^{\mathrm{dis}}$ at $k=4$ from $\theta=0$ to $\theta=1$.
\end{minipage}
\end{figure}

Figure~\ref{fig:stagger} isolates misplaced \textit{ng}-sets in both routing and scheduling by varying a time-staggering probability $\theta\in\{0,0.25,0.5,0.75,1\}$ while holding the total number of feasible $2$-cycles nearly constant (Section~\ref{ec:instances}). In the routing counterfactual of panels~(a) and~(b), the total number of feasible $2$-cycles varies by less than $8\%$. Increasing $\theta$ from $0$ to $1$ reduces the share of effective items in $N^{\mathrm{dis}}$ at $k=4$, leaving $N^{\mathrm{dis}}$ at $\theta=1$ with maximum gaps of $5.44\%$--$8.60\%$ at $k=2$ and $2.15\%$--$3.42\%$ at $k=4$. Under $N^{\mathrm{cyc}}$, by contrast, the mean gap at $\theta=1$ collapses to $0.01\%$--$0.02\%$ at $k=2$ and $0.00\%$ at $k=4$ and $k=8$, at a $k=4$ label ratio ($N^{\mathrm{cyc}}$ to $N^{\mathrm{dis}}$) of $1.04$--$1.22$ across all $\theta$. Staggering removes short-range feasible $2$-cycles while leaving distant ones feasible. Because $N^{\mathrm{dis}}$ fills with wasted spatial neighbors, its mean toll $t_u(N)$ at $k=4$ stays low ($30.9$ on R201 and $41.4$ on RC201 at $\theta=1$), whereas $N^{\mathrm{cyc}}$ reallocates those slots to the remaining feasible $2$-cycles and roughly doubles its mean toll from $24.1$ at $\theta=0$ to $49.8$ at $\theta=1$ on R201 and from $36.8$ to $68.0$ on RC201; this confirms the toll mechanism of Sections~\ref{sec:toll} and~\ref{sec:misplaced}. The residual $\theta=0$ gap on clustered RC201 stems from Kruskal groups lacking a hub, and hub augmentation reduces the $k=2$ gap from $3.76\%$ to $2.00\%$ with $0.20$ added items.

The contrast between distance-based and cycle-based \textit{ng}-sets is even sharper in the scheduling counterfactual of Figure~\ref{fig:stagger}(c). This counterfactual uses the ten time-staggering MSSC instances of Section~\ref{ec:instances} at $c(0,u)=80$, with $720$--$740$ feasible $2$-cycles in total. As $\theta$ rises from $0$ to $1$, the share of effective items in $N^{\mathrm{dis}}$ at $k=4$ falls, and its mean gap rises to $24.17\%$ at $k=2$ and $13.19\%$ at $k=4$ (maximum $30.81\%$ and $17.47\%$). Under $N^{\mathrm{cyc}}$, the mean gap drops to $0.34\%$ at $k=2$ and $0.00\%$ at $k=4$ and $k=6$. Even with less pricing effort, $N^{\mathrm{cyc}}$ at $k=2$ ($0.34\%$ mean gap, $5.64\times 10^{4}$ labels, $0.10$ seconds) dominates $N^{\mathrm{dis}}$ at $k=6$ ($2.10\%$ mean gap, $7.67\times 10^{4}$ labels, $0.14$ seconds). Because cheap within-family $2$-cycles persist inside every cell at $\theta=1$, $N^{\mathrm{dis}}$ fills with same-family jobs from other bands that cannot be revisited, which violates the condition of Proposition~\ref{prop:nearest}(a) and allows shifts to alternate inside cells to avoid cross-family setups. Filtering to $J(v)$ raises the mean $k=4$ toll of $N^{\mathrm{cyc}}$ from $8.6$ ($\theta=0$) to $40.0$ ($\theta=1$), versus $16.0$ under $N^{\mathrm{dis}}$, and closes the gap.

\subsection{Controlled Visit-Limit Groups and Baseline XML100 Gaps}
\label{ec:crowded_supp}
\label{sec:groups}

Table~\ref{tab:groups} isolates crowded groups under a pure visit limit $Q\in\{6,9,18\}$ on the 18-customer instances of Section~\ref{ec:instances}, complementing Section~\ref{sec:expCrowded}. Because all $2$-cycles are feasible, $N^{\mathrm{cyc}}$ coincides with $N^{\mathrm{dis}}$. Across all 180 instances, the $N^{\mathrm{dis}}$ gap has Pearson correlation $0.98$ ($k=2$) and $0.89$ ($k=4$) with the share of the MST weight that belongs to Kruskal groups with fewer than $Q$ customers and no hub. The register function $\chi$ of Proposition~\ref{prop:budget}(b) never exceeds four on these instances. Because $Q=18$ allows routes to revisit customers inside remote clusters multiple times during a single stay when clusters lack hubs, establishing hubs eliminates almost the entire loss of $N^{\mathrm{dis}}$ on the two grouped families, confirming Proposition~\ref{prop:entry}, Theorem~\ref{thm:entry}, and Proposition~\ref{prop:budget}. On the two grouped families at $Q=18$ and $k=4$, both $N^{\mathrm{hub}}$ and $N^{\mathrm{cyc+hub}}$ also tighten the tree-based certificate bound $100(\bar z_E-L(N))/\bar z_E$ of Proposition~\ref{prop:certificate} from $12.02\%$ and $21.33\%$ under $N^{\mathrm{dis}}$ to $7.39\%$ and $7.77\%$, respectively, compared with over $96\%$ from Theorem~\ref{thm:toll}.

\begin{table}[htbp]
\centering
\caption{Relaxation gaps (\%) for crowded groups under a visit limit.}
\label{tab:groups}
{\footnotesize
\begin{tabular*}{\textwidth}{@{\extracolsep{\fill}}lr rrrrrr rrrrrr@{}}
\toprule
 & & \multicolumn{6}{c}{$k=2$} & \multicolumn{6}{c}{$k=4$} \\
\cmidrule(lr){3-8}\cmidrule(l){9-14}
 & & \multicolumn{2}{c}{$N^{\mathrm{dis}}$} & \multicolumn{2}{c}{$N^{\mathrm{hub}}$} & \multicolumn{2}{c}{$N^{\mathrm{cyc+hub}}$} &
 \multicolumn{2}{c}{$N^{\mathrm{dis}}$} & \multicolumn{2}{c}{$N^{\mathrm{hub}}$} & \multicolumn{2}{c}{$N^{\mathrm{cyc+hub}}$} \\
\cmidrule(lr){3-4}\cmidrule(lr){5-6}\cmidrule(lr){7-8}\cmidrule(lr){9-10}\cmidrule(lr){11-12}\cmidrule(l){13-14}
Family & $Q$ & Mean & Max & Mean & Max & Mean & Max & Mean & Max & Mean & Max & Mean & Max \\
\midrule
Uniform & 6 & 1.35 & 4.95 & 1.56 & 4.76 & \textbf{1.20} & 4.35 & 0.41 & 2.03 & 0.41 & 2.03 & 0.41 & 2.03 \\
 & 9 & 1.37 & 4.83 & 1.24 & 3.15 & \textbf{0.68} & 2.70 & \textbf{0.24} & 1.27 & 0.30 & 1.33 & \textbf{0.24} & 1.27 \\
 & 18 & 1.21 & 4.85 & 0.88 & 4.45 & \textbf{0.40} & 3.25 & 0.22 & 2.47 & \textbf{0.21} & 2.47 & 0.22 & 2.47 \\
\midrule
Three groups & 6 & \textbf{0.02} & 0.19 & 0.03 & 0.19 & \textbf{0.02} & 0.19 & 0.00 & 0.07 & 0.00 & 0.07 & 0.00 & 0.07 \\
 & 9 & 10.01 & 19.54 & 5.57 & 12.83 & \textbf{5.13} & 12.29 & 4.59 & 12.46 & 4.24 & 11.97 & \textbf{4.21} & 11.71 \\
 & 18 & 16.06 & 30.69 & 1.80 & 6.99 & \textbf{0.00} & 0.00 & 1.50 & 14.54 & 0.02 & 0.38 & \textbf{0.00} & 0.00 \\
\midrule
Two groups & 6 & 0.35 & 0.72 & 0.38 & 0.83 & \textbf{0.33} & 0.72 & 0.16 & 0.54 & 0.16 & 0.54 & 0.16 & 0.54 \\
 & 9 & 0.11 & 1.53 & 0.14 & 1.78 & \textbf{0.06} & 1.18 & 0.04 & 0.87 & 0.04 & 0.87 & 0.04 & 0.87 \\
 & 18 & 14.28 & 23.92 & 1.24 & 3.36 & \textbf{0.01} & 0.22 & 12.88 & 22.76 & 0.04 & 0.53 & \textbf{0.01} & 0.22 \\
\bottomrule
\end{tabular*}}

\smallskip
\begin{minipage}{\textwidth}
\footnotesize\baselineskip=10.5pt
\emph{Note.} Across the three families in table order, $N^{\mathrm{cyc+hub}}$ adds on average $0.26$, $1.12$, and $1.15$ items per \textit{ng}-set at $k=2$ and $0.11$, $0.68$, and $0.77$ at $k=4$. Bold marks the smallest mean gap when collections differ.
\end{minipage}
\end{table}

Comparing $Q\in\{6,18\}$ against $Q=9$ on three groups of six in Table~\ref{tab:groups} further confirms the remainder mechanism of Theorem~\ref{thm:grouped}(b). When the group size divides $Q$, one hub per group suffices to preserve entry costs, whereas a positive remainder of $m_0=3$ visits permits cycles inside subsets of a group that have no hub whenever $k<6$. Accordingly, at $Q=9$, $N^{\mathrm{cyc+hub}}$ leaves a residual mean gap until $k=8$, when each \textit{ng}-set holds its six-customer group and the gap drops below $0.01\%$.

Table~\ref{tab:xml} reports gaps to the exact elementary bound $z_E$ across all solved XML100 benchmarks in route-length classes $\{2,3,4,5\}$, complementing Table~\ref{tab:xmlgain} in Section~\ref{sec:expCrowded}. Across random placements, shorter-route classes $\{2,3,4\}$, and 100-customer class 5, $N^{\mathrm{dis}}$ already achieves small mean gaps, remaining below $1\%$ in every row except 50-customer random class 5 at $k=4$ and averaging $0.46\%$ at $k=4$ across all 92 solved 100-customer instances. In 100-customer class 5, clusters average roughly 25 customers, comparable to or exceeding route capacity, so capacity constraints already force at least one entry per cluster. Large losses under $N^{\mathrm{dis}}$ occur only when cluster sizes fall strictly between $k$ and route capacity, as in 50-customer clustered class 5, where clusters average roughly 12 customers and hub allocation closes most of the gap.

\begin{table}[htbp]
\centering
\caption{Relaxation gaps (\%) on the XML100 benchmark.}
\label{tab:xml}
{\scriptsize
\setlength{\tabcolsep}{1.2pt}
\begin{tabular*}{\textwidth}{@{\extracolsep{\fill}}rlcr rrrrrr rrrrrr@{}}
\toprule
 & & & & \multicolumn{6}{c}{$k=4$} & \multicolumn{6}{c}{$k=8$} \\
\cmidrule(lr){5-10}\cmidrule(l){11-16}
 & & & & \multicolumn{2}{c}{$N^{\mathrm{dis}}$} & \multicolumn{2}{c}{$N^{\mathrm{hub}}$} & \multicolumn{2}{c}{$N^{\mathrm{cyc+hub}}$} &
 \multicolumn{2}{c}{$N^{\mathrm{dis}}$} & \multicolumn{2}{c}{$N^{\mathrm{hub}}$} & \multicolumn{2}{c}{$N^{\mathrm{cyc+hub}}$} \\
\cmidrule(lr){5-6}\cmidrule(lr){7-8}\cmidrule(lr){9-10}\cmidrule(lr){11-12}\cmidrule(lr){13-14}\cmidrule(l){15-16}
$n$ & Geometry & Class & Solved & Mean & Max & Mean & Max & Mean & Max & Mean & Max & Mean & Max & Mean & Max \\
\midrule
50 & Centered, random & $\{2,3,4\}$ & 21 & 0.81 & 1.89 & 0.95 & 2.08 & \textbf{0.69} & 1.71 & 0.24 & 0.59 & \textbf{0.23} & 0.59 & \textbf{0.23} & 0.59 \\
 & & 5 & 6 & 1.42 & 2.65 & 1.47 & 2.90 & \textbf{1.29} & 2.56 & 0.47 & 0.92 & \textbf{0.43} & 0.83 & 0.45 & 0.92 \\
 & Corner, random & $\{2,3,4\}$ & 21 & 0.68 & 1.94 & 1.01 & 2.77 & \textbf{0.63} & 1.94 & \textbf{0.36} & 1.25 & 0.37 & 1.25 & \textbf{0.36} & 1.25 \\
 & & 5 & 5 & 1.16 & 2.04 & 1.46 & 2.20 & \textbf{1.04} & 1.73 & 0.61 & 0.85 & 0.82 & 1.86 & \textbf{0.59} & 0.85 \\
 & Centered, clustered & $\{2,3,4\}$ & 20 & 0.82 & 2.27 & 0.88 & 3.04 & \textbf{0.73} & 2.18 & \textbf{0.31} & 1.06 & 0.34 & 1.06 & \textbf{0.31} & 1.06 \\
 & & 5 & 3 & 4.85 & 11.40 & 1.94 & 2.90 & \textbf{1.55} & 1.93 & 0.74 & 1.10 & 0.88 & 1.63 & \textbf{0.72} & 1.09 \\
 & Corner, clustered & $\{2,3,4\}$ & 20 & 0.45 & 1.89 & 0.50 & 2.27 & \textbf{0.41} & 1.78 & 0.21 & 1.07 & 0.28 & 1.76 & \textbf{0.20} & 1.07 \\
 & & 5 & 3 & 1.92 & 3.43 & 1.29 & 1.73 & \textbf{0.85} & 1.58 & \textbf{0.47} & 1.24 & 0.84 & 1.54 & \textbf{0.47} & 1.24 \\
\midrule
100 & Centered, random & $\{2,3,4\}$ & 21 & 0.64 & 1.24 & 0.85 & 1.70 & \textbf{0.60} & 1.22 & 0.26 & 0.62 & 0.27 & 0.62 & \textbf{0.25} & 0.62 \\
 & & 5 & 6 & 0.50 & 0.75 & 0.67 & 0.94 & \textbf{0.45} & 0.62 & 0.19 & 0.29 & 0.24 & 0.34 & \textbf{0.18} & 0.29 \\
 & Corner, random & $\{2,3,4\}$ & 18 & 0.52 & 0.89 & 0.64 & 1.08 & \textbf{0.50} & 0.85 & \textbf{0.24} & 0.44 & 0.27 & 0.43 & \textbf{0.24} & 0.41 \\
 & & 5 & 2 & 0.33 & 0.38 & 0.81 & 1.06 & \textbf{0.27} & 0.31 & \textbf{0.20} & 0.27 & 0.26 & 0.33 & \textbf{0.20} & 0.27 \\
 & Centered, clustered & $\{2,3,4\}$ & 21 & \textbf{0.39} & 0.83 & 0.48 & 0.97 & \textbf{0.39} & 0.83 & \textbf{0.17} & 0.40 & 0.18 & 0.40 & \textbf{0.17} & 0.40 \\
 & & 5 & 3 & 0.52 & 1.09 & 0.79 & 1.43 & \textbf{0.50} & 1.03 & 0.25 & 0.59 & 0.32 & 0.77 & \textbf{0.24} & 0.56 \\
 & Corner, clustered & $\{2,3,4\}$ & 19 & 0.29 & 1.62 & 0.36 & 1.96 & \textbf{0.28} & 1.56 & \textbf{0.17} & 1.10 & 0.18 & 1.28 & \textbf{0.17} & 1.10 \\
 & & 5 & 2 & \textbf{0.43} & 0.79 & 0.58 & 0.93 & \textbf{0.43} & 0.79 & 0.31 & 0.57 & 0.35 & 0.62 & \textbf{0.30} & 0.56 \\
\bottomrule
\end{tabular*}}

\smallskip
\begin{minipage}{\textwidth}
\footnotesize\baselineskip=10.5pt
\emph{Note.} \tblcol{Solved} denotes the number of instances completed within the time limit, and bold marks the smallest mean gap in each row when collections differ. The mean gap of $N^{\mathrm{cyc}}$ lies within $0.02$ percentage points of that of $N^{\mathrm{dis}}$ in every row. Class 6 is omitted because the computation of $z_E$ finishes on only four of the 28 instances with 50 customers (none clustered).
\end{minipage}
\end{table}

\subsection{Certificate Decomposition}
\label{ec:diag_supp}

Complementing Section~\ref{sec:cells}, we split the gap bounds of the bound certificates $L(N)$ and $L^+(N)$ into the primal gap of the heuristic upper bound and the certificate slack across all 60 MSSC instances (Section~\ref{ec:instances}). At $c(0,u)=80$, $L(N^{\mathrm{cyc}})$ yields a mean ratio $\bar z_E/L(N^{\mathrm{cyc}})=1.044$, which $L^+(N^{\mathrm{cell}})$ and $L^+(N^{\mathrm{cyc}})$ tighten to $1.031$. Relative to the exact elementary bound $z_E$, the heuristic primal gap $(\bar z_E-z_E)/z_E$ averages $2.41\%$ whereas the certificate slack $(z_E-L^+)/z_E$ averages only $0.64\%$ (versus $1.86\%$ for $L$). The remaining $0.64\%$ slack arises from the grade differences $|x_u-x_v|$ on within-family band crossings, which $\sigma_{\mathrm{in}}=1$ does not charge. Even for distance-based \textit{ng}-sets $N^{\mathrm{dis}}$ ($k=4$), which leave on average $9.4$ of the 18 cells without a hub, $L(N^{\mathrm{dis}})$ gives a mean ratio $\bar z_E/L=1.264$, whereas Theorem~\ref{thm:toll} allows a mean worst-case ratio $1+\kappa_{N^{\mathrm{dis}}}$ of $22.78$.

\section{Instances of the Computational Experiments}
\label{ec:instances}

Complementing Section~\ref{sec:testInstances}, we specify here the instances and the runs of
Sections~\ref{sec:numerics} and~\ref{ec:addExp}. We implemented all algorithms, the
numerical checks of the theorems, and the instance generators in C++20
on top of RouteOpt \citep{you2026routeopt}. Pseudorandom numbers come
from 64-bit Mersenne Twister streams seeded deterministically from the
instance parameters. Gurobi solves the LPs with primal feasibility tolerance $10^{-7}$ and
optimality tolerance $10^{-6}$. Pricing stops when no column has
reduced cost below $-10^{-5}$, and an instance is recorded as
bound-exact if $z_E-z_N\le 10^{-4}$. Every run uses a single thread, with at most 32 runs executed concurrently.

\emph{Solomon instances.} Costs and travel times of the instances of
\citet{solomon1987algorithms} are the Euclidean distances rounded up to one decimal. The number of vehicles is not limited. The
instances with 25 and 50 customers consist of the first 25 and 50
customers. Every run for Table~\ref{tab:solomon} uses the heuristic pricing stages of
RouteOpt before exact bidirectional bucket-graph pricing.

\emph{Elementary bounds for the Solomon instances.} The \textit{ng}-sets
$N_v=J(v)\cup\{v\}$ give a column-exact relaxation, but they are too
large for the pricing algorithm on many instances with a long horizon.
We therefore use the dynamic \textit{ng}-relaxation, which starts from cycle-based \textit{ng}-sets with eight items and solves
Eq.~\eqref{eq:master}. If a column with a positive value in the optimal
solution visits an item $u$ twice, we add $u$ to the \textit{ng}-set of every item
that the column visits between the two visits, regenerate the bucket
graph if needed, remove the columns that violate the enlarged \textit{ng}-sets,
and solve Eq.~\eqref{eq:master} again. The procedure ends when no such
column is left. The final solution is then a solution of
Eq.~\eqref{eq:master} over $\mathcal S_E$, so its value is at least
$z_E$, and it is at most $z_E$ because every \textit{ng}-set collection gives a relaxation.
Within 600 seconds, the procedure ended on every instance except
R208 and RC204 for 50 customers and R204, R207, R208, RC204, and RC208
for 100 customers. On the 55 instances with 25 customers on which the
full \textit{ng}-sets $N_v=J(v)\cup\{v\}$ also finished within 15 seconds, the two
bounds agree up to a relative difference of $10^{-12}$.

\emph{Staggered time windows.} A customer set consists of 50 customers
drawn uniformly without replacement from the 100 customers of instance
R201 or RC201, with their coordinates, demands, and service durations, and
with the depot, the planning horizon, and the vehicle capacity of the
instance. The capacity exceeds the total demand of each customer set. Ten
customer sets are drawn for each of the two instances. The window of
every customer is replaced by one of the four slots
$[100+200j,280+200j]$ with $j\in\{0,1,2,3\}$. In the aligned assignment, the customers are sorted by the angle of the
vector from the depot to the customer, measured counterclockwise from
the positive horizontal axis with values in $(-\pi,\pi]$ (ties broken by
index), and the customer in position $t\in\{0,\ldots,49\}$ of this order
receives slot $\lfloor 4t/50\rfloor$. In the staggered assignment, the
customers are treated in the order of their indices. For each customer
we take its six nearest customers in the 50-customer set, record how
often each slot occurs among those already treated, and assign a slot
that occurs least often, where ties are broken in favor of the slot with
fewer customers so far and then of the earlier slot. For
$\theta\in\{0,0.25,0.5,0.75,1\}$, every customer takes its staggered
slot with probability $\theta$ and its aligned slot otherwise,
independently of the other customers, and the draws for different values
of $\theta$ are independent. Fixed-\textit{ng} runs disable heuristic pricing so labels measure exact
pricing alone.

\emph{Crowded groups.} An instance has 18 customers in the plane,
Euclidean costs, and a limit of $Q$ visits as its only resource. In the
uniform family, the customers are drawn uniformly from the unit square
and the depot is at its center. In the two grouped families, the
customers form three groups of six or two groups of nine. The customers of each group are
drawn uniformly from a square of side $0.1$ whose center lies at a
distance drawn uniformly from $[0.7,1]$ from the depot, in a direction
drawn uniformly from a quarter circle. Since the groups are drawn
independently, two groups of an instance can lie close to one another.
Twenty customer sets are drawn for each family, and each is combined
with $Q\in\{6,9,18\}$, which gives 180 instances. For these instances
the elementary bound is computed without the pricing algorithm of the
other experiments. A DP over subsets of customers
\citep{held1962dynamic} gives the cheapest route for every set of at
most $Q$ customers, and Eq.~\eqref{eq:master} over these sets is solved
by column generation with complete pricing.

\emph{XML100 instances.} From the XML100 benchmark of
\citet{queiroga202110000}, generated with the scheme of
\citet{uchoa2017new} on $[0,1000]^2$, we take the first instance of
every combination of depot placement (centered at $(500,500)$ or in
the corner $(0,0)$), customer positioning (uniform or clustered around
two to six seeds), demand distribution (all seven), and route-length
class ($\{2,3,4,5,6\}$, with capacities that target 5 to 8, 8 to 12, 12 to 16,
16 to 25, and 25 to 50 customers per route).
On XML100, where almost all $2$-cycles are feasible, we construct $N^{\mathrm{hub}}$ by applying the DP of
Proposition~\ref{prop:budget}(a) heuristically to $\mathcal K$ (treating $\Phi$ as complete) with the demand-weighted generalization $\gamma_U(1-\sum_{u\in
U}q_u/Q)^+$ of the hub-selection objective in Section~\ref{sec:crowded} and intersecting each recovered \textit{ng}-set with $J(v)\cup\{v\}$. If $N^{\mathrm{cyc}}$ already
attains the optimal weight, the program returns $N^{\mathrm{cyc}}$, and
otherwise it fills the remaining slots of each \textit{ng}-set $N_v$ with items of
$J(v)$ in the order of $2$-cycle cost. Every run, with fixed \textit{ng}-sets or
with the dynamic \textit{ng}-relaxation started from $N^{\mathrm{cyc+hub}}$ with $k=8$, uses the
heuristic pricing stages of RouteOpt before exact bidirectional
bucket-graph pricing.

\emph{MultiSite instances.} An instance places the
depot at $(0.5,0.5)$ in $[0,1]^2$, draws one site uniformly in each of
the four squares $[0,0.3]^2$, $[0.7,1]\times[0,0.3]$,
$[0,0.3]\times[0.7,1]$, and $[0.7,1]^2$, puts $m$ unit-demand customers
at or near each site ($4m$ customers), uses Euclidean costs, and sets a
limit of $Q=3m/2$ visits as its only resource. Twenty site configurations are drawn and combined with
$m\in\{6,8,10,12,14\}$ in the colocated family, where the $m$ customers
of a site share its coordinates, and with $m\in\{6,8,10,12\}$ in the
dispersed family, where each customer is drawn uniformly from a square
of side $0.02$ centered at its site.

The \textit{vc}-relaxation of Theorem~\ref{thm:counting}(b) is priced in the
symmetric bucket-graph labeler of RouteOpt, which extends forward labels
up to $\lceil Q/2\rceil$ and uses them in both directions. In place of the
visited-customer set, a label records the counter value $b\in\{1,\ldots,m\}$ of Section~\ref{sec:interchangeable}. A label dominates another label at the
same customer if its load, its value of $b$, and its reduced cost are
all no larger. Two forward labels ending at $u$ and $v$ ($u\ne v$)
with values $b_1$ and $b_2$ are joined when their combined load is at
most $Q$ and either $u$ and $v$ belong to different sites or
$b_1+b_2\le m$. All runs with fixed \textit{ng}-sets or with the \textit{vc}-relaxation disable the heuristic
pricing stages.

On the colocated instances, $z_E$ is computed over site-visit profiles.
A site-visit profile is an ordered set of distinct sites with a number
of visits at each, at most $m$ per site and at most $Q$ in total, and
its cost is the length of the closed tour that starts at the depot and
visits its sites in order. Merging the later stays of an elementary
route at a site into its first stay keeps the route feasible and, by the
triangle inequality, does not raise its cost. Every elementary
solution therefore yields, at no greater cost, a solution of the LP over site-visit
profiles whose constraints require $m$ visits at each site. Conversely, averaging a profile over the permutations of
the identical customers of each site yields elementary routes of the
same cost, so $z_E$ equals the optimal value of that LP. On
all 60 colocated instances with $m\le 10$, this value agrees up to a
relative difference below $10^{-12}$ with the bound of the dynamic \textit{ng}-relaxation
started from $N^{\mathrm{site}}$. On the dispersed instances, $z_E$ is
computed by the dynamic \textit{ng}-relaxation started from $N^{\mathrm{site}}$
with heuristic pricing enabled.

\emph{MSSC instances.} There are 48 jobs in six families of eight
jobs. Job $u$ has a processing time $d_u$ drawn uniformly from the integers
$6,\ldots,12$ and a grade $x_u$ drawn uniformly from the integers
$0,\ldots,6$. A setup between two jobs $u$ and $v$ of the same
family takes $1+|x_u-x_v|$ time units and costs the same amount. A
setup between jobs of different families takes eight time units
and costs 20. A shift starts with a setup of eight time units. In the baseline MSSC
instances, $c(0,u)=80$ and $c(u,0)=0$ for every job $u$. For pricing only, we
split the opening cost equally between $(0,v_1)$ and
$(v_\ell,0)$, which preserves the cost of
every sequence and the triangle inequality and makes the arc costs
symmetric.
We evaluate $\rho_u=80$ and $\kappa_N$ on the original costs, and they
take the same values under the split. The delivery bands are the intervals $[8+70t,68+70t]$ with
$t\in\{0,1,2\}$, and a shift must end by time 238. Number the families, the jobs within a family, and the
bands from zero. In the aligned assignment, the jobs of family $g$
receive band $\lfloor g/2\rfloor$. In the staggered assignment, the job
in position $j$ of family $g$ receives band
$(g+j)\bmod 3$, so that every band has two or three jobs of every
family. The parameter $\theta$ has the same role as for the
staggered time windows, and each band has 16 jobs for $\theta=0$ and
$\theta=1$. We draw ten instances (seeds $0,\ldots,9$) for the time-staggering experiments in Section~\ref{ec:misplaced_supp} and 60 instances (seeds $0,\ldots,59$) at $\theta=1$ for the opening-cost experiments in Section~\ref{sec:cells}.

\emph{Bound certificates and opening-cost experiments.} For the
MSSC instances, we evaluate Eqs.~\eqref{eq:grouped}
and~\eqref{eq:bandlp} on the three bands and six families with
$\rho_{\min}$ equal to the opening cost $c(0,u)$,
$\sigma_{\mathrm{out}}=20$, and $\sigma_{\mathrm{in}}=1$. Then
$\bar\sigma=\min\{20,1+(\rho_{\min}-1)/3\}$, which gives $\bar\sigma=14$
and $\omega=0$ at the opening cost 40 and $\bar\sigma=20$ and
$\omega=\rho_{\min}-58$ at the opening costs of at least 80. The
reference hub $h_C$ of a cell is a job of longest processing time in the
cell. We compute $K_p$, $\Theta_p(N)$, and the band programs $g_{N,p}$
exactly by DP and column generation within each band,
and $\zeta_{\min}$ is the largest, over the bands, of the bound $|B_p|/K_p$ and the bound
$\sum_{u\in B_p}\underline\delta_u/\Theta_p(N)$ of
Lemma~\ref{lem:timed}. The upper bound $\bar z_E$ is the value
of Eq.~\eqref{eq:master} over a heuristic pool of elementary columns.
For every cell we compute a cheapest order of its jobs by DP
over subsets, and when this order does not fit into one band
we split it into consecutive feasible parts both greedily and, when at
least two parts are needed, as evenly as possible. Within a band we join
up to three disjoint parts into feasible segments (up to two when a band
has more than twelve parts). Across consecutive bands, we join segments
into feasible shifts and prune dominated or lower-ranked ones after each
band. For every family, we add its cell orders joined over every run
of consecutive bands. The pool does not depend on the opening cost.

For the crowded groups, we evaluate Eq.~\eqref{eq:grouped} with $P=1$
on the groups formed by the connected components of the graph whose
edges join customers at cost less than $\rho_{\min}$. Two customers of
different groups are then at least $\rho_{\min}$ apart, so
$\sigma_{\mathrm{out}}=\rho_{\min}$ is valid, $\bar\sigma=\rho_{\min}$,
and $\omega=0$. We use $\zeta_{\min}=18/Q$. The upper bound $\bar z_E$ is the value of
Eq.~\eqref{eq:master} over the single-customer sequences and
segments of at most $Q$ consecutive customers from two-opt tours
initialized by nearest neighbor at each customer, with two-opt also
applied to segments of four or more customers.

\end{document}